\documentclass[11pt]{article}
\usepackage[a4paper,margin=1in]{geometry}
\usepackage{amsmath,amssymb,amsthm,mathtools,bm}
\usepackage{enumitem}
\usepackage{microtype}
\usepackage[colorlinks=true,allcolors=blue]{hyperref}
\usepackage[authoryear,round]{natbib}

\usepackage{algorithm}
\usepackage{algpseudocode}
\usepackage{placeins}
\usepackage{graphicx}
\usepackage{subcaption}
\usepackage{xcolor}
\usepackage{booktabs,tabularx,array}

\newtheorem{assumption}{Assumption}
\newtheorem{theorem}{Theorem}
\newtheorem{proposition}{Proposition}
\newtheorem{lemma}{Lemma}
\newtheorem{corollary}{Corollary}
\theoremstyle{definition}
\newtheorem{example}{Example}
\theoremstyle{remark}
\newtheorem{remark}{Remark}

\algrenewcommand\algorithmicrequire{\textbf{Input:}}
\algrenewcommand\algorithmicensure{\textbf{Output:}}

\newcommand{\R}{\mathbb{R}}
\newcommand{\Sset}{\mathcal{S}}
\newcommand{\Aset}{\mathcal{A}}
\newcommand{\Pset}{\mathcal{P}}
\newcommand{\Xset}{\mathcal{X}}

\newcommand{\Lagr}{\mathcal{L}}
\newcommand{\Bop}{\mathcal{B}_{\alpha}}
\newcommand{\Gap}{\operatorname{Gap}}
\newcommand{\Diag}{\operatorname{Diag}}
\newcommand{\clip}{\operatorname{clip}}
\newcommand{\prox}{\operatorname{Prox}}
\newcommand{\KL}{\operatorname{KL}}
\newcommand{\one}{\bm{1}}
\newcommand{\ip}[2]{\left\langle #1,#2\right\rangle}
\newcommand{\norm}[1]{\left\lVert #1\right\rVert}
\newcommand{\abs}[1]{\left\lvert #1\right\rvert}

\newcommand{\PaperTitle}{A Centered Convex $Q$-Formulation and Primal-Dual First-Order Methods for~Robust~MDPs}

\newcommand{\coderepo}{%
    \href{https://github.com/afwhh-hash/centered-rmdp}%
    {online repository}}

\title{\PaperTitle}
\author{
Axel Friedrich Wolter\thanks{Department of Computer Science,
University of Konstanz, Germany.}
\and
Tobias Sutter\thanks{Department of Economics,
University of St.Gallen, Switzerland.
}}
\date{\today}

\begin{document}
\maketitle

\begin{abstract}
\noindent Convex formulations of entropy-regularized robust Markov decision processes can be difficult to solve numerically when state values differ widely.
We derive an exact convex $Q$-formulation for finite discounted problems with $(s,a)$-rectangular Kullback--Leibler ambiguity sets.
We control the scale by expressing state and action values relative to a state-dependent center.
Our two-phase primal-dual method learns this center and then refines the solution using operator extrapolation or Mirror-Prox.
With exact oracles, a Lipschitz saddle operator, and suitable step sizes, averaging $T$ refinement iterates yields $O(1/T)$ action-value error and $O(1/T^2)$ regularized robust policy loss at fixed regularization.
We extend the formulation to statewise policy constraints and bound the expected policy loss of sample-based Mirror-Prox. 
Across four benchmark environments, adaptive recentering improves accuracy under a fixed budget.
Given the same center and accuracy target, both primal-dual methods achieve lower median computation times than a conic solver on random Garnet instances.

\end{abstract}

\section{Introduction}
In real-world applications of sequential decision-making problems the underlying transition probabilities may differ between the learning environment or simulator and deployment. 
To account for this uncertainty, robust Markov decision processes (RMDPs) specify an ambiguity set of plausible alternative transition models. 
The objective is to find a policy that maximizes expected discounted reward under the least favorable transition model in this set. 
This ambiguity set can model uncertainty due to limited data for estimation, non-stationarity of the deployment environment or settings where the complexity of the environment can only insufficiently be captured within a model.

Early work on robust sequential decision making includes~\citet{ref:satia:1973}.
\citet{iyengar2005robust} and~\citet{nilim2005robust} show that the dynamic programming principle for classical MDPs~\citep{ref:puterman:2014,ref:BertVolI_05} extends to the robust setting under $(s,a)$-rectangularity.
This assumption allows the worst-case transition distribution to be determined separately for each state--action pair.
They introduce the corresponding robust value-iteration and policy-iteration algorithms that are based on the contraction property of the robust Bellman operator.
It has since been established that worst-case policy evaluation can be NP-hard without rectangularity~\citep{wiesemann2013robust}. For unrestricted reward functions,~\citet{ref:grand:2026dynamic} show that only $s$- and $(s,a)$-rectangular ambiguity sets are compatible with dynamic programming. 
These properties have made the rectangular ambiguity modeling choice the standard.

For nominal discounted MDPs, linear programming (LP) provides a global optimization formulation in terms of state values or, dually, discounted state-action occupancy measures~\citep{ref:depenoux:1963,ref:Manne:1960,ref:Hernandez-96}.
The dual formulation readily accommodates constraints on expected discounted costs or resource consumption, since these quantities are linear in the occupancy measures~\citep[Chapter~3]{altman1999constrained}.
The associated saddle formulation also supports stochastic primal-dual algorithms that learn from sampled transitions, with saddle-gap bounds providing guarantees on the performance of the recovered policy~\citep{ref:jin:2020}.
However, extending this approach to RMDPs is challenging because the worst-case transition minimization can make the feasible set defined by the Bellman inequalities nonconvex in the original value variables.

\citet{ref:grand-clement-24} show that an exponential change of variables yields a convex formulation of entropy-regularized RMDPs.
For several common classes of ambiguity sets, they also derive conic formulations that can be solved with standard conic solvers.
For a regularization parameter $\alpha>0$, a difference of $d>0$ between two state values translates into a factor of $\exp(d/\alpha)$ between the corresponding transformed values.
As the authors point out, these values can span many orders of magnitude when $d$ is large relative to $\alpha$.
This raises two computational questions.
How can we control the scale of the transformed variables without changing the optimal policy?
Once the variables are well scaled, can we exploit the structure of the robust Bellman constraints to efficiently solve the convex problem?

We address these questions for finite discounted entropy-regularized RMDPs with $(s,a)$-rectangular ambiguity sets.
We specialize to Kullback--Leibler (KL) ambiguity sets when deriving explicit smoothness conditions and analyzing sampling error.
Our key idea is to exponentiate deviations from a state-dependent center, thereby controlling the scale of the transformed variables while preserving the optimal values and policy.
Building on this centered formulation, we develop a two-phase primal-dual first-order method that first learns a suitable center and then refines the solution with the center held fixed.
To the best of our knowledge, this is the first work to develop and analyze primal-dual first-order methods for the global convex formulation of entropy-regularized RMDPs obtained through exponential  transformation.
Our analysis relates optimization accuracy to action-value error and the performance of the recovered policy.
We further extend the approach to statewise policy constraints and sample-based computation.
Our main contributions are as follows.

\begin{enumerate}
    \item We derive a centered convex action-value formulation for entropy-regularized RMDPs by exponentiating the deviations of state and action values from a state-specific center. As the centers approach the optimal state values, the transformed optimal state values approach one, even when the original values vary widely across states.
    
    \item We develop a two-phase first-order algorithm for the global saddle problem.
    In Phase I, operator extrapolation (OE) generates candidate state values, and a Bellman-residual test determines when to update the center.
    With the center fixed, we refine the solution using either OE or Mirror-Prox (MP).
    Under exact oracle evaluations and a Lipschitz saddle operator, we prove an $O(1/T)$ restricted saddle-gap bound for averaged iterates after $T$ refinement steps.
    At fixed regularization temperature, the action values recovered from the averaged refinement iterate have $O(1/T)$ error, and their induced policy has $O(1/T^2)$ regularized robust policy loss.
   
    \item We extend the formulation to statewise policy constraints. 
    We further develop a sample-based Mirror-Prox method for the refinement phase when the nominal transition probabilities are unknown.
    For the sampled saddle operator, we establish conditional bias and variance bounds using $n$ transitions per state-action pair.
    The variance is $O(1/n)$ in each of the analyzed regimes.
    For the original KL problem, we obtain an \(O(1/n)\) bias bound when the temperature associated with the worst-case transition distribution is uniformly bounded away from zero.
    With fixed transition smoothing, we obtain an $O(1/\sqrt{n})$ bias bound in general and recover $O(1/n)$ away from the boundary where the KL constraint switches between active and inactive.
    We propagate these bounds through Mirror-Prox to obtain expected saddle-gap and robust policy-loss guarantees that quantify the effects of optimization, sampling, and smoothing. 

    \item Our numerical experiments demonstrate the benefits of adaptive recentering under fixed computational budgets.
    We further find that, given the same initial center and accuracy target, both proposed primal--dual methods achieve substantially shorter median runtimes than a general-purpose conic solver on the Garnet benchmark.
    The sample-based extension attains accuracy comparable to robust $Q$-learning methods at matched sample budgets.
\end{enumerate}

\subsection{Related work}
We organize our discussion of relevant prior work around two questions.
Which optimization problems do existing methods solve to obtain robust policies? 
What policy guarantees do they provide under limited computation or with finitely many transition samples?

To compute an optimal robust policy, the classic methods are robust value iteration (RVI) and robust policy iteration. 
\citet{mai2021robust} provide the corresponding algorithms for the entropy-regularized RMDP setting, where the KL-divergence of the policy from a reference policy is penalized. 
The algorithms converge due to the contraction of the regularized robust Bellman operator under the state-action rectangularity assumption.
\citet{ref:ho:2022, ref:ho:2021} show how to reduce the computational cost for robust Bellman iterations.
Existing first-order approaches to RMDPs include methods for statewise Bellman saddle problems~\citep{ref:grandclement:2021,grandclement2021first}, direct policy optimization~\citep{ref:li:2022}, and algorithms for the global policy-transition minimax formulation~\citep{ref:lin:2024}.
\citet{ref:grandclement:2021} interleave approximate robust value iteration with primal-dual updates for statewise saddle problems.
Their dominant ergodic error term is $O(T^{-q/(q+1)})$ when epoch lengths grow polynomially with degree $q$, so the exponent approaches one as $q$ increases.
Their Wasserstein distributionally robust extension uses a related construction~\citep{grandclement2021first}.

Our approach instead uses a global convex-concave saddle formulation
in centered state- and action-value variables.
For nominal MDPs, a range of algorithms target such a global problem formulation. 
They build on the Lagrangian saddle point problem of the LP formulation of MDPs~\citep{ref:wang:2016, ref:lee:2019, ref:wang:2020, ref:jin:2020, ref:basserrano:2021, ref:wolter:2026}.  
The LP optimizes a linear objective subject to one Bellman inequality per state--action pair.
Solving the resulting saddle-point problem directly gives the optimal value function and, as its dual variable, the state-action occupancy measure. 
\citet{ref:basserrano:2021} and~\citet{ref:lee:2019} both use $Q$-formulations.
\citeauthor{ref:basserrano:2021} also incorporate entropy regularization.
This regularization technique is well-studied for MDPs~\citep{ref:neu:2017}.
\citet{mai2021robust} extend the regularization to RMDPs; it finds application in the distributionally robust SAC algorithm by~\citet{ref:cui:2026} that targets the nonlinear function approximation setting.
The entropy regularization is a key step in revealing the hidden convexity in the otherwise non-convex and non-concave RMDP problem, as shown by~\citet{ref:grand-clement-24}.
We extend their convex state-value formulation to a centered $Q$-formulation and develop primal-dual first-order methods for the resulting saddle point problem.

With a known nominal transition model, the quality of a computed policy can be related to the accuracy of the Bellman updates or to the optimality gap of the underlying optimization problem.
For entropy-regularized RMDPs, \citet{mai2021robust} establish geometric convergence of exact RVI and show how errors in the inner transition minimizations propagate through the updates and affect the recovered action probabilities.
For robust policy mirror descent, \citet{ref:li:2022} bound the suboptimality of the policy iterates directly, obtaining geometric convergence for the unregularized robust objective under suitable increasing step sizes and exact robust policy evaluation.
They also extend their analysis to policies updated using estimates from interactions with the nominal environment.
Our analysis follows a route closer to that of \citet{ref:jin:2020}, who recover a near-optimal policy from an approximate solution of the LP saddle problem for a nominal MDP.
For our fixed-center convex $Q$-formulation, we construct compact domains containing an unrestricted saddle point and establish an $O(1/T)$ restricted saddle-gap bound under exact oracle evaluations and a Lipschitz saddle operator.
This matches the classical first-order rate for smooth convex-concave saddle problems~\citep{nemirovski2004prox,kotsalis2022operator}.
In our case, the restricted saddle gap controls the robust Bellman residual, the error in the recovered action values, and the loss in regularized robust return of the corresponding policy.

When the nominal transition model is accessible only through samples, the inner worst-case transition problem must itself be estimated.
\citet{ref:panaganti:2022} construct $(s,a)$-rectangular ambiguity sets around an empirical transition kernel and bound the robust performance loss of the policy returned by RVI.
\citet{ref:li:2026near} analyze empirical RVI for divergence-based $s$-rectangular ambiguity sets and give near-optimal finite-sample error bounds for the estimated optimal robust value.
For KL ambiguity sets,~\citet{ref:wang:2023afinite} establish finite-sample guarantees for robust Q-learning using multilevel Monte Carlo.
\citet{ref:Wang-24} analyze the bias and concentration of empirical robust Bellman updates and develop a variance-reduced method.
Our saddle point formulation uses both the optimal value of each inner KL problem and a minimizing transition distribution, which enters the gradient of the corresponding Bellman constraint.
We show how the activity of the KL constraint affects the bias of the resulting saddle operator estimate and how this bias propagates through the fixed-center Mirror-Prox iterations to the robust return of the recovered policy.

\paragraph{Organization.}
Sections~\ref{sec:regRMDP} and~\ref{sec:centered-formulation} develop the Bellman and convex formulations.
Section~\ref{sec:method} presents the two-phase method, its guarantees and the extension to statewise policy constraints.
Sections~\ref{sec:stochastic-extension} and~\ref{sec:numerics} cover sampled refinement and numerical results, respectively.
Several technical proofs, along with auxiliary results, are provided in the appendix.

\paragraph{Notation.}
For a finite set $\mathcal X$, we write $\Delta(\mathcal X)$ for the probability simplex on $\mathcal X$ and identify each function $f\colon\mathcal X\to\R$ with the vector $(f(x))_{x\in\mathcal X}$. In particular, we use $V(s)$ and $V_s$ interchangeably for state values, and likewise $Q(s,a)$ and $Q_{sa}$ for action values. For a next-state distribution $p\in\Delta(\Sset)$, we write $p^\top V=\sum_{s'\in\Sset}p(s')V(s')$. Vector inequalities are understood componentwise, as are logarithms and exponentials applied to vectors.

\section{Robust regularized MDPs and Bellman preliminaries}
\label{sec:regRMDP}
The classical goal of infinite-horizon Markov decision process analysis is to identify a policy that maximizes the discounted expected future reward. 
Let the state space $\Sset$ and action space $\Aset$ be finite,
with $S=\abs{\Sset}$ and $A=\abs{\Aset}$. Let $\gamma\in(0,1)$ be the discount factor and $r\in\R^{S\times A}$ the reward function.
Define the set of stationary randomized Markov policies by $\Pi:=\prod_{s\in\Sset}\Delta(\Aset)$.
For a policy $\pi\in\Pi$ and transition kernel $P$, let $\mathbb E_s^{\pi,P}$ denote expectation for the process initialized at $S_0=s$, with $A_t\sim\pi(\cdot\mid S_t)$ and $S_{t+1}\sim P(\cdot\mid S_t,A_t)$.
The discounted return and corresponding optimal value are
\begin{equation}
    J(s,\pi,P)
    :=
    \mathbb E_s^{\pi,P}
    \left[
        \sum_{t=0}^{\infty}\gamma^t r(S_t,A_t)
    \right]
    \quad 
    \text{and}
    \quad 
    V_P^\star(s)
    :=
    \max_{\pi\in\Pi}J(s,\pi,P).
\end{equation}

\subsection{Rectangular ambiguity and action regularization}
Robust Markov decision processes model transition uncertainty explicitly. 
Each state-action pair is equipped with a set of plausible next-state distributions, and a policy is evaluated against the least favorable admissible transition kernel.
For every $(s,a)\in\Sset\times\Aset$, let $\Pset_{sa}\subseteq\Delta(\Sset)$ be a nonempty compact convex set.
Under the standard $(s,a)$-rectangular model, these distributions can be chosen independently across state-action pairs. 
Thus,
\[
    \Pset
    :=
    \prod_{(s,a)\in\Sset\times\Aset}\Pset_{sa}
\]
is the set of admissible transition kernels, and each $P\in\Pset$ specifies one plausible next-state distribution for every state-action pair.
The robust optimal value is defined by
\[
    V^\star(s)
    :=
    \max_{\pi\in\Pi}\min_{P\in\Pset}J(s,\pi,P).
\]
Under the stated finite-state, finite-action, discounted setting and $(s,a)$-rectangularity, there exist a stationary optimal policy $\pi^\star\in\Pi$ and a stationary worst-case kernel $P^\star\in\Pset$ forming a saddle point simultaneously for all initial states; see \citet{iyengar2005robust,nilim2005robust,wiesemann2013robust}.

The same rectangular structure yields the robust Bellman equation
\begin{equation}
    \label{eq:robust-bellman}
    V^\star(s)
    =
    \max_{a\in\Aset}
    \left\{
        r(s,a)
        +
        \gamma\min_{p\in\Pset_{sa}}p^\top V^\star
    \right\},
    \qquad s\in\Sset.
\end{equation}
Rectangularity allows a minimizing transition distribution to be selected independently for every $(s,a)$ and assembled into one admissible kernel $P^\star$. 
A maximizing action at each state gives a deterministic stationary policy $\pi^\star$ attaining the robust value.

Our aim is to recover robust action-values and an associated policy through a convex formulation that can later be solved by scalable first-order methods.
For this purpose, we replace the hard maximization over actions by a relative entropy-regularized maximization.  Fix a temperature $\alpha>0$ and a reference action distribution $\nu(\cdot\mid s)\in\Delta(\Aset)$ with full support, i.e.,
\[
    \nu(a\mid s)>0
    \qquad\text{for every }(s,a)\in\Sset\times\Aset.
\]
For $\pi\in\Pi$, $P\in\Pset$, and initial state $S_0=s$, define the \textit{regularized} discounted return and regularized robust optimal value as
\begin{equation}\label{eq:def:V:alpha:star}
J_\alpha(s,\pi,P)
:=
\mathbb E_s^{\pi,P}
\left[
\sum_{t=0}^{\infty}\gamma^t
\left(
r(S_t,A_t)
-
\alpha
\log\frac{\pi(A_t\mid S_t)}{\nu(A_t\mid S_t)}
\right)
\right],
\ 
V_\alpha^\star(s)
:=
\max_{\pi\in\Pi}
\min_{P\in\Pset}
J_\alpha(s,\pi,P)
\end{equation}
and denote the corresponding optimal policy by $\pi^\star_\alpha$.
Under $(s,a)$-rectangularity, \citet[Theorem 3.1]{mai2021robust} show that this trajectory-level max-min problem admits the statewise dynamic-programming decomposition
\begin{equation}
\begin{aligned}
V_\alpha^\star(s)=
\max_{\pi(\cdot\mid s)\in\Delta(\Aset)}
\left\{\sum_{a\in\Aset}\pi(a\mid s)
\left[
r(s,a)
+
\gamma
\min_{p\in\Pset_{sa}}p^\top V_\alpha^\star
\right] -
\alpha\KL\left(
\pi(\cdot\mid s)\Vert\nu(\cdot\mid s)
\right) \right\}
,
\label{eq:regularized-robust-bellman}
\end{aligned}
\end{equation}
where, for the full-support reference $\nu(\cdot\mid s)$,
\[
    \KL\!\left(\pi(\cdot\mid s)\Vert\nu(\cdot\mid s)\right)
    :=\sum_{a\in\Aset}\pi(a\mid s)
    \log\frac{\pi(a\mid s)}{\nu(a\mid s)}
    \in[0,\infty),
\]
with the convention $0\log(0/\nu(a\mid s))=0$.
Hence, rectangularity connects the familiar trajectory-level robust-control
objective to a collection of statewise entropy-regularized action
maximizations.

\subsection{Soft action values, Bellman preliminaries, and regularization bias}
For any continuation value $V$, define the robust action-value function
\begin{equation}\label{eq:def-Q-alpha-star}
  Q_V(s,a):=r(s,a)+\gamma\min_{p\in\Pset_{sa}}p^\top V,
  \qquad Q_\alpha^\star=Q_{V_\alpha^\star}.
\end{equation}
For a stationary policy $\pi\in\Pi$, define the regularized robust Bellman operator $\mathcal T_\alpha^\pi:\R^S\to\R^S$ by
\begin{equation}
    (\mathcal T_\alpha^\pi V)(s)
    := \sum_{a\in\Aset}\pi(a\mid s)Q_V(s,a)
       -\alpha\KL\!\left(\pi(\cdot\mid s)\Vert\nu(\cdot\mid s)\right),
    \qquad s\in\Sset.
    \label{eq:fixed-policy-bellman}
\end{equation}
The operator is monotone and, by Theorem~3.1 of \citet{mai2021robust},
is a $\gamma$-contraction in the sup-norm with unique fixed point $V_\alpha^\pi$, given by
$V_\alpha^\pi(s)=\min_{P\in\Pset}J_\alpha(s,\pi,P)$.

For $Q\in\R^{S\times A}$, the KL variational identity~\citep{hu2013kullback} gives
\begin{equation}
 V_Q(s):=\max_{d\in\Delta(\Aset)}
 \left\{\sum_{a\in\Aset}d_a Q(s,a)
 -\alpha\KL(d\Vert\nu(\cdot\mid s))\right\}
 =\alpha\log\sum_{a\in\Aset}\nu(a\mid s)\exp(Q(s,a)/\alpha).
 \label{eq:soft-value}
\end{equation}
The unique maximizer is
\begin{equation}
\label{eq:soft-policy}
 \pi_Q(a\mid s)=\nu(a\mid s)
 \exp\!\left(\frac{Q(s,a)-V_Q(s)}{\alpha}\right).
\end{equation}
Applying this identity to~\eqref{eq:regularized-robust-bellman} with $Q=Q_\alpha^\star$ gives $V_\alpha^\star=V_{Q_\alpha^\star}$ and $\pi_\alpha^\star=\pi_{Q_\alpha^\star}$.
The regularization bias depends on $K_\nu:=\max_{s,a}\log(1/\nu(a\mid s))$,
which equals $\log A$ for a uniform reference.

\begin{proposition}[Regularization bias]\label{prop:regularization-bias}
For every $\alpha>0$ and $s\in\Sset$,
$0\le V^\star(s)-V_\alpha^\star(s)\le\alpha K_\nu/(1-\gamma)$.
\end{proposition}
See Appendix~\ref{app:regularization-bias} for the proof and~\citet{ref:geist:2019,ref:neu:2017} for related bounds.
The regularized robust Bellman operator in action values satisfies
\begin{equation}\label{eq:robust-soft-q-operator}
 (\Bop Q)(s,a):=Q_{V_Q}(s,a)
 =r(s,a)+\gamma\min_{p\in\Pset_{sa}}p^\top V_Q.
\end{equation}
In particular, $Q_\alpha^\star=\Bop Q_\alpha^\star$.
The following lemma is the $Q$-space specialization of standard contraction
results for robust entropy-regularized Bellman operators; compare~\citet[Theorem~3.1]{mai2021robust} and~\citet[Proposition~4.1]{ref:grand-clement-24}. The proof is given in Appendix~\ref{app:regularization-bias}.

\begin{lemma}
\label{lem:q-contraction}
The map $\Bop$ is monotone and is a $\gamma$-contraction in the sup-norm.
Consequently, $Q_\alpha^\star$ is its unique fixed point.
\end{lemma}

\section{Centered convex Q-formulation and saddle problem}
\label{sec:centered-formulation}
The Bellman characterization in Section~\ref{sec:regRMDP} suggests computing $Q_\alpha^\star$ by repeated Bellman updates.
Our aim is to recover the optimal regularized state and action values by solving a single convex program with primal-dual first-order methods.
We build on the convex state-value formulation of~\citet{ref:grand-clement-24}.

For each action $a$, the robust action value $Q_V(s,a)=r_{sa}+\gamma\min_{p\in\Pset_{sa}}p^\top V$ is concave in $V$ as a pointwise minimum of affine functions. 
The maximum over actions in the robust Bellman equation need not preserve this concavity.
The key to obtaining convex Bellman constraints is to combine entropy regularization with an exponential change of variables.

Let $\mathcal T_\alpha^V$ denote the regularized state-value Bellman operator on the right-hand side of~\eqref{eq:regularized-robust-bellman}.
We seek the componentwise largest $V$ satisfying
$V\leq\mathcal T_\alpha^V V$.
As we show below, this vector is $V_\alpha^\star$.

By the KL variational identity~\eqref{eq:soft-value}, 
$(\mathcal T_\alpha^V V)(s)$ is the weighted log-sum-exp of the action values $Q_V(s,a)$ at temperature $\alpha$.
Setting $w_s=\exp(V_s/\alpha)$ and exponentiating the Bellman inequality therefore gives
\[
 V\leq\mathcal T_\alpha^V V
 \quad\Longleftrightarrow\quad
 w\leq H_\alpha(w),
\]
where, with $V=\alpha\log w$,
\[
\begin{aligned}
 H_\alpha(w)_s
 :=\sum_{a\in\Aset}\nu(a\mid s)\exp(Q_V(s,a)/\alpha)
 &=\sum_{a\in\Aset}\nu(a\mid s)\exp(r_{sa}/\alpha)
   \min_{p\in\Pset_{sa}}\prod_{j\in\Sset}w_j^{\gamma p_j}.
\end{aligned}
\]
The second equality is derived by recalling that exponentiation commutes with minimization and $\exp(\gamma p^\top V/\alpha)=\prod_{j\in\Sset}w_j^{\gamma p_j}$.
Each product is concave in $w$ because its exponents are nonnegative and sum to $\gamma<1$.
Pointwise minima and positive weighted sums preserve concavity.
Thus $w\leq H_\alpha(w)$ defines a convex feasible set.
For any strictly positive weight vector $c$, consider the program
\begin{equation}\label{eq:convex:formulation:value}
 \max_{w>0}\left\{c^\top w\mid w\leq H_\alpha(w)\right\}.
\end{equation}
Since $\mathcal T_\alpha^V$ is a monotone contraction, iterating it from any $V\leq\mathcal T_\alpha^V V$ produces a nondecreasing sequence converging to $V_\alpha^\star$.
Thus every feasible $w$ lies componentwise below the feasible point $w^\star=\exp(V_\alpha^\star/\alpha)$, which is the unique maximizer since $c>0$.

As \citet{ref:grand-clement-24} point out, the exponential transformation can produce variables and coefficients that differ by many orders of magnitude.
If two optimal state values differ by $d$, their transformed values differ by a factor of $\exp(d/\alpha)$.
Subtracting a common scalar from all state values leaves this ratio unchanged.
We therefore exponentiate deviations from a state-dependent center $C$.
If $\|C-V_\alpha^\star\|_\infty\leq\varepsilon$, then
$e^{-\varepsilon/\alpha}\leq\exp((V_\alpha^\star(s)-C_s)/\alpha)\leq e^{\varepsilon/\alpha}$ for every state $s$.
A more accurate center therefore allows us to restrict the state variables to a tighter box around one.
Our two-phase method exploits this dependence by first learning a center and then holding it fixed during refinement.

The first equality in the expression for $H_\alpha(w)_s$ reveals that the transformed Bellman operator aggregates the exponentiated action values linearly.
We retain these action values as explicit optimization variables,
subtracting the same $C_s$ from $V_s$ and each $Q_{sa}$ at state $s$ before exponentiation.
The common shift preserves the linear aggregation over actions and cancels from the resulting policy.
We can thus recover the policy directly from the action variables without further worst-case transition minimizations.

In what follows, we identify state and state-action arrays with vectors in $\R^S$ and $\R^{SA}$, respectively.

\subsection{Centered exponential lift and exact convex reformulation}\label{ssec:exponential:transf}
To specify our convex problem formulation, for a fixed center $C\in\R^S$, define the centered
exponential variables
\begin{equation}
    y_s=\exp\!\left(\frac{V_s-C_s}{\alpha}\right),
    \qquad
    q_{sa}=\exp\!\left(\frac{Q_{sa}-C_s}{\alpha}\right).
    \label{eq:centered-variables}
\end{equation}
Consequently, $V_s=C_s+\alpha\log y_s$ and
$Q_{sa}=C_s+\alpha\log q_{sa}$.  
Define the linear aggregation operator
$\mathsf A:\R^{SA}\to\R^{S}$ by
\begin{equation*}
    (\mathsf A q)_s:=\sum_{a\in\Aset}\nu(a\mid s)q_{sa}.
    \label{eq:A-operator}
\end{equation*}
Equation \eqref{eq:soft-value} is equivalent to $y=\mathsf A q$.
For $(s,a)\in\Sset\times\Aset$, we define
\begin{equation}
\begin{aligned}
    m^C_{sa}(y)
    :=\min_{p\in\Pset_{sa}}
    \exp\!\left(
       \frac{r_{sa}-C_s+\gamma p^\top C}{\alpha}
    \right)
    \prod_{j\in\Sset}y_j^{\gamma p_j}.
\end{aligned}
    \label{eq:centered-envelope}
\end{equation}
We refer to the map $y\mapsto m^C(y)$ as the \emph{robust envelope}.
For $V=C+\alpha\log y$, its components satisfy
$C_s+\alpha\log m^C_{sa}(y)=Q_V(s,a)$.
Thus $q\leq m^C(y)$ imposes the robust Bellman inequalities on the action values in centered coordinates.
The next result is a centered, state-action componentwise version of the concavity argument in~\citet[Lemma~4.2]{ref:grand-clement-24}.

\begin{lemma}[Concavity of the robust envelope]
\label{lem:envelope-concavity}
For every $(s,a)$ and center $C\in\R^S$, the function $m^C_{sa}:\R^S_{++}\to\R_{++}$ is concave and monotone.
\end{lemma}

\begin{proof}
Fix $p\in\Pset_{sa}$.  The exponents in
$y\mapsto\prod_j y_j^{\gamma p_j}$ are nonnegative and sum to $\gamma<1$.
Introducing a dummy coordinate $y_0=1$ with exponent $1-\gamma$ identifies
this monomial with a weighted geometric mean, which is concave on the positive
orthant.  Multiplication by the positive exponential factor in
\eqref{eq:centered-envelope} preserves concavity.  A pointwise infimum of
concave functions is concave because its hypograph is the intersection of the
corresponding convex hypographs.  Monotonicity follows because every exponent
$\gamma p_j$ is nonnegative.
\end{proof}
Let $c\in\R^S_{++}$ be any strictly positive objective weight and consider the optimization problem
\begin{equation}
\begin{aligned}
   \min_{y>0,\,q>0}\quad &-c^\top y\\
   \text{subject to}\quad
       &y-\mathsf A q=0,\\
       &q-m^C(y)\leq0.
\end{aligned}
\label{eq:convex-q-program}
\end{equation}
By Lemma~\ref{lem:envelope-concavity}, each component $q_{sa}-m^C_{sa}(y)$ is convex, so
\eqref{eq:convex-q-program} is a convex program.
The exactness argument below extends the value-space convex formulation of~\citet[Lemma~3.1 and
Theorem~4.1]{ref:grand-clement-24} by introducing the auxiliary
state-action variables $q$ and the equality $y=\mathsf A q$.

\begin{theorem}[Exactness of the lifted $Q$-formulation]
\label{thm:exactness}
Let $Q^\star_\alpha$ be the optimal regularized robust action-value \eqref{eq:def-Q-alpha-star}, $V^\star_\alpha$ the regularized robust state-value \eqref{eq:def:V:alpha:star}, and define
\begin{equation*}
 y^\star_s
   :=\exp\!\left(\frac{V^\star_\alpha(s)-C_s}{\alpha}\right),
 \qquad
 q^\star_{sa}
   :=\exp\!\left(\frac{Q^\star_\alpha(s,a)-C_s}{\alpha}\right).
 \label{eq:lifted-solution}
\end{equation*}
Then $(y^\star,q^\star)$ is the unique optimal solution of
\eqref{eq:convex-q-program}. Conversely, for any optimizer $y^\star$ and $q^\star$ to \eqref{eq:convex-q-program}, we can recover optimal regularized robust state-value and action-value functions via
\begin{equation*}
    V_\alpha^\star = C + \alpha \log y^\star, \quad Q_\alpha^\star(s,a) = C_s + \alpha \log  q^\star_{sa}.
\end{equation*}
\end{theorem}
\begin{proof}
First, \eqref{eq:soft-value} and \eqref{eq:centered-variables} imply
$y^\star=\mathsf A q^\star$. 
Exponentiating the Bellman equality
$Q^\star_\alpha=\Bop Q^\star_\alpha$ gives
$q^\star=m^C(y^\star)$.  Thus $(y^\star,q^\star)$ is feasible.
Now take any feasible $(y,q)$ and recover
\(
    Q_{sa}(q):=C_s+\alpha\log q_{sa}.
\)
Since $y=\mathsf A q$, equation \eqref{eq:soft-value} gives
$V_Q(s)=C_s+\alpha\log y_s$.  Taking logarithms in
$q\leq m^C(y)$ and using \eqref{eq:centered-envelope} yields
$Q\leq\Bop Q$.  Monotonicity of $\Bop$ therefore gives
\[
    Q\leq\Bop Q\leq\Bop^2Q\leq\cdots.
\]
By Lemma~\ref{lem:q-contraction}, $\Bop^nQ\to Q^\star_\alpha$ in sup-norm.
Consequently $Q\leq Q^\star_\alpha$, and exponentiation implies
$q\leq q^\star$ and $y=\mathsf A q\leq\mathsf A q^\star=y^\star$.
Because $c>0$, $c^\top y\leq c^\top y^\star$, so
$(y^\star,q^\star)$ is optimal.

If another feasible pair has the same objective value, strict positivity of
$c$ and $y\leq y^\star$ imply $y=y^\star$.  We already have
$q\leq q^\star$.  For each state,
\[
  0=y^\star_s-y_s
   =\sum_{a\in\mathcal{A}}\nu(a\mid s)(q^\star_{sa}-q_{sa}).
\]
Every summand is nonnegative and every $\nu(a\mid s)$ is strictly positive,
so $q=q^\star$.  This proves uniqueness.
The centered exponential mapping is bijective, so by uniqueness of the solution, solving~\eqref{eq:convex-q-program} recovers the regularized robust state- and action-value functions.
\end{proof}

The following lemma establishes that recentering preserves the represented values and primal feasibility.
\begin{lemma}[Exact primal recentering identities]
\label{lem:recentering}
For $y\in\R^S_{++}$, $q\in\R^{SA}_{++}$ and $\Delta\in\R^S$, define
\begin{equation}
  C^+:=C+\Delta,
  \qquad
  y_s^+:=\exp(-\Delta_s/\alpha)y_s,
  \qquad
  q_{sa}^+:=\exp(-\Delta_s/\alpha)q_{sa}.
  \label{eq:coordinate-transport}
\end{equation}
This transformation preserves the state- and action-values represented by~\eqref{eq:centered-variables}, and hence the policy~\eqref{eq:soft-policy}.
Moreover,
\begin{equation}
  m_{sa}^{C^+}(y^+)=\exp(-\Delta_s/\alpha)m_{sa}^C(y),
  \label{eq:envelope-transport}
\end{equation}
and the constraint residuals satisfy
\begin{equation}
  y_s^+-(\mathsf A q^+)_s
  =\exp(-\Delta_s/\alpha)\bigl(y_s-(\mathsf A q)_s\bigr),\quad
  q_{sa}^+-m_{sa}^{C^+}(y^+)
  =\exp(-\Delta_s/\alpha)\bigl(q_{sa}-m_{sa}^C(y)\bigr).
\label{eq:constraint-transport}
\end{equation}
Consequently, the transformation is a bijection between the feasible sets of~\eqref{eq:convex-q-program} for centers $C$ and $C^+$.
\end{lemma}

\begin{proof}
Taking logarithms in~\eqref{eq:coordinate-transport} proves that the represented values, and therefore the induced policy, are unchanged.
Substitution into~\eqref{eq:centered-envelope} gives~\eqref{eq:envelope-transport}, since
\[
  \exp(\gamma p^\top\Delta/\alpha)
  \prod_{j\in\Sset}\exp(-\gamma p_j\Delta_j/\alpha)=1
\]
and the remaining factor $\exp(-\Delta_s/\alpha)$ is independent of $p$.
The residual identities follow because $\mathsf A$ aggregates actions within each state, where the scaling factor is common to all actions.
Positivity of the scaling factors preserves feasibility, and the shift $-\Delta$ gives the inverse transformation.
\end{proof}

\subsection{Saddle point formulation and first-order operator}

Theorem~\ref{thm:exactness} establishes that solving the centered convex program~\eqref{eq:convex-q-program} recovers the optimal regularized action-value function $Q_\alpha^\star$ and hence an optimal policy $\pi^\star_\alpha$. 
To prepare the problem for numerical solution by primal-dual first-order methods, 
we state it as a convex-concave saddle point problem and identify its associated monotone operator.

Let $\mu\in\R^S$ be the multiplier associated with the equality constraint $y-\mathsf A q=0$, and let $\lambda\in\R_+^{SA}$ be the multiplier associated with the inequality constraint $q-m^C(y)\leq 0$. 
For a fixed center $C$, the Lagrangian is
\begin{equation}
\label{eq:lagrangian}
\Lagr_C(y,q,\mu,\lambda)
:=
-c^\top y
+\mu^\top(y-\mathsf A q)
+\lambda^\top\bigl(q-m^C(y)\bigr).
\end{equation}
It is convex in
$x=(y,q)\in\R_{++}^S\times\R_{++}^{SA}
$
and affine, hence concave, in
$u=(\mu,\lambda)\in\R^S\times\R_+^{SA}$.
The corresponding unrestricted saddle formulation is
\begin{equation}\label{eq:saddle:point:formulation}
\min_{(y,q)\in\R_{++}^S\times\R_{++}^{SA}}
\;
\sup_{(\mu,\lambda)\in\R^S\times\R_+^{SA}}
\Lagr_C(y,q,\mu,\lambda).
\end{equation}
This saddle representation is exact. Indeed, strict feasibility follows by taking any $q^0>0$, setting $y^0=\mathsf A q^0$, and scaling both variables by a sufficiently small scalar $t>0$. 
Since $m^C$ is positively homogeneous of degree $\gamma<1$,
\(
  m^C(ty^0)=t^\gamma m^C(y^0).
\)
Because $t^{\gamma-1}\to\infty$ as $t\downarrow0$, it follows that $tq^0<m^C(ty^0)$ component-wise for all sufficiently small $t$. Slater's condition therefore holds. 
Together with the existence of an optimal primal solution established in Theorem~\ref{thm:exactness}, Slater's condition implies strong duality and the existence of optimal Lagrange multipliers. 
Consequently, the Lagrangian~\eqref{eq:lagrangian} admits at least one saddle point whose primal component is $(y^\star,q^\star)$.

Whenever $m^C$ is differentiable at $y$, the first-order operator associated with the saddle point problem~\eqref{eq:saddle:point:formulation} for $z=(y,q,\mu,\lambda)$ is
\begin{equation}
\label{eq:saddle operator}
\begin{aligned}
F_C(z)
&:=
\bigl(
\nabla_y\Lagr_C,
\nabla_q\Lagr_C,
-\nabla_\mu\Lagr_C,
-\nabla_\lambda\Lagr_C
\bigr)
\\
&=
\Bigl(
-c+\mu-Jm^C(y)^\top\lambda,\,
-\mathsf A^\top\mu+\lambda,\,
-(y-\mathsf A q),\,
-(q-m^C(y))
\Bigr).
\end{aligned}
\end{equation}
Here, $Jm^C(y)\in\R^{SA\times S}$ denotes the Jacobian of
$m^C:\R_{++}^S\to\R_{++}^{SA}$, with entries
\[
\bigl[Jm^C(y)\bigr]_{(s,a),j}
=
\frac{\partial m^C_{sa}(y)}{\partial y_j}.
\]
Moreover,
\(
(\mathsf A^\top\mu)_{sa}
=
\nu(a\mid s)\mu_s.
\)
The signs reflect minimization in the primal variables $(y,q)$ and maximization in the dual variables $(\mu,\lambda)$.
We refer to $F_C$ as the \textit{saddle operator} and use the term \textit{oracle} for a procedure that, given an evaluation point $z$, returns $F_C(z)$ or an approximation to it.
An exact oracle returns $F_C(z)$, while the sampled oracle introduced later constructs an estimate from transition samples.

\subsection{Center-dependent compact domains}
\label{sec:compactification}

The saddle formulation \eqref{eq:saddle:point:formulation} is naturally posed over the positive orthant for the primal variables and unbounded domains for the multipliers. 
The first-order analysis developed below is instead carried out on a compact primal-dual domain. 
Compactness makes the restricted saddle gap and domain diameter finite, while the smoothness assumption in Section~\ref{sec:oracle-regularity} provides a uniform Lipschitz bound for the operator on this domain.
We therefore restrict the primal variables to positive, center-dependent boxes and the multipliers to bounded sets chosen to retain at least one saddle point.

Throughout the remainder of this section, $C\in\R^S$ denotes an arbitrary fixed center. 
Suppose that a certified bound $\varepsilon_C\geq0$ is available such that
\begin{equation}
\label{eq:center-error-bound}
    \norm{C-V_\alpha^\star}_\infty
    \leq \varepsilon_C.
\end{equation}
The adaptive warm start in Section~\ref{sec:method} applies this construction to the initial center and rebuilds the domains after each recentering. At the phase transition, the terminal center $\widehat C$ and its associated domains are frozen for refinement.

By the definition of the centered state-value variable $y_s^\star$  in Theorem~\ref{thm:exactness},
\eqref{eq:center-error-bound} implies
\begin{equation}
\label{eq:center-dependent-y-bound}
    \exp\left(-\frac{\varepsilon_C}{\alpha}\right)
    \leq y_s^\star
    \leq
    \exp\left(\frac{\varepsilon_C}{\alpha}\right),
    \qquad s\in\Sset.
\end{equation}
Furthermore, as shown in the proof of Theorem~\ref{thm:exactness}, $q^\star=m^C(y^\star)$.
Since every component $m^C_{sa}$ is monotone and positively homogeneous of degree $\gamma$, the preceding bounds give
\begin{equation}
\label{eq:center-dependent-q-bound}
    \exp\left(-\frac{\gamma\varepsilon_C}{\alpha}\right)
    m^C_{sa}(\one)
    \leq q_{sa}^\star
    \leq
    \exp\left(\frac{\gamma\varepsilon_C}{\alpha}\right)
    m^C_{sa}(\one),
    \qquad (s,a)\in\Sset\times\Aset.
\end{equation}
In particular, if $C=V_\alpha^\star$, then $y_s^\star=1$ and $q_{sa}^\star=\pi_\alpha^\star(a\mid s)/\nu(a\mid s)$ by~\eqref{eq:soft-policy}. 
Thus centering removes differences in state-value levels while retaining within-state differences between action values.

\paragraph{A computable center certificate.}
The weighted log-sum-exp in~\eqref{eq:soft-value} is nonexpansive in the sup-norm, so $\mathcal T_\alpha^V$ is a $\gamma$-contraction.
If $\|\widehat{\mathcal T}_\alpha^V C-\mathcal T_\alpha^V C\|_\infty\le\delta_{\mathrm{op}}$, the triangle inequality gives
\begin{equation}\label{eq:residual-center-error-bound}
 \|C-V_\alpha^\star\|_\infty
 \le\frac{\|\mathcal T_\alpha^V C-C\|_\infty}{1-\gamma}
 \le\frac{\widehat r_B(C)+\delta_{\mathrm{op}}}{1-\gamma}
 =:\overline\varepsilon_C,
\end{equation}
where $\widehat r_B(C):=\|\widehat{\mathcal T}_\alpha^V C-C\|_\infty$.
Thus we may take $\varepsilon_C=\overline\varepsilon_C$ in~\eqref{eq:center-error-bound}, with $\delta_{\mathrm{op}}=0$ for an exact evaluation.

With the bound \eqref{eq:center-error-bound}, we can now explicitly construct a compact set containing the optimal primal variables. 
For a fixed log-scale safety margin $\xi>0$, define
\begin{equation}
\label{eq:center-dependent-primal-boxes}
\begin{aligned}
\mathcal Y_C
&:=
\left[
    \exp\left(-\frac{\varepsilon_C}{\alpha}-\xi\right),
    \exp\left( \frac{\varepsilon_C}{\alpha}+\xi\right)
\right]^S,
\\
\mathcal Q_C
&:=
\prod_{(s,a)\in\Sset\times\Aset}
\left[
    m^C_{sa}(\one)
    \exp\left(-\frac{\gamma\varepsilon_C}{\alpha}-\xi\right),
    \;
    m^C_{sa}(\one)
    \exp\left( \frac{\gamma\varepsilon_C}{\alpha}+\xi\right)
\right],
\\
\Xset_C
&:=
\mathcal Y_C\times\mathcal Q_C.
\end{aligned}
\end{equation}
Equations~\eqref{eq:center-dependent-y-bound} and~\eqref{eq:center-dependent-q-bound}, together with $\xi>0$, imply
\(
    (y^\star,q^\star)\in\operatorname{int}\Xset_C.
\)
The margin $\xi$ provides additional strict containment in log scale, whereas the certified Bellman evaluation error is already incorporated through $\delta_{\mathrm{op}}$ in \eqref{eq:residual-center-error-bound}. 
A smaller certificate $\varepsilon_C$ yields exponentially tighter admissible ranges for the centered variables.
For later use, denote the smallest and largest coordinate bounds in \eqref{eq:center-dependent-primal-boxes} by
\begin{equation}
\label{eq:scalar-primal-bounds}
\begin{aligned}
\underline y_C
&:=
\exp\left(-\frac{\varepsilon_C}{\alpha}-\xi\right),
&
\overline y_C
&:=
\exp\left( \frac{\varepsilon_C}{\alpha}+\xi\right),
\\
\underline q_C
&:=
\min_{(s,a)\in\Sset\times\Aset}
m^C_{sa}(\one)
\exp\left(-\frac{\gamma\varepsilon_C}{\alpha}-\xi\right),
&
\overline q_C
&:=
\max_{(s,a)\in\Sset\times\Aset}
m^C_{sa}(\one)
\exp\left( \frac{\gamma\varepsilon_C}{\alpha}+\xi\right).
\end{aligned}
\end{equation}
To obtain a finite restricted saddle gap, choose
$B_\mu,B_\lambda>0$ and define
\begin{equation*}
\label{eq:compact-saddle-domain}
\mathcal U_C
:=
[-B_\mu,B_\mu]^S
\times
[0,B_\lambda]^{SA},
\qquad
\mathcal Z_C
:=
\Xset_C\times\mathcal U_C.
\end{equation*}
For the fixed center $C$, define
\[
    M_C
    :=\frac{\norm{c}_1}{1-\gamma}
      \exp\!\left(\frac{2\varepsilon_C}{\alpha}\right).
\]
Choose a margin $\rho>0$ for the multiplier bounds and set
\begin{equation}
    B_\mu=B_\lambda=M_C+\rho.
    \label{eq:multiplier-caps}
\end{equation}
These computable bounds place an unrestricted saddle multiplier strictly inside $\mathcal U_C$.

\begin{proposition}[Constructive saddle multipliers]
\label{prop:constructive-multipliers}
Suppose that~\eqref{eq:center-error-bound} holds.
The unrestricted Lagrangian~\eqref{eq:lagrangian} admits a saddle multiplier $u^\star=(\mu^\star,\lambda^\star)$ associated with $(y^\star,q^\star)$ such that
\begin{equation*}
    \mu_s^\star\ge c_s>0,
    \quad
    \lambda_{sa}^\star=\nu(a\mid s)\mu_s^\star>0,
\quad
\text{and}
\quad
    \norm{\mu^\star}_\infty\le M_C,
    \qquad
    \norm{\lambda^\star}_\infty\le M_C.
\end{equation*}
\end{proposition}
The proof is given in Appendix~\ref{app:multiplier-caps}.
We have established that the chosen primal and dual domains contain an unrestricted saddle point, which remains a saddle point of the compact problem
\begin{equation}
\label{eq:saddle:point:formulation:cpct}
\min_{(y,q)\in\mathcal{X}_C}\;\max_{(\mu,\lambda)\in\mathcal{U}_C}\Lagr_C(y,q,\mu,\lambda).
\end{equation}
In particular, it has the same optimal value as the unrestricted saddle formulation and admits the exact primal solution $(y^\star,q^\star)$.

\section{A two-phase primal--dual method}
\label{sec:method}
The centered exponential formulation~\eqref{eq:centered-variables} makes the numerical scale of the primal variables depend on the center $C$.
Large offsets between the center and the represented values, relative to $\alpha$, can produce very large or very small coordinates.
We address this numerical difficulty in two phases, first adapting the center and then refining the solution with the center fixed.
The split separates adaptation of the numerical scale from refinement of the optimization accuracy. 

In Phase~I, we advance the primal-dual iterates using  operator extrapolation (OE).
A Bellman-residual test accepts damped center updates toward the current represented state value when they reduce the center-error certificate (Proposition~\ref{prop:certified-warmstart}).
The certified domain is rebuilt after each accepted center update. 
The warm start stops when the certificate reaches its target or the iteration budget for the warm start is exhausted.

In Phase~II, the terminal center $\widehat C$ and its associated domain $\mathcal Z_{\widehat C}$ remain fixed.
We initialize the refinement at the projected warm-start point $z_0^{\mathrm r}\in\mathcal Z_{\widehat C}$.
All iterates remain in this domain but need not satisfy the Bellman constraints in~\eqref{eq:convex-q-program}.
We apply either OE~\citep{kotsalis2022operator} or Mirror-Prox~\citep{nemirovski2004prox} for $T$ iterations.
We analyze the full average $\overline z_T$ defined below.
Schematically, the two phases are 
\[
(C^{(0)},z_0)
\;\xrightarrow[\text{moving center}]{\text{Phase I: adaptive warm start}}\;
(\widehat C,z_0^r,\mathcal Z_{\widehat C})
\;\xrightarrow[\text{fixed }F_{\widehat C}]
{\text{Phase II: OE or Mirror-Prox}}\;
\overline z_T .
\]

\subsection{Gradient oracle evaluation and mirror updates}
\label{sec:oracle-regularity}

Fix a center $C$ and the corresponding compact domain $\mathcal Z_C$ from Section~\ref{sec:compactification}.
We specify how to evaluate the saddle operator and construct the mirror updates used below.
The convergence guarantees require the smoothness assumption stated below on the frozen refinement domain associated with $C=\widehat C$.

The nonlinear terms of the saddle operator are determined by the robust envelope $m^C$ and its Jacobian.
Differentiability of the envelope depends on the regularity of the worst-case transition selection. 
Specifically, if the minimizing transition $p^\star_{sa}(y)$ in \eqref{eq:centered-envelope} is unique, Danskin's theorem~\citep[Section~B.5]{bertsekas1999nonlinear} gives
\begin{equation}
  \frac{\partial m^C_{sa}(y)}{\partial y_j}
  =m^C_{sa}(y)\frac{\gamma p^\star_{sa,j}(y)}{y_j}, \qquad j\in \mathcal{S}.
  \label{eq:envelope-gradient}
\end{equation}
The compact bound derived in Section~\ref{sec:compactification} ensures that 
\(
    y_j\geq\underline y_C>0
\)
so the denominator in~\eqref{eq:envelope-gradient} is uniformly bounded away from zero on $\mathcal Y_C$.  
If the minimizing transition is not unique, the same expression obtained from any minimizer is a supergradient of the concave envelope, but the resulting operator may be set-valued.  Our convergence results below rely on the following smoothness assumption.

\begin{assumption}[Smoothness of the robust envelope]
\label{ass:smooth-oracle}
For every $(s,a)\in\Sset\times\Aset$, the function $y\mapsto m^C_{sa}(y)$, defined in \eqref{eq:centered-envelope}, is continuously differentiable on an open neighborhood of $\mathcal Y_C$ contained in $\mathbb R_{++}^S$. 
Moreover, there exists $L_J<\infty$ such that
\[
  \norm{Jm^C(y)-Jm^C(y')}_2
  \leq L_J\norm{y-y'}_2
  \qquad
  \text{for all }y,y'\in\mathcal Y_C.
\]
\end{assumption}  

Assumption~\ref{ass:smooth-oracle} ensures that the saddle operator $F_C$ defined in \eqref{eq:saddle operator} is single-valued and Lipschitz continuous on the compact domain $\mathcal Z_C$, while the convexity-concavity of $\Lagr_C$ implies its monotonicity; see~\citet{rockafellar1970monotone}.

The compact domain saddle problem~\eqref{eq:saddle:point:formulation:cpct} is therefore equivalently represented by the monotone variational inequality
\begin{equation}\label{eq:VI}
  \text{find }z^\star\in\mathcal Z_C
  \quad\text{such that}\quad
  \left\langle F_C(z^\star),z-z^\star\right\rangle\geq0
  \qquad\text{for every }z\in\mathcal Z_C.
\end{equation}

To approximate the solution of this variational inequality through Bregman-prox methods, the geometry of the update steps has to be specified.
The geometry is consequential because the variable blocks have different domains and numerical scales. 

\paragraph{Mixed distance-generating function.}
The two refinement methods we propose both use a prox map to turn an operator direction into a new iterate. 
We choose its geometry to match the variable blocks:
negative entropy produces multiplicative updates for the positive exponential coordinates $(y,q)$, while quadratic terms produce projected additive updates for the multipliers $(\mu,\lambda)$.
The same geometry supplies the distance terms used in the convergence analysis.

For $z=(y,q,\mu,\lambda)$, define
\[
\Psi_{\eta,\beta}(z)
:=
\frac{1}{\eta}
\left[
  \sum_{s\in\Sset}(y_s\log y_s-y_s)
  +
  \sum_{s\in\Sset,\,a\in\Aset}(q_{sa}\log q_{sa}-q_{sa})
\right]
+
\frac{1}{2\beta}
\left(
  \norm{\mu}_2^2+\norm{\lambda}_2^2
\right),
\]
where $\eta,\beta>0$ control the primal and dual update scales.
Its Bregman divergence,
\begin{equation}
\label{eq:bregman-divergence}
D_{\eta,\beta}(w,z)
:=
\Psi_{\eta,\beta}(w)-\Psi_{\eta,\beta}(z)
-\ip{\nabla\Psi_{\eta,\beta}(z)}{w-z},
\end{equation}
measures the proximity penalty in each update.
For $w=(\widetilde y,\widetilde q,\widetilde\mu,\widetilde\lambda)$, it takes the explicit form
\[
\begin{aligned}
D_{\eta,\beta}(w,z)
={}&
\frac{1}{\eta}
\left[
  \sum_{s\in\Sset}d_{\mathrm{ent}}(\widetilde y_s,y_s)
  +
  \sum_{s\in\Sset,\,a\in\Aset}
  d_{\mathrm{ent}}(\widetilde q_{sa},q_{sa})
\right]
+
\frac{1}{2\beta}
\left(
  \norm{\widetilde\mu-\mu}_2^2
  +
  \norm{\widetilde\lambda-\lambda}_2^2
\right),
\end{aligned}
\]
where
\(
d_{\mathrm{ent}}(a,b):=a\log(a/b)-a+b,
\)
for $a,b>0$.

\paragraph{Resulting prox update.}
For a direction $g=(g^y,g^q,g^\mu,g^\lambda)$, define
\begin{equation}
\prox_z(g)
:=
\arg\min_{w\in\mathcal Z_C}
\left\{
  \ip{g}{w}+D_{\eta,\beta}(w,z)
\right\}.
\label{eq:prox-map}
\end{equation}
The linear term favors movement in the direction $-g$, while the Bregman term limits movement away from $z$.
Strong convexity ensures that the minimizer is unique.
Since both the domain and the divergence are separable, the update has the closed form
\begin{equation}
\label{eq:separated-prox-mapping}
\begin{aligned}
[\prox_z(g)]_y
&=
\clip_{\mathcal Y_C}
\left[y\odot\exp(-\eta g^y)\right], \quad 
[\prox_z(g)]_\mu
=
\Pi_{[-B_\mu,B_\mu]^S}
\left(\mu-\beta g^\mu\right),\\
[\prox_z(g)]_q
&=
\clip_{\mathcal Q_C}
\left[q\odot\exp(-\eta g^q)\right], \quad
[\prox_z(g)]_\lambda
=
\Pi_{[0,B_\lambda]^{SA}}
\left(\lambda-\beta g^\lambda\right).
\end{aligned}
\end{equation}
Here, $\odot$ refers to componentwise multiplication, $\clip$ denotes coordinatewise clipping to the indicated box, and $\Pi$ denotes Euclidean projection.
Thus each prox step requires only multiplicative primal updates and projected additive dual updates.
For $g=F_C(z)$, the dual updates are projected ascent steps for the Lagrangian, because the dual blocks of $F_C$ contain the negative Lagrangian gradients.
The following KL-ambiguity set example gives an explicit oracle and sufficient conditions for Assumption~\ref{ass:smooth-oracle}.
\begin{example}[Rectangular KL ambiguity sets]
\label{ex:kl-ambiguity}
For each $(s,a)$, let $p^0_{sa}\in\Delta(\Sset)$ be a nominal transition probability mass function and fix a radius $\delta_{sa}\geq 0$.
We consider the $(s,a)$-specific ambiguity set
\begin{equation*}
  \Pset_{sa}^{\mathrm{KL}}
  :=
  \left\{
    p\in\Delta(\Sset):
    \KL(p\Vert p^0_{sa})
    =
    \sum_{j\in\Sset}
    p_j\log\!\left(\frac{p_j}{p^0_{sa,j}}\right)
    \leq\delta_{sa}
  \right\},
  \label{eq:kl-ambiguity-set}
\end{equation*}
where we use the conventions $0\log(0/q):=0$ for $q>0$, $0\log(0/0):=0$, and $p\log(p/0):=+\infty$ for $p>0$. 
The product of these sets, $\Pset^{\mathrm{KL}}:= \prod_{(s,a)\in\Sset\times\Aset}\Pset_{sa}^{\mathrm{KL}}$, gives an $(s,a)$-rectangular ambiguity model, so the inner transition minimization decomposes over state-action pairs.
Denote the nominal support as
\[
I_{sa}:=\operatorname{supp}(p^0_{sa})
       =\{j\in\Sset:p^0_{sa,j}>0\}.
\]
Every element $p\in\Pset_{sa}^{\mathrm{KL}}$ assigns zero probability to states outside $I_{sa}$.
Its support may be a strict subset of $I_{sa}$.
To evaluate the robust continuation value, according to \eqref{eq:centered-variables}, define the implied value function represented by $y$ as $v^C(y):=C+\alpha\log y$ and let
\begin{equation}
\label{eq:worst-case-value}
       \phi_{sa}(v)
   :=\min_{p\in\Pset_{sa}^{\mathrm{KL}}}p^\top v.
\end{equation}
Then the centered robust envelope defined in~\eqref{eq:centered-envelope} is expressed as
\begin{equation*}
   m^C_{sa}(y)
   =
   \exp\!\left(
      \frac{r_{sa}-C_s+\gamma\phi_{sa}(v^C(y))}{\alpha}
   \right).
   \label{eq:kl-centered-envelope}
\end{equation*}
We now give explicit sufficient conditions for
Assumption~\ref{ass:smooth-oracle}.

\begin{proposition}
    \label{prop:KL-sufficient-smoothness}
    Suppose that, for every $(s,a)$ with $\delta_{sa}>0$
and $|I_{sa}|\geq2$,
\begin{equation*}
    \delta_{sa}<\delta_{sa}^{\mathrm{face}}
    :=
    \min_{j\in I_{sa}}
    \left[-\log\!\left(1-p^0_{sa,j}\right)\right],
    \qquad
    \max_{j\in I_{sa}} C_j-\min_{j\in I_{sa}} C_j
    >
    2(\varepsilon_C+\alpha\xi),
\end{equation*}
where $\varepsilon_C$ and $\xi$ are the parameters defining
$\mathcal Y_C$ in~\eqref{eq:center-dependent-primal-boxes}.
Then Assumption~\ref{ass:smooth-oracle} holds.
\end{proposition}
Under the conditions of
Proposition~\ref{prop:KL-sufficient-smoothness}, for every
$(s,a)$ with $\delta_{sa}>0$ and $|I_{sa}|\geq2$, and every
$y\in\mathcal Y_C$, the optimization problem defining
$\phi_{sa}(v^C(y))$ in~\eqref{eq:worst-case-value} has a
unique minimizer.
Denote this worst-case next-state distribution by
\(
p^\star_{sa}(y)
:=
\operatorname*{arg\,min}_{p\in\Pset_{sa}^{\mathrm{KL}}}
p^\top v^C(y).
\)
It is given by the exponential-tilt formula
\begin{equation}
p^\star_{sa,j}(y)
=
\frac{p^0_{sa,j}\exp\!\left(-v_j^C(y)/\tau_{sa}(y)\right)}
{\displaystyle\sum_{\ell\in I_{sa}}p^0_{sa,\ell}\exp\!\left(-v_\ell^C(y)/\tau_{sa}(y)\right)},
\qquad j\in I_{sa},
\label{eq:kl-worst-case-transition}
\end{equation}
where $\tau_{sa}(y)>0$ and $p^\star_{sa,j}(y)=0$ outside $I_{sa}$.
The transition temperature $\tau_{sa}(y)$ may vary with
$(s,a)$ and $y$, whereas the policy regularization parameter $\alpha$ is fixed.
Specifically, $\tau_{sa}(y)$ is the unique solution of
\(
\KL\!\left(p^\star_{sa}(y)\Vert p^0_{sa}\right)=\delta_{sa},
\)
so the inner minimization reduces to a one-dimensional root search; see also~\citet{hu2013kullback}.
Substitution into~\eqref{eq:envelope-gradient} gives the derivative required by the saddle oracle.
If $\delta_{sa}=0$ or $|I_{sa}|=1$, the ambiguity set is a singleton and $p^\star_{sa}(y)=p^0_{sa}$.
\begin{proof}[Proof outline]
For each state--action pair with $\delta_{sa}>0$ and $|I_{sa}|\geq2$, the radius condition keeps the KL ball away from the boundary of its nominal-support simplex, while the center-separation condition excludes constant continuation values throughout $\mathcal Y_C$.
These conditions ensure a unique minimizing transition with positive temperature.
The KL divergence of the exponential tilt has a strictly negative temperature derivative, so the implicit function theorem gives smooth dependence of the temperature, optimizer, and envelope on a neighborhood of $\mathcal Y_C$.
The envelope's Hessian is therefore bounded on this compact, convex box, yielding a Lipschitz gradient.
In the singleton cases, smoothness is immediate.
The complete proof is given in Appendix~\ref{app:KL-regularity}.
\end{proof}

\end{example}

\subsection{Adaptive recentering warm start}
\label{sec:adaptive-recentering}

The goal of the warm start in Phase~I is to obtain a center with a smaller certified error bound and hence tighter bounds on the exponential state coordinates. It is concisely summarized in Algorithm~\ref{alg:warmup-overview} (and in Algorithm~\ref{alg:warmup} with more details).
We perform OE updates and accept a damped recentering when the Bellman-error certificate of the represented state value is sufficiently small relative to the stored center-error  bound.

Between recenterings, the center $C$ and domain $\mathcal Z$ remain fixed.
For consecutive iterates within such an interval, the OE update takes the form
\begin{equation} \label{eq:one:OE:update}
  z_{k+1}
  =
  \prox_{z_k}\!
  \left(
    2F_C(z_k)-F_C(z_{k-1})
  \right).
\end{equation}
At initialization ($k=0$) and at the start of a new interval following recentering, we perform the iterate update using the direction $F_C(z_k)$ without extrapolation.
The prox map is taken over the current domain, with update scales held fixed until the next recentering.

To check the Bellman error certificate, denote again the state value implied by the primal variable $y$ as $v^C(y)=C+\alpha \log y$. 
Let $a_{\mathrm{rec}}\in(0,1)$ be a threshold parameter. 
We initialize at center $C^{(0)}$ with a valid center-error bound $E_0$, i.e., $\|C^{(0)}-V_\alpha^\star\|_\infty\le E_0$.
To decide whether to recenter, we compare the stored error bound $E$ for the current center with the following error bound for the candidate $v^C(y)$ 
$$
\overline{\varepsilon}_v:=\frac{\|\mathcal T^V_\alpha v^C(y)-v^C(y)\|_\infty}{1-\gamma}.
$$
Importantly, the definition of $m^C(y)$ gives $\mathcal T^V_\alpha v^C(y)=C+\alpha\log(\mathsf A m^C(y))$, and $\overline{\varepsilon}_v=\frac{\alpha}{1-\gamma}\|\log y - \log(\mathsf A m^C(y))\|_\infty.$ 
Since $m^C(y)$ is calculated for the operator call, the error certificate needs no additional worst-case transition calculation. 
If the error certificate is at most an $a_{\mathrm{rec}}$-fraction of $E$, i.e., 
\begin{equation}
\label{eq:certified-warmstart-trigger}
\overline{\varepsilon}_v\le a_{\mathrm{rec}}E,
\end{equation}
we recenter with a damped shift towards $v^C(y)$ with damping factor $\theta\in(0,1]$.
The new center and its error certificate are
\begin{equation}
\label{eq:certified-warmstart-update}
     C^+=(1-\theta)C+\theta v^C(y),\qquad
     E^+=(1-\theta)E+\theta \overline{\varepsilon}_v,
\end{equation}
which corresponds to a center shift of $\Delta_s=\theta\alpha\log y_s$ in state $s\in\Sset$ in Lemma~\ref{lem:recentering}.
To preserve the represented state and action values under the new center, update the primal variables to
\[
y^+_s=y^{1-\theta}_s,\qquad q^+_{sa}=q_{sa}y_s^{-\theta}, \quad s\in\Sset.
\]
For $\theta=1$, this gives $C^+=v^C(y)$ and $y^+=\one$ exactly.

After each recentering, construct the new domain $\mathcal Z^+$ using the new center and certificate $(C^+,E^+)$ according to the bounds of Section~\ref{sec:compactification}.

The primal coordinate change preserves the represented values exactly, and the next prox step enforces the new domain bounds. 
Recentering changes the Jacobian of the robust envelope and can increase the primal stationarity residual if the dual variables are kept unchanged. 
We therefore reset the dual variables toward a target derived from the primal stationarity conditions of the recentered Lagrangian. 
The dual reset and the detailed implementation are specified in Appendix~\ref{app:certified-warmstart}.

Algorithm~\ref{alg:warmup-overview} summarizes Phase~I.
The index $j$ counts accepted recenterings, while $K_{\mathrm w}$ bounds the total number of OE updates across all centers. 
The detailed implementation is given in Algorithm~\ref{alg:warmup}.
\begin{algorithm}[t]
\caption{Adaptive recentering in Phase~I: overview}
\label{alg:warmup-overview}
\begin{algorithmic}[1]
\Require Initial center $C^{(0)}$, certificate $E_0$,
         $z_0\in\mathcal Z^{(0)}$, $\theta$,
         $a_{\mathrm{rec}}$, $\varepsilon_{\mathrm{ctr}}$,
         $K_{\mathrm w}$.
\State $j \gets 0,\ z \gets z_0$. Compute $\bar{\varepsilon}_v$ at $z_0$.
\While{$E_j>\varepsilon_{\mathrm{ctr}}$}
    \While{$\overline{\varepsilon}_v>a_{\mathrm{rec}}E_j$}
        \State \textbf{If} the OE budget is exhausted,
               terminate Phase~I.
        \State Perform one OE update and recompute
               $\overline{\varepsilon}_v$.
    \EndWhile
    \State Update $(C^{(j+1)},E_{j+1})$ by
           \eqref{eq:certified-warmstart-update}
           and rebuild $\mathcal Z^{(j+1)}$.
    \State Rescale the primal variables and reset
           the multipliers.
    \State $j\gets j+1$.
\EndWhile
\State \Return $(C^{(j)},E_j,\mathcal Z^{(j)},
       \Pi_{\mathcal Z^{(j)}}(z))$.
\end{algorithmic}
\end{algorithm}

\begin{proposition}[Certified warm start]
\label{prop:certified-warmstart}
Consider a run of Algorithm~\ref{alg:warmup-overview} with acceptance threshold $a_{\mathrm{rec}}\in(0,1)$ and damping constant $\theta\in(0,1]$. Then the following properties hold.
\begin{enumerate}[label=(\roman*),leftmargin=*]
\item\label{item:prop:warmstart:i} For every completed recentering $j\in\mathbb{N}$,
\begin{equation}
  \norm{C^{(j)}-V_\alpha^\star}_\infty
  \leq E_j
  \leq
  \bigl[1-\theta(1-a_{\mathrm{rec}})\bigr]^j E_0.
  \label{eq:certified-warmstart-contraction}
\end{equation}
In particular, the state-coordinate bounds satisfy
$\overline y^{(j)}/\underline y^{(j)}
=\exp(2E_j/\alpha+2\xi)$.
\item \label{item:prop:warmstart:ii} Suppose that, at every center $C^{(j)}$ visited by the warm start, including $C^{(0)}$, the envelope $m^{C^{(j)}}$ is continuously differentiable on an open neighborhood of $\mathcal Y^{(j)}$ in $\R_{++}^S$.
On each fixed-center interval on which OE updates are performed, suppose that $F_{C^{(j)}}$ has a finite Euclidean Lipschitz bound $L_{2,j}>0$ on $\mathcal Z^{(j)}$ and that the fixed step sizes $\eta_j,\beta_j$ in~\eqref{eq:one:OE:update} satisfy
\begin{equation}
  L_{2,j}\max\left\{
    \frac{\eta_j}{\sigma_{\mathrm p,j}},
    \beta_j
  \right\}
  <\frac12,
  \qquad
  \sigma_{\mathrm p,j}
  :=\frac{1}{
    \max\{\overline y^{(j)},\overline q^{(j)}\}
  },
  \label{eq:certified-warmstart-step}
\end{equation}
where $\overline q^{(j)}:=\max_{(s,a)\in\Sset\times\Aset}\overline q_{sa}^{(j)}$ is the largest action-coordinate upper bound. Then for any $\varepsilon_{\mathrm{ctr}}>0$, with $K_{\mathrm{w}}=\infty$,
the warm start terminates after finitely many OE updates and returns
\[
  \norm{\widehat C-V_\alpha^\star}_\infty
  \leq\widehat E
  \leq\varepsilon_{\mathrm{ctr}}.
\]
\end{enumerate}
\end{proposition}

The proof is given in Appendix~\ref{app:certified-warmstart}.
Even when the robust envelope is nonsmooth, Assertion~\ref{item:prop:warmstart:i} bounds the error of the current center $C^{(j)}$ after $j$ accepted recenterings.
Several OE updates may be needed between successive recenterings.
Under the additional smoothness and step-size conditions of Assertion~\ref{item:prop:warmstart:ii},
the warm start reaches the target $E_j\leq\varepsilon_{\mathrm{ctr}}$ after finitely many OE updates when $K_{\mathrm{w}}=\infty$.

\FloatBarrier

\subsection{Fixed-center refinement}
\label{sec:fixed-center-refinement}

After the warm start (Phase I), we now analyze Phase II of the proposed scheme. For this,
we freeze the center $C=\widehat C$ and the associated primal-dual domain $\mathcal Z_{\widehat C}$.
Throughout the remainder of Section~\ref{sec:method} and the corresponding appendix proofs, we suppress the dependence on $C$ in the notation for the envelope, Lagrangian, saddle operator, domains, gap, and associated bounds and constants.

Both refinement methods use the prox map~\eqref{eq:prox-map} on the fixed domain $\mathcal Z$ and start from the same point $z_0^{\mathrm r}\in\mathcal Z$.
We use method-specific superscripts to distinguish the two resulting trajectories.

\paragraph{One-call operator extrapolation (OE).}
We use the unit-extrapolation specialization of the operator-extrapolation method of~\citet[Algorithm~1]{kotsalis2022operator}. 
For this, we initialize
\[
    z_{-1}^{\mathrm{OE}}
    =
    z_0^{\mathrm{OE}}
    :=
    z_0^{\mathrm r},
\]
and, for $k=0,\ldots,T-1$, set
\begin{equation}
    z_{k+1}^{\mathrm{OE}}
    =
    \prox_{z_k^{\mathrm{OE}}}
    \left(
        2F(z_k^{\mathrm{OE}})
            -F(z_{k-1}^{\mathrm{OE}})
    \right).
    \label{eq:oe-refinement}
\end{equation}
The initialization makes the extrapolation term vanish at $k=0$, so the first update is an ordinary prox step. 
Thereafter, caching $F(z_{k-1}^{\mathrm{OE}})$ leaves only one new operator evaluation and one prox step per iteration.
The output used in the convergence analysis is the average of the updated points,
\begin{equation}
    \overline z_T^{\mathrm{OE}}
    =
    \bigl(
        \overline x_T^{\mathrm{OE}},
        \overline u_T^{\mathrm{OE}}
    \bigr)
    :=
    \frac{1}{T}
    \sum_{k=0}^{T-1}z_{k+1}^{\mathrm{OE}}.
    \label{eq:oe-average}
\end{equation}

\paragraph{Two-call Mirror-Prox (MP).}
As a two-call alternative, the Mirror-Prox method of~\citet{nemirovski2004prox} first evaluates a predictor point and then uses the operator at that point to form the corrected iterate. 
Set $z_0^{\mathrm{MP}}:=z_0^{\mathrm r}$ and, for $k=0,\ldots,T-1$, compute
\begin{equation}
\begin{aligned}
    \tilde z_k^{\mathrm{MP}}
    =
    \prox_{z_k^{\mathrm{MP}}}
    \bigl(F(z_k^{\mathrm{MP}})\bigr),
    \qquad
    z_{k+1}^{\mathrm{MP}}
    =
    \prox_{z_k^{\mathrm{MP}}}
    \bigl(F(\tilde z_k^{\mathrm{MP}})\bigr).
\end{aligned}
\label{eq:mirror-prox}
\end{equation}
Both prox steps use the same base point $z_k^{\mathrm{MP}}$, with the second step serving as a correction from $z_k^{\mathrm{MP}}$, rather than a further step from $\tilde z_k^{\mathrm{MP}}$. 
The output used in the convergence analysis is the average of the predictor points,
\begin{equation}
    \overline z_T^{\mathrm{MP}}
    =
    \bigl(
        \overline x_T^{\mathrm{MP}},
        \overline u_T^{\mathrm{MP}}
    \bigr)
    :=
    \frac{1}{T}
    \sum_{k=0}^{T-1}\tilde z_k^{\mathrm{MP}}.
    \label{eq:mp-average}
\end{equation}

\paragraph{Oracle cost.}
Each evaluation of $F$ uses the robust envelope and its Jacobian, as shown in~\eqref{eq:saddle operator}.
By~\eqref{eq:envelope-gradient}, when the minimizing transition is unique, the same inner solve supplies the envelope value and the corresponding Jacobian row.
Operator extrapolation uses one operator evaluation and one prox step per iteration, whereas Mirror-Prox uses two of each.
Although neither recursion displays a separate scalar step size, the primal and dual update scales $\eta$ and $\beta$ are incorporated into the Bregman divergence $D_{\eta,\beta}$.

\subsection{Fixed-center convergence and error guarantees}
\label{sec:convergence}
We now bound the restricted saddle gap of the Phase II averages.
For $z=(x,u)\in\mathcal Z$, define the restricted primal-dual gap by
\begin{equation}
\Gap(x,u)
:=
\max_{u'\in\mathcal U}
\Lagr(x,u')
-
\min_{x'\in\mathcal X}
\Lagr(x',u).
\label{eq:restricted-saddle-gap}
\end{equation}
Equivalently,
\[
\begin{aligned}
\Gap(x,u)
={}&
\left[
\max_{u'\in\mathcal U}
\Lagr(x,u')
-
\Lagr(x,u)
\right]
+
\left[
\Lagr(x,u)
-
\min_{x'\in\mathcal X}
\Lagr(x',u)
\right].
\end{aligned}
\]
Thus, the gap measures the sum of maximal primal and dual improvements on the compact domain. 
The gap is nonnegative and provides an optimality certificate:
a pair $(x^\star,u^\star)\in\mathcal Z$ with
$\Gap(x^\star,u^\star)=0$ solves the compact saddle point
problem~\eqref{eq:saddle:point:formulation:cpct}.
At such a pair, neither the primal minimization nor the dual
maximization admits any improvement while the other variable
is held fixed.

For the common refinement initialization, given the Bregman divergence~\eqref{eq:bregman-divergence}, define the initial Bregman bound
\[
\Omega^2(z_0^{\mathrm r})
:=
\max_{z\in\mathcal Z}
D_{\eta,\beta}(z,z_0^{\mathrm r}).
\]
This quantity is finite because $\mathcal Z$ is compact.
Recall Assumption~\ref{ass:smooth-oracle} and let $L_{\eta,\beta}$ denote a Lipschitz constant of the saddle operator $F$ with respect to the scaled norm and its dual defined in Appendix~\ref{app:convergence-deterministic}.
This norm is chosen so that $\Psi_{\eta,\beta}$ is $1$-strongly convex.
The primal and dual step sizes $\eta$ and $\beta$ are incorporated into the prox geometry, so the conditions on $L_{\eta,\beta}$ below specify admissible combinations of these step sizes.
The appendix also provides sufficient choices of these parameters in terms of a Euclidean Lipschitz bound.

The following theorem states the step-size conditions under which the two fixed-center refinement methods achieve an $O(1/T)$ bound on the restricted primal-dual gap of their respective averaged iterates. 
It specializes the established analyses of Mirror-Prox \citep{nemirovski2004prox} and operator extrapolation \citep{kotsalis2022operator} to our saddle formulation and mixed
Bregman geometry. 
The proof, including the verification of the step-size conditions and the derivation of the gap bounds, is given in Appendix~\ref{app:convergence-deterministic}.

\begin{theorem}[Fixed-center ergodic restricted-gap bounds]
\label{thm:fixed-center-rate}
Suppose Assumption~\ref{ass:smooth-oracle} holds for the frozen center $\widehat C$.
Initialize both refinement methods at $z_0^{\mathrm{OE}}=z_0^{\mathrm{MP}}=z_0^{\mathrm r}$.
The following statements hold.

\begin{enumerate}[label=(\roman*),leftmargin=*]
\item \textbf{Operator extrapolation.}
\label{part:oe-rate}
Set $z_{-1}^{\mathrm{OE}}=z_0^{\mathrm r}$ and generate the iterates by~\eqref{eq:oe-refinement}.
If
$L_{\eta,\beta}\leq\frac12$,
then the average $\overline z_T^{\mathrm{OE}}$ of the updated iterates, defined in~\eqref{eq:oe-average}, satisfies
\begin{equation}
\Gap
\left(\overline x_T^{\mathrm{OE}},\overline u_T^{\mathrm{OE}}\right)
\leq
\frac{\Omega^2(z_0^{\mathrm r})}{T}.
\label{eq:oe-gap-rate}
\end{equation}

\item \textbf{Mirror-Prox.}
\label{part:mp-rate}
Generate the iterates and predictor points by~\eqref{eq:mirror-prox}.
If
$L_{\eta,\beta}\leq1$,
then the average $\overline z_T^{\mathrm{MP}}$ of the predictor points, defined in~\eqref{eq:mp-average}, satisfies
\begin{equation}
\Gap
\left(\overline x_T^{\mathrm{MP}},\overline u_T^{\mathrm{MP}}\right)
\leq
\frac{\Omega^2(z_0^{\mathrm r})}{T}.
\label{eq:gap-rate}
\end{equation}
\end{enumerate}
\end{theorem}

\begin{proof}[Proof outline]
The two analyses share a common trajectory estimate. 
Under their respective update-scale conditions,
\[
    \sum_{k=0}^{T-1}
    \ip{F(\tilde z_k)}{\tilde z_k-w}
    \leq D_{\eta,\beta}(w,z_0^{\mathrm r})
    \qquad
    w\in\mathcal Z,
\]
where $\tilde z_k=z_{k+1}^{\mathrm{OE}}$ for operator extrapolation and $\tilde z_k=\tilde z_k^{\mathrm{MP}}$ for Mirror-Prox.

This estimate identifies the iterates to be averaged and yields both restricted-gap bounds through the same convexity-concavity argument.
The full proof in Appendix~\ref{app:convergence-deterministic} presents these established arguments
in a common form, separating the trajectory estimates for the two methods from their shared conversion into the restricted-gap bound.
\end{proof}

Both methods attain an $O(1/T)$ ergodic restricted-gap bound.
Mirror-Prox admits the less restrictive sufficient condition $L_{\eta,\beta}\leq1$, compared with $L_{\eta,\beta}\leq1/2$ for operator extrapolation.
Its additional operator evaluation may therefore be offset by larger admissible update scales.
The rate bounds alone do not establish a computational advantage for either method.
Explicit sufficient choices of $\eta$ and $\beta$ are given in Appendix~\ref{app:convergence-deterministic}.

\begin{remark}[Effect of the finite warm start]
\label{rem:warmup-composition}
The conclusions of Theorem~\ref{thm:fixed-center-rate} remain valid after any finite warm start and any finite number of recentering operations. 
Indeed, once $\widehat C$ and $\mathcal Z$ are frozen, both convergence arguments begin from $z_0^{\mathrm r}$ and contain no terms from the warm-start phase. 
The warm start therefore affects the bounds only through the selected center, the resulting domain and operator constants, and the initial Bregman radius $\Omega^2(z_0^{\mathrm r})$.

An explicit bound on the common Bregman radius is
\[
\begin{aligned}
\Omega^2(z_0^{\mathrm r})
\leq{}&
\frac1\eta
\left[
S\left\{
\overline y\log\left(\frac{\overline y}{\underline y}\right)
+\overline y
\right\}
+
SA\left\{
\overline q\log\left(\frac{\overline q}{\underline q}\right)
+\overline q
\right\}
\right]
+
\frac1\beta
\left(
2SB_\mu^2+\frac{SA}{2}B_\lambda^2
\right).
\end{aligned}
\]
Recall that $B_\mu$ and $B_\lambda$ are the coordinatewise
multiplier bounds specified in \eqref{eq:multiplier-caps},
so that $|\mu_s|\leq B_\mu$ and
$0\leq\lambda_{sa}\leq B_\lambda$.
Both constants depend on the choice of the frozen center
$\widehat C$; this dependence is suppressed in the notation.
This bound displays the role of centering in the convergence constant: a more accurate center produces tighter center-dependent primal boxes, hence smaller values of $B_\mu$ and $B_\lambda$. 
This in turn reduces the admissible exponential range and can improve both the Bregman radius and the operator's Lipschitz modulus.
\end{remark}

\paragraph{Policy approximation.}
For $\mathsf M\in\{\mathrm{OE},\mathrm{MP}\}$,  let $\overline q_T^{\mathsf M}$ be the $q$-block of the averaged iterate.
Applying the logarithm after averaging gives
\[
 \widehat Q_T^{\mathsf M}(s,a)
 :=\widehat C_s+\alpha\log\overline q_{T,sa}^{\mathsf M},
 \qquad
 V_{\widehat Q_T^{\mathsf M}}
 =\widehat C+\alpha\log(\mathsf A\overline q_T^{\mathsf M}).
\]
We normalize the action weights using $\mathsf A\overline q_T^{\mathsf M}$ because the averages need not satisfy $\overline y_T^{\mathsf M}=\mathsf A\overline q_T^{\mathsf M}$.
Since the center cancels, we recover the corresponding policy directly as
\[
 \widehat\pi_T^{\mathsf M}(a\mid s)
 :=\pi_{\widehat Q_T^{\mathsf M}}(a\mid s)
 =\frac{\nu(a\mid s)\overline q_{T,sa}^{\mathsf M}}{(\mathsf A\overline q_T^{\mathsf M})_s}.
\]
To assess the accuracy of a candidate $Q\in\R^{SA}$ and its resulting policy, define its robust soft Bellman residual by
\begin{equation}
\operatorname{Res}_B(Q)
:=
\norm{Q-\Bop Q}_\infty.
\label{eq:bellman-residual}
\end{equation}
For a positive centered coordinate $q$ and the associated action value function
\(
Q(q)_{sa}:=\widehat C_s+\alpha\log q_{sa},
\)
the definitions of $\Bop$ and the robust envelope $m$ give the equivalent centered-coordinate expression
\[
\operatorname{Res}_B(Q(q))
=
\alpha
\norm{
\log q
-
\log m(\mathsf A q)
}_\infty.
\]

The Bellman residual indeed controls the accuracy of the approximate value (and action value) function as well as the resulting policy.
\begin{corollary}[Bellman-residual error certificates]
\label{cor:residual-error}
For every $Q\in\R^{SA}$,
\begin{equation}
\norm{V_Q-V_\alpha^\star}_\infty
\leq\norm{Q-Q_\alpha^\star}_\infty
\leq
\frac{\operatorname{Res}_B(Q)}{1-\gamma},
\quad
\max_{s\in\Sset}
\norm{
\pi_Q(\cdot\mid s)
-
\pi_\alpha^\star(\cdot\mid s)
}_1
\leq
\frac{\operatorname{Res}_B(Q)}
{\alpha(1-\gamma)}.
\label{eq:residual-error}
\end{equation}
\end{corollary}
The proof, given in Appendix~\ref{app:regularization-bias}, follows from Lemma~\ref{lem:q-contraction} and the Lipschitz continuity of the softmax policy map in the action-value function. 

For a candidate action-value function $Q\in\R^{SA}$, write
\begin{equation}
\label{eq:Q-error-Policy-loss}
    e_Q(Q):=\norm{Q-Q_\alpha^\star}_\infty,
    \qquad
    L_\pi(Q):=\norm{V_\alpha^\star-V_\alpha^{\pi_Q}}_\infty,
\end{equation}
where $\pi_Q$ is the policy in~\eqref{eq:soft-policy}, obtained by maximizing the regularized action objective over $\Delta(\Aset)$ at each state.

\begin{corollary}[Policy evaluation and regularized policy loss]
\label{cor:policy-performance}
For every $Q\in\R^{SA}$,
\[
    \norm{V_Q-V_\alpha^{\pi_Q}}_\infty
    \leq \frac{\operatorname{Res}_B(Q)}{1-\gamma}.
\]
Let $H:=Q-Q_\alpha^\star$ and, for each $s\in\Sset$, write $\operatorname{span}(H_s):=\max_{a\in\Aset}H_{sa}-\min_{a\in\Aset}H_{sa}$.
Then
\[
    L_\pi(Q)
    \leq \frac{\max_{s\in\Sset}\operatorname{span}(H_s)^2}
              {8\alpha(1-\gamma)}
    \leq \frac{e_Q(Q)^2}{2\alpha(1-\gamma)}.
\]
\end{corollary}
The proof is given in Appendix~\ref{app:regularization-bias}.
The one-step policy loss is a second-order remainder of the log-sum-exp function, which explains the quadratic dependence on the action-value error.
The span bound reflects that a common shift in all action values at a state cancels from the policy in~\eqref{eq:soft-policy}.
Combining Corollaries~\ref{cor:residual-error} and~\ref{cor:policy-performance} gives
\begin{equation}
    L_\pi(Q)
    \leq \min\left\{
        \frac{2\operatorname{Res}_B(Q)}{1-\gamma},
        \frac{\operatorname{Res}_B(Q)^2}{2\alpha(1-\gamma)^3}
    \right\}.
    \label{eq:regularized-policy-performance}
\end{equation}
For a target $\varepsilon>0$, any upper bound $B$ on $e_Q(Q)$
satisfying $B\leq\sqrt{2\alpha(1-\gamma)\varepsilon}$
guarantees that the policy $\pi_Q$ induced by $Q$ is
$\varepsilon$-optimal for the regularized RMDP, in the sense that
\[
    0\leq V_\alpha^\star(s)-V_\alpha^{\pi_Q}(s)
    \leq\varepsilon,
    \qquad \forall s\in\Sset.
\]
Using $B=\operatorname{Res}_B(Q)/(1-\gamma)$ gives the sufficient stopping condition
$\operatorname{Res}_B(Q)\leq\sqrt{2\alpha(1-\gamma)^3\varepsilon}$.
For the unregularized objective, let $V^\pi(s):=\min_{P\in\Pset}J(s,\pi,P)$.
Combining $V^{\pi_Q}\geq V_\alpha^{\pi_Q}$ with Proposition~\ref{prop:regularization-bias} gives
\begin{equation}
    0\leq V^\star(s)-V^{\pi_Q}(s)
    \leq \frac{\alpha K_\nu}{1-\gamma}+L_\pi(Q),
    \qquad s\in\Sset.
    \label{eq:unregularized-policy-performance}
\end{equation}

With the following result, we can ultimately quantify the quality and suboptimality of the policy induced by $\widehat Q_T^{\mathsf M}$ for $\mathsf M\in\{\mathrm{OE},\mathrm{MP}\}$.
\begin{proposition}[Restricted-gap recovery bounds]
\label{prop:gap-recovery}
Let $\mathcal X$ be the primal domain in~\eqref{eq:center-dependent-primal-boxes}, and choose the multiplier boxes by~\eqref{eq:multiplier-caps} with $\rho>0$.
Define the constants
\[
    b_{\mathrm{rec}}:=\min\left\{
        \rho,\,
        \min_{(s,a)\in\Sset\times\Aset}\nu(a\mid s)c_s
    \right\}>0, \quad \text{and} \quad
    K
    :=\alpha\max\left[
        \frac{1}{b_{\mathrm{rec}}\,\underline q}
        ,
        \frac{\gamma}{
            \rho\min\{\underline y,\underline q\}}
    \right], 
\]
where the scalar lower bounds are defined in~\eqref{eq:scalar-primal-bounds}.
For every $z=(x,u)\in\mathcal Z$, with $x=(y,q)$, the following inequalities hold.
\begin{equation}
\begin{aligned}
    \operatorname{Res}_B(Q(q))
    &\le K\Gap(x,u),\qquad
    \norm{Q(q)-Q_\alpha^\star}_\infty
    \le\frac{K}{1-\gamma}\Gap(x,u).
\end{aligned}
\label{eq:gap-bellman-bound}
\end{equation}
\end{proposition}

\begin{proof}[Proof outline]
Write $e:=y-\mathsf A q$ and $h:=q-m(y)$.
The multiplier bounds~\eqref{eq:multiplier-caps} leave room for signed perturbations of the saddle multiplier, while $\lambda^\star_{sa}\geq\nu(a\mid s)c_s$ ensures that perturbations of size $b_{\mathrm{rec}}$ preserve nonnegativity. The vector
\[
u':=\bigl(\mu^\star+\rho\operatorname{sign}(e),\,
\lambda^\star+b_{\mathrm{rec}}\operatorname{sign}(h)\bigr)
\]
belongs to $\mathcal U$, where $u^\star=(\mu^\star,\lambda^\star)$ is the unrestricted saddle multiplier from Proposition~\ref{prop:constructive-multipliers}.
Testing the restricted gap at $u'$ and $x^\star$ gives
\[
\Gap(x,u)
\geq \Lagr(x,u')-\Lagr(x^\star,u)
=\Lagr(x,u^\star)-\Lagr(x^\star,u^\star)
+\rho\norm{e}_1+b_{\mathrm{rec}}\norm{h}_1
\geq \rho\norm{e}_1+b_{\mathrm{rec}}\norm{h}_1,
\]
where the last inequality follows from the unrestricted saddle property.
Thus the gap controls deviations from the two equalities $y=\mathsf A q$ and $q=m(y)$, including slack in the inequality $q\leq m(y)$.
Uniform positive lower bounds on the primal variables and the envelope make the logarithm Lipschitz on the relevant ranges.
Together with the $\gamma$-Lipschitz property of the envelope in logarithmic coordinates, this converts the constraint-residual bound into $\operatorname{Res}_B(Q(q))\leq K\Gap(x,u)$.
Bellman contraction then yields the action-value error bound and exact recovery when the gap vanishes.
The complete proof is given in Appendix~\ref{app:multiplier-caps}.
\end{proof}

Under the conditions of Theorem~\ref{thm:fixed-center-rate}, the gap rate and~\eqref{eq:gap-bellman-bound} give
$\operatorname{Res}_B(\widehat Q_T^{\mathsf M}) \leq K\Omega^2(z_0^{\mathrm r})/T$ 
for $\mathsf M\in\{\mathrm{OE},\mathrm{MP}\}$.
Corollary~\ref{cor:residual-error} therefore yields

\begin{equation}
    \norm{\widehat Q_T^{\mathsf M}-Q_\alpha^\star}_\infty
    \leq \frac{K\Omega^2(z_0^{\mathrm r})}{(1-\gamma)T},\quad
    \max_{s\in\Sset}
    \norm{\widehat\pi_T^{\mathsf M}(\cdot\mid s)
          -\pi_\alpha^\star(\cdot\mid s)}_1
    \leq \frac{K\Omega^2(z_0^{\mathrm r})}{\alpha(1-\gamma)T}.
\end{equation}
For either deterministic refinement method $\mathsf M\in\{\mathrm{OE},\mathrm{MP}\}$, Corollary~\ref{cor:policy-performance},
Proposition~\ref{prop:gap-recovery}, and Theorem~\ref{thm:fixed-center-rate} give
\[
    L_\pi(\widehat Q_T^{\mathsf M})
    \leq
    \frac{K^2\Gap(\overline x_T^{\mathsf M},\overline u_T^{\mathsf M})^2}
         {2\alpha(1-\gamma)^3}
    \leq
    \frac{\bigl(K\Omega^2(z_0^{\mathrm r})\bigr)^2}
         {2\alpha(1-\gamma)^3T^2}.
\]
At fixed temperature and on the frozen refinement domain, the averaged $q$-coordinates therefore yield an $O(1/T)$ action-value error and an $O(1/T^{2})$ regularized robust policy loss.
For the unregularized return,~\eqref{eq:unregularized-policy-performance} adds the regularization bias bound $\alpha K_\nu/(1-\gamma)$.

\subsection{Statewise Policy Constraints}
\label{sec:policy-constraints}

Statewise limits on expected cost or on the probability of an adverse transition can rule out the unconstrained optimal robust policy. 
In this section we extend the algorithm to accommodate linear constraints on the policies. 
Write $\Pi_s:=\{\pi_s\in\Delta(\Aset):B_s\pi_s\le b_s\}$ for the admissible action distributions at state \(s\). 
The label \(\mathrm{ad}\) is short for admissible.

With $Q_V$ as in~\eqref{eq:def-Q-alpha-star}, write $(Q_V)_s := (Q_V(s,a))_{a\in\Aset}$ for the action-value vector at state $s\in\Sset$.
The constrained Bellman operator is
\begin{equation}
    (\mathcal T_{\alpha,\mathrm{ad}}V)_s
    := \max_{\pi_s\in\Pi_s}
       \bigl\{\pi_s^\top(Q_V)_s-\alpha\KL(\pi_s\Vert\nu_s)\bigr\}.
    \label{eq:constrained-policy-bellman}
\end{equation}
Let \(V^\star_{\alpha,\mathrm{ad}}\) be its fixed point and
\(
Q^\star_{\alpha,\mathrm{ad}}=Q_{V^\star_{\alpha,\mathrm{ad}}}\).
At state $s$, the action distribution in~\eqref{eq:soft-policy} need not belong to $\Pi_s$.
We therefore represent the policy explicitly through the action masses $\varpi_{sa}=y_s\pi_{sa}$, so that
$y_s=\sum_{a\in\Aset}\varpi_{sa}$.
With \(R_s(\varpi,q)=\sum_{a\in\Aset}\varpi_{sa}\log[\varpi_{sa}/(\nu_{sa}q_{sa})]\) and the convention $0\log0=0$, the centered problem becomes
\begin{equation}
  \begin{aligned}
    \min_{\varpi\ge 0,\,q>0}\quad & -c^\top y \\
    \text{subject to}\quad & q\le m^C(y),\quad y_s>0,\quad R_s(\varpi,q)\le 0,\quad
      B_s\varpi_s\le b_s y_s
      \qquad (s\in\Sset).
  \end{aligned}
  \label{eq:policy-varpi-program}
\end{equation}
For the fixed center $C$ write again \(v(y)=C+\alpha\log y\), \(Q(q)_{sa}=C_s+\alpha\log q_{sa}\). Setting \(\pi_s=\varpi_s/y_s\) gives
\begin{equation}
 \frac{\alpha R_s(\varpi,q)}{y_s}
 = v(y)_s-\bigl[\pi_s^\top Q(q)_s-\alpha\KL(\pi_s\Vert\nu_s)\bigr].
 \label{eq:policy-varpi-entropy-identity}
\end{equation}
At a feasible mass $\varpi$, \eqref{eq:policy-varpi-entropy-identity} and the entropy constraint $R_s\le 0$ give the policy Bellman inequality in centered exponential variables, which is the first inequality below. 
The envelope bound $q\leq m^C(y)$ gives $Q(q)\leq Q_{v(y)}$ componentwise.
Using~\eqref{eq:fixed-policy-bellman} with $V=v(y)$ therefore yields
\[
    y_s
    \leq \exp\bigl(\pi_s^\top\log q_s-\KL(\pi_s\Vert\nu_s)\bigr)
    \leq \exp\left(
        \frac{(\mathcal T_\alpha^\pi v(y))_s-C_s}{\alpha}
    \right).
\]
Taking logarithms of the two outer terms gives $v(y)\le\mathcal T_\alpha^\pi v(y)$.
By monotonicity, this inequality can be iterated, and by contraction $(\mathcal T_\alpha^\pi)^k v(y)\to V_\alpha^\pi$.
Moreover, $B_s\varpi_s\le b_s y_s$ implies $\pi_s\in\Pi_s$.
Thus every feasible point of~\eqref{eq:policy-varpi-program} satisfies
\(
  v(y)\le V_\alpha^\pi\le V^\star_{\alpha,\mathrm{ad}}
\)
componentwise. 
Proposition~\ref{prop:policy-varpi-exact} shows that the program attains this bound in every state.
Normalizing the optimal masses therefore recovers an optimal policy for the constrained problem.

\begin{proposition}[Exact recovery under policy constraints]
\label{prop:policy-varpi-exact}
Let \(c_s>0\) and suppose \(\Pi_s\) contains a distribution assigning positive probability to every action, for each \(s\in\Sset\). 
Then \eqref{eq:policy-varpi-program} is a convex program and has a unique solution.
Writing \(\pi^{\mathrm{ad}}\) for the optimal constrained policy, it is
\[
 y_s^{\mathrm{ad}}=\exp\bigl((V^\star_{\alpha,\mathrm{ad}}(s)-C_s)/\alpha\bigr),\qquad
 q^{\mathrm{ad}}=m^C(y^{\mathrm{ad}}),\qquad
 \varpi_{sa}^{\mathrm{ad}}=y_s^{\mathrm{ad}}\pi_{sa}^{\mathrm{ad}}.
\]
In particular, \(Q^\star_{\alpha,\mathrm{ad}}(s,a)=C_s+\alpha\log q_{sa}^{\mathrm{ad}}\).
\end{proposition}
To evaluate $m^C_{sa}(y)$ we use the same transition minimization $\min_{p\in\Pset_{sa}}p^\top v(y)$ as in the unconstrained problem.
We can solve the convex program~\eqref{eq:policy-varpi-program} with the same two-phase primal--dual framework as in the unconstrained case.
Each Mirror-Prox predictor and corrector now updates the action masses by a Euclidean projection. 
This projection is a strictly convex quadratic program for each state and enforces $B_s\varpi_s\le b_s y_s$.
Consequently, the normalized policy $\pi_s=\varpi_s/y_s$ is admissible.
By linearity, averaging the predictor masses at a fixed center and then normalizing also gives an admissible policy.

Appendix~\ref{app:policy-varpi} proves Proposition~\ref{prop:policy-varpi-exact} and constructs a compact primal-dual domain containing a saddle point. 
For any point in this domain with restricted saddle gap $\epsilon_{\mathrm{gap}}$, the policy recovered from $\varpi$ and the action values $Q(q)$ satisfy
\begin{equation}
 \|V^\star_{\alpha,\mathrm{ad}}-V_\alpha^\pi\|_\infty
 \le K_\pi\epsilon_{\mathrm{gap}},
 \qquad
 \| Q(q)-Q^\star_{\alpha,\mathrm{ad}}\|_\infty
 \le K_Q\epsilon_{\mathrm{gap}}.
 \label{eq:policy-varpi-recovery}
\end{equation}
Appendix~\ref{app:policy-varpi} gives explicit formulas for both constants $K_\pi$ and $K_Q$.

\begin{corollary}[Fixed-center Mirror-Prox under policy constraints]
\label{cor:policy-varpi-mp}
Fix the center and domain of Appendix~\ref{app:policy-varpi} under the assumptions of Proposition~\ref{prop:policy-varpi-exact}. 
Suppose the saddle operator is \(L_{\mathrm{ad}}\)-Lipschitz in the norm and dual norm specified there.
For exact Mirror-Prox with a constant step \(t_{\mathrm{MP}}>0\) satisfying \(t_{\mathrm{MP}}L_{\mathrm{ad}}\le1\), Theorem~\ref{thm:fixed-center-rate} gives \(\Gap_{\mathrm{ad},C}(\bar z_{\mathrm{ad},T})\le\Omega_{\mathrm{ad}}^2/(Tt_{\mathrm{MP}})\) for the average of \(T\) predictors. 
The policy and action values recovered from this average therefore have \(O(T^{-1})\) errors by \eqref{eq:policy-varpi-recovery}.
\end{corollary}

\section{Sample-based refinement}
\label{sec:stochastic-extension}

A generative model may provide next-state samples for any state--action pair even when the transition probabilities are unknown.
The fixed-center algorithms in Section~\ref{sec:method} require exact evaluations of the robust envelope~\eqref{eq:centered-envelope} and its derivatives. 
These evaluations require knowledge of the ambiguity set $\mathcal P$.
This section extends the setting to KL ambiguity sets whose nominal transition laws are fixed but unknown and accessible only through a generative model.
Our objective is to approximate the robust solution defined by these true nominal laws.
Sampling therefore introduces an additional source of error, distinct from the transition uncertainty represented by the KL ambiguity sets.

We analyze the sampling cost of refinement conditional on a supplied center $C=\widehat C$ and a domain $\mathcal Z$ certified for the original KL problem as in Section~\ref{sec:compactification}.
The sample counts below exclude the construction and certification of these inputs.

The main difficulty is that estimating the nominal model does not directly provide an unbiased estimate of the saddle operator \eqref{eq:saddle operator}.
Replacing a nominal law by empirical transition frequencies changes the KL ambiguity set itself and, consequently, its worst-case transition and robust envelope.
These quantities depend nonlinearly on the nominal probabilities,
so unbiased empirical frequencies generally still lead to biased saddle operator evaluations.
Moreover, the regularity assumptions used in Section~\ref{sec:method} control variation with the optimization variables at a fixed nominal model; they do not by themselves control sensitivity to perturbations of that model.
The previous convergence guarantees (Theorem~\ref{thm:fixed-center-rate}) must therefore be combined with bounds on this sensitivity and an analysis of how conditional bias and variance of the saddle operator estimation affect the sampled iterates.

We establish conditional bias and variance bounds for the sampled saddle operator, both with and without an additional KL penalty in the inner transition minimization.
We then propagate these bounds through Mirror-Prox to quantify the contributions of optimization, sampling, and smoothing to the expected saddle gap and policy loss for the original KL problem.

Throughout this section and the corresponding appendix proofs, we adopt the fixed-center notation of Section~\ref{sec:fixed-center-refinement}, write $i=(s,a)$ and $N:=SA$, and we set $v(y):=C+\alpha\log y$.
We evaluate both the operators constructed from the population transition distributions \(p_i^0\) and those constructed from their empirical estimates on the same fixed domain \(\mathcal Z\).
We call the setting without the additional transition penalty the \emph{unsmoothed KL problem}; 
the action-regularization parameter $\alpha>0$ remains fixed throughout.

\subsection{Sampling model}
We collect the nominal transition distributions as the rows of the matrix
\[
P_0:=
\begin{pmatrix}
(p_1^0)^\top\\
\vdots\\
(p_N^0)^\top
\end{pmatrix}
\in\mathbb R^{N\times S},
\qquad N=SA.
\]
The population problem is defined by the KL ambiguity sets
\[
\mathcal P_i
:=
\left\{
p\in\Delta(\Sset):
\KL(p\Vert p_i^0)\leq\delta_i
\right\},
\qquad i=1,\dots,N.
\]
The rewards and the positive ambiguity radii $\delta_i$ are known and fixed.
Each oracle evaluation uses a fresh batch of transition samples, as specified below.
\begin{assumption}[Fresh transition batches]
\label{stoch:ass-sampling}
At each oracle call, let $\mathcal H$ denote the $\sigma$-algebra of the information available before the call.
The evaluation point $z\in\mathcal Z$ is $\mathcal H$-measurable. 
For each state--action pair, we draw $n\geq 1$ samples.
Conditional on $\mathcal H$, the $nN$ samples $(J_{i,\ell})_{i=1,\ldots,N;\,\ell=1,\ldots,n}$ are independent and satisfy
\[
\mathbb P(J_{i,\ell}=j\mid\mathcal H)=p_{i,j}^0,
\qquad
i=1,\ldots,N,\quad \ell=1,\ldots,n,\quad j\in\Sset.
\]
\end{assumption}
Each call forms the empirical transition laws
\[
\widehat p_{i,j}
:=
\frac1n\sum_{\ell=1}^n
\mathbf{1}_{\{J_{i,\ell}=j\}},
\qquad j\in\Sset,
\]
and the corresponding empirical matrix $\widehat P_n\in\mathbb R^{N\times S}$.
Thus $\mathbb E[\widehat P_n\mid\mathcal H]=P_0$.
The sampled oracle substitutes these empirical laws for the unknown nominal laws in the inner robust optimization problems.
Our guarantees nevertheless concern the population problem defined by $P_0$.
As discussed above, unbiasedness of $\widehat P_n$ does not imply unbiasedness of the resulting empirical saddle operator evaluation.
The $\mathcal H$-measurability of $z\in\mathcal Z$ allows the evaluation point to depend on previous samples while remaining fixed when conditioning on $\mathcal H$ and averaging over the fresh batch.

\subsection{Empirical evaluation of the saddle operator}

We now define the saddle operator evaluation obtained from $\widehat P_n$, which we call the empirical operator.
We first express the required quantities as functions of a generic distribution $\vartheta\in\Delta(\mathcal{S})$, so that the same formulas apply to both the population distribution $p_i^0$ and its empirical estimate $\widehat p_i$.

The statistical analysis requires control of how both the envelope and its selected gradient vary with the distribution that specifies the KL-ambiguity set.
Alongside the original minimization, we introduce the following KL penalty. 
For $\vartheta\in\Delta(\Sset)$ and $\kappa\geq0$, define
\begin{equation}
\begin{aligned}
\phi_i^\kappa(\vartheta,v)
&:=
\min_{p\in\Delta(\Sset)}
\left\{
p^\top v+\kappa\KL(p\Vert\vartheta) \ : \ \KL(p\Vert\vartheta)\leq\delta_i
\right\},\\
m_i^\kappa(\vartheta;y)
&:=
\exp\!\left(
\frac{r_i-C_s+\gamma\phi_i^\kappa(\vartheta,v(y))}{\alpha}
\right).
\end{aligned}
\label{stoch:eq-oracle}
\end{equation}
For $\kappa=0$ and $\vartheta=p_i^0$, the quantity $m_i^0(p_i^0;y)$ coincides with the centered envelope for state-action pair $i$ in~\eqref{eq:centered-envelope}.
For $\kappa>0$, the objective in the optimization problem~\eqref{stoch:eq-oracle} is strictly convex on the feasible set, so the minimizing transition distribution is unique.
For fixed $\vartheta$ and $\kappa$, the envelope $m_i^\kappa(\vartheta;\cdot)$ remains concave.

Let $p_i^{\kappa,\star}(\vartheta,v)$ denote a minimizer defining $\phi_i^\kappa(\vartheta,v)$.
When $\kappa=0$, we fix a measurable selection and write $p_i^\star(\vartheta,v):=p_i^{0,\star}(\vartheta,v)$.
We assume that the minimization defining $\phi_i^\kappa$ is solved exactly at each oracle call.
This minimizer determines the vector
\begin{equation}
g_i^\kappa(\vartheta;y)
:=
\gamma m_i^\kappa(\vartheta;y)
\Diag(y)^{-1}p_i^{\kappa,\star}(\vartheta,v(y)).
\label{stoch:eq-selected-gradient}
\end{equation}
Whenever the envelope is differentiable, $g_i^\kappa(\vartheta;y)$ equals its gradient; for $\kappa=0$, it remains a supergradient when differentiability fails.

We use $\vartheta=p_i^0$ for the population problem and $\vartheta=\widehat p_i$ for the sampled oracle.
For a transition matrix $P$ with rows $p_i^\top$, set 
\[
 [m^\kappa(P;y)]_i=m_i^\kappa(p_i;y),\qquad
 [J^\kappa(P;y)]_{i,:}=g_i^\kappa(p_i;y)^\top .
\]
Define $F^\kappa(P;z)$ by substituting $m^\kappa(P;y)$ and
$J^\kappa(P;y)$ for the envelope and its Jacobian
in~\eqref{eq:saddle operator}.
The sampled oracle returns $\widehat F_n^\kappa(z):=F^\kappa(\widehat P_n;z)$.
Write $\widehat m_n^\kappa(y)$ and $\widehat J_n^\kappa(y)$ for the
corresponding empirical quantities.

The population Lagrangian $\Lagr^\kappa$ and gap $\Gap^\kappa$
are given by~\eqref{eq:lagrangian} and~\eqref{eq:restricted-saddle-gap}
with envelope $m^\kappa(P_0;\cdot)$ on the same domain $\mathcal Z$.
To analyze the effect of sampling on the Mirror-Prox updates,
define the oracle error at an evaluation point $z\in\mathcal Z$ by
\[
    e_n:=\widehat F_n^\kappa(z)-F^\kappa(P_0;z).
\]
Since both operators use the same smoothing parameter $\kappa$,
this error isolates the effect of estimating the nominal
transition probabilities.

Throughout this section, we abbreviate the mixed norm and its dual from Appendix~\ref{app:convergence-deterministic} by $\|\cdot\|:=\|\cdot\|_{\eta,\beta}$ and $\|\cdot\|_*:=\|\cdot\|_{\eta,\beta,*}$, respectively.
The convergence analysis involves inner products of $e_n$ with differences of iterates.
We therefore measure the oracle error in the dual norm $\|\cdot\|_*$.
The conditional mean of $e_n$ introduces a systematic error, while its centered component contributes to the sampling variance.
Accordingly, we establish deterministic bounds $b_{n,\kappa}\geq0$ and $\sigma_{n,\kappa}^2\geq0$ satisfying
\begin{equation}
\bigl\|\mathbb E[e_n\mid\mathcal H]\bigr\|_*
\leq b_{n,\kappa},\qquad
\mathbb E\!\left[
    \bigl\|e_n-\mathbb E[e_n\mid\mathcal H]\bigr\|_*^2
    \mid\mathcal H
\right]
\leq \sigma_{n,\kappa}^2.
\label{eq:conditional-oracle-bounds}
\end{equation}
These bounds hold almost surely and uniformly over all oracle calls and $\mathcal H$-measurable evaluation points $z\in\mathcal Z$.

Section~\ref{section:three:statistical:regimes} makes both bounds explicit under different regularity regimes.

\subsection{Three statistical regimes}
\label{section:three:statistical:regimes}

We now establish the conditional oracle bounds in~\eqref{eq:conditional-oracle-bounds}.
For each state-action pair $i$, the inner problem in~\eqref{stoch:eq-oracle} minimizes $p^\top v+\kappa\KL(p\Vert\vartheta)$ over next-state distributions $p$ satisfying $\KL(p\Vert\vartheta)\leq\delta_i$.
Its minimum value is denoted by $\phi_i^\kappa(\vartheta,v)$.
We study how this value and the minimizing distribution change when the nominal law $\vartheta=p_i^0$ is replaced by its empirical estimate $\widehat p_i$, and use these changes to bound the sampling error in the saddle operator.
The key distinction is whether we can only bound the size of the resulting operator perturbation or also expand it locally and use the conditional mean-zero property of the empirical transition error.
The latter argument requires smooth dependence on $\vartheta$, with derivative bounds that hold uniformly.
The assumptions below identify conditions under which this additional regularity is available.

To understand the relevant regularity conditions, we first describe the solution of the inner problem~\eqref{stoch:eq-oracle}.
Fix a state-action pair $i$, a distribution $\vartheta\in\Delta(\Sset)$, and a continuation vector $v$.
Introducing a multiplier $\lambda_{\mathrm{KL}}\geq0$ for the constraint $\KL(p\Vert\vartheta)\leq\delta_i$ gives the inner Lagrangian
\[
p^\top v+(\kappa+\lambda_{\mathrm{KL}}) \KL(p\Vert\vartheta)
-
\lambda_{\mathrm{KL}}\delta_i.
\]
Thus the smoothing penalty and the constraint multiplier enter through the same coefficient $\tau:=\kappa+\lambda_{\mathrm{KL}}$.
For $\tau>0$, minimizing this Lagrangian over probability distributions supported on $\operatorname{supp}(\vartheta)$ gives, by the first-order optimality conditions,
\begin{equation}\label{eq:temp:Z:var:def}
p_{\tau,j}=\frac{\vartheta_j\exp(-v_j/\tau)}{Z(\tau;\vartheta,v)},
\qquad
Z(\tau;\vartheta,v):=\sum_{j\in\mathcal S}\vartheta_j\exp(-v_j/\tau).
\end{equation}
It remains to determine the temperature parameter $\tau$ consistent with the KL constraint.
For this purpose, define
\[
H(\tau;\vartheta,v)
:=
\KL(p_\tau\Vert\vartheta).
\]
Its temperature derivative is
\[
\frac{\partial}{\partial\tau}H(\tau;\vartheta,v)
=
-\frac{\operatorname{Var}_{p_\tau}(v)}{\tau^3}
\leq0.
\]
Hence $H$ is nonincreasing in $\tau$, and it is strictly decreasing whenever $v$ is nonconstant on the support of $\vartheta$.
Moreover, $H(\tau;\vartheta,v)\to0$ as $\tau\to\infty$.
These properties reduce the evaluation of the inner optimizer to selecting a temperature, and they also reveal where its dependence on $\vartheta$ can lose smoothness.
For the unsmoothed problem, $\kappa=0$ and therefore $\tau=\lambda_{\mathrm{KL}}$.
Whenever the optimal temperature is positive, complementary slackness gives
\[
H(\tau;\vartheta,v)=\delta_i.
\]
As $\tau\downarrow0$, the tilted law concentrates on the successors minimizing $v$ within $\operatorname{supp}(\vartheta)$.
At this limit, the optimizer can lose uniqueness or smooth dependence on $\vartheta$, so the positive-temperature representation alone does not provide uniform derivative bounds.
To use a local Taylor expansion in the bias analysis, we therefore impose the following positive temperature bound that remains valid under small perturbations of the distribution argument.

\begin{assumption}[Unsmoothed population temperature margin]
\label{stoch:ass-hard}
There are $t_0,\zeta>0$ such that
\[
H(t_0;p_i^0,v(y))
\geq \delta_i+2\zeta
\qquad 
\text{for every }i\text{ and }y\in\mathcal Y.
\]
\end{assumption}

Under this assumption, the KL divergence of the tilt at temperature $t_0$ exceeds the allowed KL radius.
Since $H$ decreases to zero, the unique temperature satisfying the constraint with equality must lie strictly above $t_0$.
The buffer $2\zeta$ ensures that sufficiently small perturbations of the distribution argument preserve this lower temperature bound.
Together with the positive ambiguity radii, this keeps the root equation nondegenerate and yields the uniform local derivative bounds established in Appendix~\ref{stoch:app-oracle}.

The assumption restricts both the population model and the optimization domain.
For example, it does not permit constant $v(y)$ on a population support.
Appendix~\ref{stoch:app-local-regimes} gives a compatibility test for the domain.

For the smoothed problem, $\kappa>0$ automatically gives $\tau\geq\kappa$, preventing the effective temperature from approaching zero.
The optimizer is unique, but its formula still depends on whether the KL-ambiguity radius constraint $\delta_i$ restricts the minimization. 
Without that constraint, the minimizer of $p^\top v+\kappa\KL(p\Vert\vartheta)$ is $p_\kappa$.
If $H(\kappa;\vartheta,v)\leq\delta_i$, this distribution is feasible and also solves the constrained problem. 
We refer to the case of strict inequality as the slack branch of the smoothed problem.
If instead $H(\kappa;\vartheta,v)>\delta_i,$ the constraint requires a positive multiplier, and the optimizer is $p_{\tau^\star}$ at the unique temperature $\tau^\star>\kappa$ satisfying $H(\tau^\star;\vartheta,v)=\delta_i$.
We refer to this case as the positive-multiplier branch.
The two regimes meet at $H(\kappa;\vartheta,v)=\delta_i$, where the KL constraint is binding but its associated multiplier vanishes.
This equality marks the switching boundary between the regimes.

For each fixed $\kappa>0$, the smoothed optimizer is Lipschitz continuous in $\vartheta$, including across this boundary; Appendix~\ref{stoch:app-smoothed-sensitivity} proves this property.
Its derivatives with respect to $\vartheta$ can nevertheless jump at a switch.
By~\eqref{stoch:eq-selected-gradient}, the minimizing distribution $p_i^{\kappa,\star}(\vartheta,v(y))$ enters the gradient $g_i^\kappa$ of the envelope with respect to $y$. 
A jump in the derivative of $p_i^{\kappa,\star}$ with respect to $\vartheta$ can therefore carry over to the $y$-block of the saddle operator, preventing the local Taylor expansion used to obtain the $O(n^{-1})$ bias bound.
The two-state example in Appendix~\ref{stoch:app-switch-example} shows that the resulting bias in the empirical saddle operator can be of order $n^{-1/2}$ at the switching boundary.
The following additional assumption keeps the population problems away from these changes of formula. 

\begin{assumption}[Smoothed switching margin]
\label{stoch:ass-switch}
For a fixed $\kappa>0$, there is $\zeta_\kappa>0$ such that
\[
\bigl|H(\kappa;p_i^0,v(y))-\delta_i\bigr|\geq 2\zeta_\kappa
\qquad
\text{for every }i\text{ and }y\in\mathcal Y.
\]
\end{assumption}

This margin ensures that small perturbations of the distribution argument preserve the regime of the KL constraint.
On each branch, the optimizer and the resulting saddle operator have the local smoothness needed for the Taylor argument.
Since $v(y)$ is continuous and $\mathcal Y$ is connected, each state-action pair remains on the same branch throughout the domain, although different pairs may occupy different branches.
It also permits uniformly slack constraints, including state-action pairs whose continuation vector is constant on the population support.
Both margins are uniform over $y\in\mathcal Y$ because the algorithm chooses its evaluation points adaptively.
They are imposed at the population laws $p_i^0$ as sufficiently close empirical laws inherit the required regularity, while concentration bounds control the contribution of batches outside that neighborhood.
Neither margin is required for the general smoothed estimate, which uses global Lipschitz bounds instead of a local second-order expansion.

To state the statistical bounds we use the following constants for a fixed $\kappa\ge0$.
For $v\in\mathbb R^S$, write $\operatorname{span}(v):=\max_jv_j-\min_jv_j$ and set
$\underline\delta:=\min_i\delta_i>0$.
Since $v(y)=C+\alpha\log y$ and $\underline y\leq y_j\leq\overline y$ on $\mathcal Y$,
an admissible bound on the continuation-value span is 
\[
B_v
:=
\operatorname{span}(C)
+\alpha\log\!\left(\overline y / \underline y\right),
\qquad
\operatorname{span}(v(y))\leq B_v
\quad\text{for all }y\in\mathcal Y.
\]

For every $\vartheta\in\Delta(\mathcal S)$, $y\in\mathcal Y$, the envelopes satisfy $m_i^\kappa(\vartheta;y)\leq M$, where
\begin{equation}
M:=
\max_{i=1,\dots,N}
\exp\!\left(
\frac{
r_i-C_s+\gamma\max_j(C_j+\alpha\log\overline y)
}{\alpha}
\right).
\label{stoch:eq-M}
\end{equation}
For the constants in~\eqref{stoch:eq-sensitivity-constants},
assume $\kappa>0$ and set $a_p=\eta/\sigma_{\mathrm p}$,
where $\sigma_{\mathrm p}=1/\max\{\overline y,\overline q\}$.
The quantities $K_{\phi,\kappa}$ and $K_{p,\kappa}$ bound the sensitivity of the inner optimal value and minimizing transition to changes in the distribution argument.
The constants $\ell_{m,\kappa}$ and $\ell_{J,\kappa}$ transfer these bounds to the lifted envelope and its gradient rows.
We write $L_{P,\kappa}$ for the resulting Lipschitz constant of the saddle operator with respect to the transition-matrix argument $P$, and $\Sigma_\kappa^2$ for the coefficient in its conditional variance bound
\begin{equation}
\begin{aligned}
K_{\phi,\kappa}
&=\frac{\kappa}{2}\bigl(e^{B_v/\kappa}-1\bigr),
&
K_{p,\kappa}
&=e^{B_v/\kappa}
 +\frac{B_v^2e^{3B_v/(2\kappa)}}
        {4\kappa^2\sqrt{2\underline\delta}},
\\
\ell_{m,\kappa}
&=\frac{\gamma M}{\alpha}K_{\phi,\kappa},
&
\ell_{J,\kappa}
&=\frac{\gamma}{\underline y}
  \bigl(\ell_{m,\kappa}+MK_{p,\kappa}\bigr),
\\
L_{P,\kappa}^2
&=S\bigl(
    a_pNB_\lambda^2\ell_{J,\kappa}^2
    +\beta\ell_{m,\kappa}^2
  \bigr),
&
\Sigma_\kappa^2
&=SN\bigl(
    a_pB_\lambda^2\ell_{J,\kappa}^2
    +\beta\ell_{m,\kappa}^2
  \bigr).
\end{aligned}
\label{stoch:eq-sensitivity-constants}
\end{equation}
These constants require no switching margin.
Their dependence on $B_v/\kappa$ makes explicit that the bounds can deteriorate as the smoothing parameter decreases.

\begin{remark}[Connection to Example~\ref{ex:kl-ambiguity}]
The conditions of Proposition~\ref{prop:KL-sufficient-smoothness} also imply the population temperature margin for state-action pairs with $\delta_{sa}>0$ and $|I_{sa}|\geq2$.
Their optimal temperatures $\tau_{sa}(y)$ are positive and continuous on $\mathcal Y$.
Since $\Sset$ and $\Aset$ are finite, these temperatures have a common positive lower bound.
Choosing $t_0>0$ below this bound, continuity and strict monotonicity of $H$ in $\tau$ under the conditions of Proposition~\ref{prop:KL-sufficient-smoothness} yield a uniform $\zeta>0$ such that Assumption~\ref{stoch:ass-hard} holds for these state-action pairs.
For every $0<\kappa\leq t_0$, monotonicity gives the same inequality with $\kappa$ in place of $t_0$, establishing Assumption~\ref{stoch:ass-switch} on the positive-multiplier branch.
\end{remark}

\begin{theorem}[Conditional bounds for the sampled oracle]
\label{stoch:theorem-oracle}
Under Assumption~\ref{stoch:ass-sampling}, the following conditional bounds hold uniformly over the evaluation points $z\in\mathcal Z$.
\begin{enumerate}[label=(\roman*),leftmargin=*]
\item \label{item:i:thm:3regimes} \textbf{Unsmoothed KL.}
Under Assumption~\ref{stoch:ass-hard},
\[
b_{n,0}\leq\frac{B_0}{n},
\qquad
\sigma_{n,0}^2\leq\frac{\Sigma_0^2}{n}.
\]

\item \label{item:ii:thm:3regimes}\textbf{Smoothed KL.}
For every $\kappa>0$,
\[
b_{n,\kappa}\leq L_{P,\kappa}\sqrt{\frac{N}{n}},
\qquad
\sigma_{n,\kappa}^2\leq\frac{\Sigma_\kappa^2}{n}.
\]
Moreover, uniformly over $z\in\mathcal Z$, and for any transition matrices $P$ and $P'$
\[
\bigl\|F^\kappa(P;z)-F^\kappa(P';z)\bigr\|_*
\leq L_{P,\kappa}\|P-P'\|_F.
\]

\item \label{item:iii:thm:3regimes}\textbf{Smoothed KL away from switching.}
Under Assumption~\ref{stoch:ass-switch}, the bias bound in~\ref{item:ii:thm:3regimes} improves to
\[
b_{n,\kappa}\leq\frac{B_\kappa^{\rm sep}}{n},
\]
while its variance bound remains valid.
\end{enumerate}
The constants $B_0$, $\Sigma_0^2$, and $B_\kappa^{\rm sep}$ are explicit and derived in Appendix~\ref{stoch:app-oracle}, which also gives bounds with exponentially small exceptional-event terms.
In each regime, the population mapping $z\mapsto F^\kappa(P_0;z)$ is single-valued, monotone, and Lipschitz continuous on $\mathcal Z$.
\end{theorem}

\begin{proof}[Proof outline]
Condition on the information $\mathcal H$ available before the oracle call and fix its $\mathcal H$-measurable evaluation point $z\in\mathcal{Z}$.
The empirical transition errors satisfy
\[
\mathbb E[\widehat P_n-P_0\mid\mathcal H]=0,
\quad
\mathbb E\!\left[
  \|\widehat P_n-P_0\|_F^2
  \mid\mathcal H
\right]\leq\frac{N}{n},
\quad \text{and} \quad
\mathbb E\!\left[
  \|\widehat p_i-p_i^0\|_1^2
  \mid\mathcal H
\right]\leq\frac{S}{n} \;\text{ for every }i.
\]

For~\ref{item:i:thm:3regimes} and~\ref{item:iii:thm:3regimes}, the respective margin preserves the relevant optimizer formula in a common neighborhood of the population matrix.
Uniform bounds on the first two derivatives of the saddle operator then permit a local Taylor expansion.
The conditional mean-zero property of the empirical perturbation cancels the linear term, leaving a quadratic remainder to control the bias.
The bound on the first derivative controls how much the oracle changes under a perturbation of the transition matrix and thus yields the conditional variance bound.
Concentration and a global bound on the operator error account for empirical matrices outside the smooth neighborhood.
For~\ref{item:ii:thm:3regimes}, the global Lipschitz estimates propagate the empirical transition error through the inner optimizer, the lifted envelope, and the selected gradient.
Only the $y$ and $\lambda$ blocks of the saddle operator are affected by the sampling error.
Conditional independence across state-action batches eliminates cross terms between centered errors, yielding the variance coefficient $\Sigma_\kappa^2$.
The explicit sampling bounds are derived in Appendix~\ref{stoch:app-oracle}, the regularity in $z$ in Appendix~\ref{stoch:app-L}.
\end{proof}

\subsection{Sampled Mirror-Prox and recovery for the unsmoothed KL problem}  
For the stochastic refinement setting we restrict the analysis to Mirror-Prox. 
The stochastic OE analysis of~\citet[Section~3]{kotsalis2022operator} assumes unbiased operator estimates, whereas our KL oracle generally has nonzero conditional bias.
Additionally, the reuse of the previous noisy operator evaluation in the OE recursion introduces dependent error terms that can be avoided in the stochastic MP analysis. 

The stochastic MP refinement in Algorithm~\ref{stoch:alg-mp} uses two fresh sampling batches per iteration. 
Both the prediction and the correction prox steps are based at $z_k$, and the output averages the predictor points.
The scalar step size $h$ multiplies the fixed geometry parameters, so the effective primal and dual update scales are $h\eta$ and $h\beta$.

\begin{algorithm}[t]
\caption{Sample-based KL Mirror-Prox on the frozen domain}
\label{stoch:alg-mp}
\begin{algorithmic}[1]
\Require $C,\mathcal Z,z_0=z_0^{\mathrm r}$; generative model; known rewards and radii; $\kappa\geq0$, batch size $n$, iterations $T$, step $h$
\Function{SampledOracle}{$z=(y,q,\mu,\lambda)$}
\For{each $i=(s,a)$}
\State Draw $n$ fresh next states from $p_i^0$ and form $\widehat p_i$.
\State Solve the constrained problem in~\eqref{stoch:eq-oracle} at $(\widehat p_i,v(y))$, get $(\widehat\phi^\kappa_i,\widehat p_i^{\kappa,\star})$.
\State Compute $\widehat m^\kappa_i$ and $\widehat g_i^{\kappa}$ using~\eqref{stoch:eq-oracle} and~\eqref{stoch:eq-selected-gradient}.
\EndFor
\State Assemble $\widehat m^\kappa=(\widehat m^\kappa_i)_{i=1}^N$ and the matrix $\widehat J^\kappa$ with rows $\widehat g_i^{\kappa\top}$.
\State \Return $(-c+\mu-\widehat J^{\kappa \top}\lambda, -\mathsf A^\top\mu+\lambda,\mathsf A q-y,\widehat m^\kappa-q)$
\EndFunction
\For{$k=0,\ldots,T-1$}
\State $g_k\gets\Call{SampledOracle}{z_k}$; $\tilde z_k\gets\prox_{z_k}(h g_k)$
\State $\widetilde g_k\gets\Call{SampledOracle}{\tilde z_k}$
\Comment{new batches after forming $\tilde z_k$}
\State $z_{k+1}\gets\prox_{z_k}(h\widetilde g_k)$
\EndFor
\State $\overline z_T\gets T^{-1}\sum_{k=0}^{T-1}\tilde z_k$
\State \Return $\overline z_T$, $\widehat Q_{T,sa}=C_s+\alpha\log\overline q_{T,sa}$, and $\widehat\pi_T(a\mid s)=\nu(a\mid s)\overline q_{T,sa}/(\mathsf A\overline q_T)_s$
\end{algorithmic}
\end{algorithm}

\begin{theorem}[Convergence rate of Algorithm~\ref{stoch:alg-mp}]
\label{thm:stochastic-mirror-prox-rate}
\label{cor:stochastic-gap-rate}
Condition on the completed warm start and its frozen
certified domain $\mathcal Z$.
Run Algorithm~\ref{stoch:alg-mp} from $z_0\in\mathcal Z$
with batch size $n\geq1$, $T\geq1$ iterations,
smoothing parameter $\kappa\geq0$, and constant
step size $h>0$.
Let
$\overline z_T$
be its output.

Suppose the conditions of one of the regimes in
Theorem~\ref{stoch:theorem-oracle} hold for the chosen
$\kappa$, and write
$b:=b_{n,\kappa}$ and $\sigma:=\sigma_{n,\kappa}$.
Let $L_\kappa>0$ be a Lipschitz constant of the population
mapping $z\mapsto F^\kappa(P_0;z)$ from
$\|\cdot\|_{\eta,\beta}$ to its dual norm;
an explicit choice is given in Appendix~\ref{stoch:app-L}.
Define $\Omega^2
:=
\max_{w\in\mathcal Z}D_{\eta,\beta}(w,z_0)$ and
$d_Z
:=
\max_{z,w\in\mathcal Z}\|z-w\|_{\eta,\beta}$.
If $hL_\kappa\leq1/\sqrt3$, then
\begin{equation}
\mathbb E\!\left[\Gap^\kappa(\overline z_T)\right]
\leq
\frac{\Omega^2}{hT}
+3h(b^2+\sigma^2)
+d_Zb
+\frac{d_Z\sigma}{\sqrt T}.
\label{eq:stochastic-gap-bound}
\end{equation}
In particular, let $C_{\rm MP}=2\sqrt{3}+2\sqrt{2}$ and set \(h^{-1} = \max\bigl\{\sqrt{3}L_\kappa, \sqrt{3T(b^2+\sigma^2)}/\Omega\bigr\}\).
Then,
\begin{equation}
\mathbb E[\Gap^0(\overline z_T)]
\leq\frac{\sqrt3L_\kappa\Omega^2}{T}
   +C_{\rm MP}\Omega\left(\frac{\sigma}{\sqrt T}+b\right)
   +\Delta_\kappa,
\quad
\Delta_\kappa:=B_\lambda M\sum_{i=1}^N(1-e^{-\gamma\kappa\delta_i/\alpha}).
\label{eq:stochastic-gap-rate}
\end{equation}
\end{theorem}
The proof in Appendix~\ref{stoch:app-algorithm} specializes the biased stochastic Mirror-Prox argument of~\citet{juditsky2011stochastic} to the present geometry.
It retains the bound on the conditional second moment of the oracle error $b^2+\sigma^2$.
Both restricted gaps are evaluated on the compact domain already constructed for the unsmoothed problem.

The expected gap bounds separate optimization error, sampling fluctuation, conditional oracle bias, and smoothing error.
The term $\Delta_\kappa$ bounds the error resulting from transferring the smoothed population gap to the original KL problem, $\Gap^0(z)\leq\Gap^\kappa(z)+\Delta_\kappa$.
It arises because the added smoothing increases each inner transition problem's optimal value by at most $\kappa\delta_i$.
Since $0\leq\Delta_\kappa\leq(\gamma B_\lambda M/\alpha)\kappa\sum_{i=1}^N\delta_i$, we have $\Delta_\kappa=O(\kappa)$.
For fixed batch size and smoothing parameter, the right-hand side of~\eqref{eq:stochastic-gap-rate} tends to $C_{\mathrm{MP}}\Omega b+\Delta_\kappa$ as $T$ increases. 
Consequently, increasing $T$ alone need not make the bound in~\eqref{eq:stochastic-gap-rate} arbitrarily small.
Smaller $\kappa$ tightens the transfer bound but can worsen the oracle constants in~\eqref{stoch:eq-sensitivity-constants}.

For a prescribed tolerance $\varepsilon_g>0$, the following choices suffice to ensure $\mathbb E[\Gap^0(\overline z_T)]\leq\varepsilon_g$.
\begin{equation}
\Delta_\kappa\leq\varepsilon_g/4,\qquad
b\leq\frac{\varepsilon_g}{4C_{\rm MP}\Omega},\qquad
T\geq\max\left\{1,\frac{4\sqrt3L_\kappa\Omega^2}{\varepsilon_g},
                    \frac{16C_{\rm MP}^2\Omega^2\sigma^2}{\varepsilon_g^2}\right\}.
\label{stoch:eq-budget}
\end{equation}
The refinement uses $2nNT$ transition samples. 
Explicit batch choices and a Lipschitz constant are given in Appendix~\ref{stoch:app-algorithm}.
Proposition~\ref{prop:gap-recovery} and Corollary~\ref{cor:residual-error} now yield
\[
\mathbb E\left[\norm{\widehat Q_T-Q_\alpha^\star}_\infty\right]
\leq\frac{K\varepsilon_g}{1-\gamma},\qquad
\mathbb E\left[\max_{s\in\Sset}\norm{\widehat\pi_T(\cdot\mid s)
                         -\pi_\alpha^\star(\cdot\mid s)}_1\right]
\leq\frac{K\varepsilon_g}{\alpha(1-\gamma)}.
\]
Combining~\eqref{eq:gap-bellman-bound} with the linear bound in~\eqref{eq:regularized-policy-performance} yields
\[
    \mathbb E\!\left[L_\pi(\widehat Q_T)\right]
    \leq \frac{2K\varepsilon_g}{1-\gamma}.
\]
For the unregularized objective, \eqref{eq:unregularized-policy-performance} therefore gives
\[
    \mathbb E\!\left[
        \norm{V^\star-V^{\widehat\pi_T}}_\infty
    \right]
    \leq
    \frac{\alpha K_\nu+2K\varepsilon_g}{1-\gamma}.
\]
Here we use the linear policy-loss bound because Theorem~\ref{thm:stochastic-mirror-prox-rate} controls only the first moment of the saddle gap.

\begin{remark}[Transition smoothing with model access]
When \(P_0\) is known, both operator extrapolation and Mirror-Prox can use the exact smoothed operator \(F^\kappa(P_0;\cdot)\) on the domain \(Z\) certified for the original KL problem.
For \(\kappa>0\), this operator is Lipschitz on \(Z\) even when the original envelope fails Assumption~\ref{ass:smooth-oracle}.
Applying Theorem~\ref{thm:fixed-center-rate} with the respective step-size condition for the smoothed operator and using 
\(\operatorname{Gap}^0\leq\operatorname{Gap}^\kappa+\Delta_\kappa\) gives
\[
\operatorname{Gap}^0(\bar z_T)
\leq \frac{\Omega^2(z_0^r)}{T}+\Delta_\kappa,
\qquad \Delta_\kappa=O(\kappa).
\]
\end{remark}

\section{Numerical Evaluation}
\label{sec:numerics}
We first assess the benefits of adaptive recentering under a fixed computational budget.
We then investigate how centering and scaling affect the numerical accuracy of a conic solver and compare the runtimes required to reach a prescribed accuracy from a common center.
Finally, we compare sampled MP with robust $Q$-learning methods under matched sample budgets.
Appendix~\ref{app:numerics} provides the model specifications, implementation details and sensitivity results.
Replication code is available in the \coderepo.

\paragraph{Recentering target comparison.}
We consider four benchmark families:
random Garnet instances~\citep{bhatnagar2009natural}, machine replacement~\citep{wiesemann2013robust,grandclement2021first}, a synthetic portfolio problem with risk and turnover costs~\citep{ref:Neufeld-24}, and Frozen Lake~\citep{towers2024gymnasium}.
Table~\ref{tab:main-environments} summarizes the
63 benchmark cases.

\begin{table*}[t]
\centering
\begin{tabular*}{\textwidth}{@{\extracolsep{\fill}}lcccllr@{}}
\toprule
Environment & $|\mathcal{S}|$ & $|\mathcal{A}|$ & $B$ & discount factor $\gamma$ & regularization $\alpha$ & cases \\
\midrule
Garnet
& 30 & 4 & $\{3,6,15\}$
& $\{0.8,0.9,0.95\}$ & $0.5$ & 45 \\

Machine replacement
& 10 & 2 & --
& $\{0.8,0.95\}$ & $\{0.2,0.5,1\}$ & 6 \\

Synthetic portfolio
& 15 & 5 & --
& $\{0.8,0.95\}$ & $\{0.2,0.5,1\}$ & 6 \\

Frozen Lake
& 17 & 4 & --
& $\{0.8,0.95\}$ & $\{0.05,0.2,0.5\}$ & 6 \\
\bottomrule
\end{tabular*}
\caption{Environment settings for the recentering experiment.
We evaluate all parameter combinations using five held-out seeds per Garnet setting and a fixed nominal model for each application.
The branching factor $B$ denotes the number of successors with positive nominal transition probability per state-action pair.}
\label{tab:main-environments}
\end{table*}

Across all cases, we compare OE and MP refinement from three initializations: the original center without a warm start and two adaptively learned centers with stopping targets $\varepsilon_{\mathrm{ctr}}=\alpha$ and $\varepsilon_{\mathrm{ctr}}=0.1\alpha$, respectively.
For Garnet, machine replacement, and the portfolio problem, the original center is the midpoint of the discounted value bounds, $C_s^{(0)}=(r_{\min}+r_{\max})/[2(1-\gamma)]$ for every state $s$.
For Frozen Lake, we use $C_s^{(0)}=A^{-1}\sum_{a\in\Aset}r(s,a)$,
which accounts for the one-time goal reward. 
We use $(s,a)$-rectangular KL balls of radius $\delta=0.05$ and a uniform reference policy.
Reference solutions and policy values for the error measures in~\eqref{eq:Q-error-Policy-loss} are computed to high accuracy by robust value iteration and robust policy evaluation.

If a target is not reached, refinement proceeds from the available terminal center,
and the case remains in the comparison.
Step sizes are calibrated separately for each problem setting, initialization strategy, and refinement method.
All strategies receive the \textit{same total algorithmic workload}, including center construction, warm-start updates, recentering, restarts, preparation of the refinement initialization $z_0^{\mathrm r}$, and refinement.

One unit of work comprises one evaluation of the robust transition envelope~\eqref{eq:centered-envelope} over all state-action pairs.
An OE update requires one such evaluation and an MP update requires two.
Consequently, a shorter warm-start phase leaves more of the common budget available for refinement.
Step-size calibration, monitoring diagnostics, and reference and policy evaluations are excluded from this workload.

\begin{figure}[t]
    \centering
    \begin{subfigure}[t]{0.49\textwidth}
        \centering
        \includegraphics[width=\linewidth]{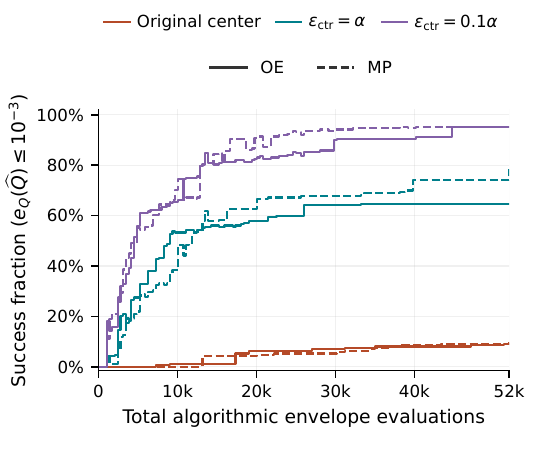}
        \caption{Effect of adaptive recentering.}
        \label{fig:numerical-comparison:warmstart}
    \end{subfigure}\hfill
    \begin{subfigure}[t]{0.49\textwidth}
        \centering
        \includegraphics[width=\linewidth]{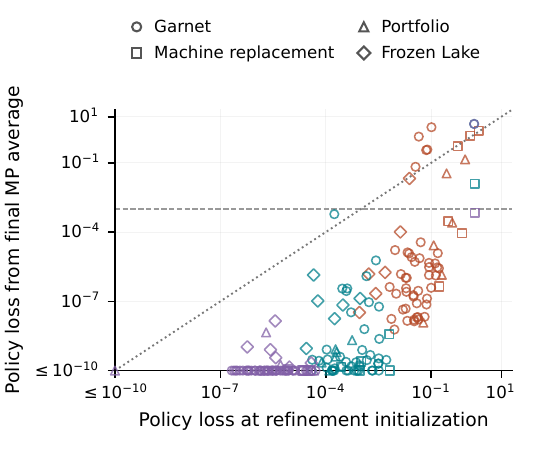}
        \caption{MP policy loss before and after refinement.}
        \label{fig:numerical-comparison:mp-policy}
    \end{subfigure}
    \caption{Adaptive recentering under a common budget of $52{,}000$ envelope evaluations, including warm-start work. Colors identify the different initialization strategies in both panels. 
    Panel (a) weights the four environment families equally. 
    In (b), each point is one case and strategy. Points below the dotted diagonal have lower final regularized robust policy loss.
    The dashed line marks $10^{-3}$, and losses below $10^{-10}$ are displayed at that floor.}
    \label{fig:numerical-comparison}
\end{figure}

Figure~\ref{fig:numerical-comparison:warmstart} reports the fraction of cases whose latest recorded refinement output satisfies $e_Q(\widehat Q)\leq 10^{-3}$ at each workload level, which we call the success fraction.
We average these fractions across the four environment families with equal weight per environment,
so that the larger number of Garnet instances does not dominate the comparison.

The experiment shows that adaptive recentering substantially improves the accuracy of the averaged refinement output. 
At $52{,}000$ envelope evaluations, OE and MP each reach the $Q$-error target in $61$ of $63$ cases with $\varepsilon_{\mathrm{ctr}}=0.1\alpha$. Weighting the four families equally gives a success fraction of $95.3\%$ for each method, compared with $9.2\%$ for OE and $9.7\%$ for MP at the original center.
The looser target $\varepsilon_{\mathrm{ctr}}=\alpha$ provides intermediate improvements.
Across the $63$ benchmark cases, with each case weighted equally, the tighter target yields median final $Q$-errors of $2.34\times10^{-5}$ for OE and $1.21\times10^{-5}$ for MP.
The corresponding median regularized robust policy losses are approximately $6.7\times10^{-12}$ and $3.6\times10^{-12}$, at the scale of the numerical reference accuracy. 
Figure~\ref{fig:app-refinement-gains} in the Appendix reports these final accuracy results across the environments and initialization strategies.

Figure~\ref{fig:numerical-comparison:mp-policy} shows how much policy loss improves during MP refinement in each case.
The final policy loss is at most $10^{-3}$ in 52 of 63 cases from the original center, 61 with the looser target center, and 62 with the tighter target center.
Since the comparison includes warm-start preparation costs, these gains show that improved initialization can more than compensate for the reduced workload available for refinement.
The results support adaptive recentering as an effective preparation phase for obtaining accurate averaged solutions within a fixed total computational budget.

\paragraph{Comparison with a conic solver.}
We compare OE and MP with Clarabel~\citep{ref:GoulartChen:2026} applied to the convex state-value formulation of~\citet{ref:grand-clement-24}.
Before comparing runtimes for refinement, we test how centering and scaling affect Clarabel's accuracy as the spread of optimal state values increases.
In both experiments, our accuracy test follows from Corollary~\ref{cor:residual-error}. We accept a candidate $\widehat Q$ if
\begin{equation}
    e_Q(\widehat Q)
    \leq \frac{\operatorname{Res}_B(\widehat Q)}{1-\gamma}
    \leq \varepsilon.
    \label{eq:numerical-Q-certificate}
\end{equation}
In both experiments, OE averages the last quarter of its iterates and MP the last half of its predictors. %
For the first experiment, we set $\varepsilon=10^{-3}$ and apply six reward shifts to each of 30 two-regime Garnet instances with $(S,A,B,\gamma,\delta,\alpha)=(50,4,10,0.9,0.05,0.5)$.
Each shift raises optimal state values by $d/2$ in one regime and lowers them by $d/2$ in the other, preserving the optimal policy.
Table~\ref{tab:clarabel-spread} compares Clarabel at the scalar midpoint and at the state-dependent center $C$ learned from it by OE in Phase~I.
With $C$ fixed, we test two scalings by writing~\eqref{eq:centered-envelope} as
\[
m^C_{sa}(y)
=\exp\!\left(\frac{r_{sa}-C_s+\gamma\bar C_{sa}}{\alpha}\right)
\min_{p\in\Pset_{sa}}
\prod_{j\in\Sset}
\left[y_j\exp\!\left(\frac{C_j-\bar C_{sa}}{\alpha}\right)\right]^{\gamma p_j}.
\]
The offset $\bar C_{sa}$ redistributes the exponential scaling between the prefactor and the successor terms without changing their product, since $\sum_j p_j=1$ for every admissible $p$.
The \emph{global offset} $\bar C_{sa}=S^{-1}\sum_{j\in\Sset} C_j$ averages over all states.
The \emph{local offset} $\bar C_{sa}=\sum_{j\in\Sset}p^0(j\mid s,a)C_j$ is the nominal mean of the successor centers.

\begin{table}[t]
\centering
\begingroup
\setlength{\tabcolsep}{2pt}
\begin{tabular*}{\linewidth}{@{\extracolsep{\fill}}l*{6}{c}r@{}}
\toprule
Shift $d/\alpha$ & $0$ & $4$ & $8$ & $16$ & $24$ & $32$ & Successful \\
\midrule
Fixed midpoint
  & $1.1\times10^{-7}$ & $2.6\times10^{-7}$ & $0.0494$
  & $4.97$ & $12.9$ & ---
  & $59/180$ \\
Global offset
  & $7.1\times10^{-8}$ & $3.8\times10^{-7}$ & $7.7\times10^{-7}$
  & $5.6\times10^{-6}$ & $0.0564$ & $0.868$
  & $120/180$ \\
Local offset
  & $7.4\times10^{-8}$ & $1.8\times10^{-7}$ & $1.7\times10^{-7}$
  & $7.6\times10^{-8}$ & $1.0\times10^{-7}$ & $4.4\times10^{-7}$
  & $180/180$ \\
\bottomrule
\end{tabular*}
\endgroup
\caption[Clarabel accuracy by value spread]{%
Median Clarabel error $e_Q(\widehat Q)$ against the shifted reference solution on 30 paired Garnet instances per spread.
Both offsets use the same Phase~I center for each case.
Medians include only finite estimates returned within budget.
A dash indicates that no finite estimate was returned within budget.
The last column counts cases in which the Bellman residual certifies $e_Q(\widehat Q)\leq10^{-3}$.}
\label{tab:clarabel-spread}
\end{table}

At $d/\alpha=8$ and $16$, Clarabel meets the target in all 60 cases with either offset and in none with the fixed midpoint.
At $d/\alpha=24$ and $32$, it meets the target in all 60 cases with the local offset and in none with the global offset.
The shifts $\pm d/2$ cancel in the global mean because the two regimes are equally large.
The local offset accounts for the mean successor shift of $+0.3d$ or $-0.3d$ when the nominal probability of reaching the higher-value regime is $0.8$ or $0.2$, respectively.
Clarabel with local offsets, OE and MP meet the target in all 180 cases.
When refinement starts from the same Phase~I action values, the median oracle counts are 33 for RVI, 241 for OE and 396 for MP (see Appendix~\ref{app:value-spread}).

\begin{figure}[t]
    \centering
    \includegraphics[width=\linewidth]{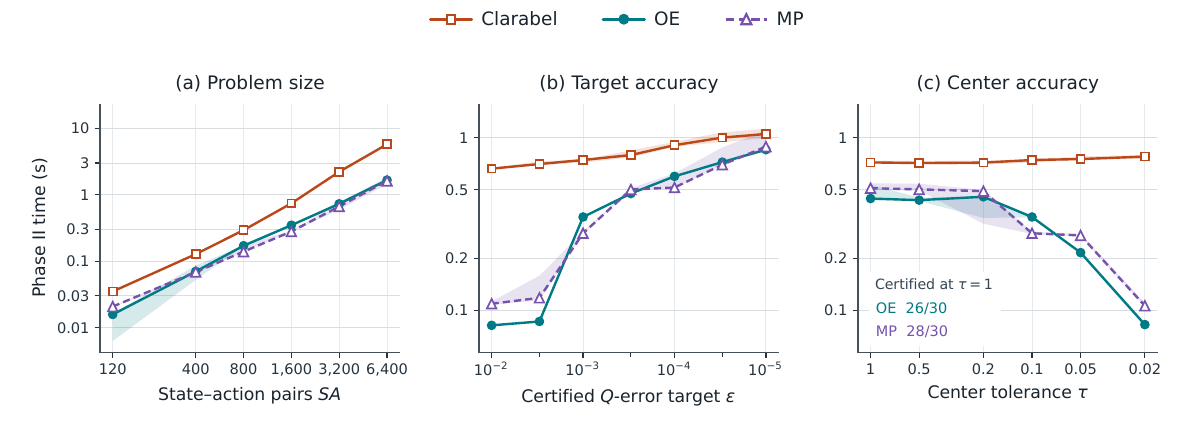}
    \caption[Refinement runtime on random Garnet instances]{%
    Wall-clock time for a fresh run at the smallest tested budget that certifies $e_Q(\widehat Q)\leq\varepsilon$, on 30 paired Garnet instances per setting.
    Each method receives the same center with certified error at most $\tau\alpha$.
    The panels vary (a) the number of state-action pairs, (b) the error target and (c) the center tolerance.
    The remaining parameters stay at $S=400$, $A=4$, $\varepsilon=10^{-3}$ and $\tau=0.1$.
    Lines and bands show medians and interquartile ranges over successful runs, excluding center construction and budget selection.
    All methods succeeded on all 30 instances at each point except at $\tau=1$ in (c), where OE succeeded on 26 and MP on 28.}
    \label{fig:garnet-refinement}
\end{figure}

For the runtime comparison in Figure~\ref{fig:garnet-refinement}, we use Clarabel with local offsets.
To vary the center tolerance independently of the method being timed, we construct a common center $C$.
All three methods receive $C$, its Bellman-residual error bound, and the corresponding action values $Q_C$.
We use this certificate to bound the transformed variables in each problem.
 
For each instance, method and target, we first find the smallest tested budget at which the recovered action values satisfy~\eqref{eq:numerical-Q-certificate}.
We then time a fresh run at this budget, including setup, solution recovery and verification.
These times measure refinement at a known budget and exclude center construction and budget selection.
Appendix~\ref{app:garnet-refinement} gives the implementation details.
At $\varepsilon=10^{-3}$ and $\tau=0.1$, OE and MP both achieve shorter median runtimes than Clarabel at all six problem sizes in Figure~\ref{fig:garnet-refinement}(a).
At $SA=6{,}400$, both are faster on all 30 paired instances.
Median times are $1.660$ seconds for OE and $1.615$ for MP, each less than a third of Clarabel's $5.753$ seconds.
The advantage narrows as the accuracy target tightens (Figure~\ref{fig:garnet-refinement}(b)).
At $SA=1{,}600$, tightening the target from $10^{-3}$ to $10^{-5}$ raises the median number of operator evaluations from $1{,}327$ to $3{,}673$ for OE and from $1{,}190$ to $4{,}314$ for MP.
Clarabel's median iteration count rises from 15 to 23.
At $10^{-5}$, the median times are $0.852$, $0.887$ and $1.051$ seconds for OE, MP and Clarabel, respectively.
The primal-dual methods are more sensitive to center accuracy (Figure~\ref{fig:garnet-refinement}(c)).
Tightening the center tolerance from $0.5\alpha$ to $0.02\alpha$ reduces median runtime by $81\%$ for OE and $79\%$ for MP.
Over the same range, Clarabel's median time changes from $0.71$ to $0.78$ seconds.
The tighter tolerance also raises the median cost of constructing the center from 5 to 32 Bellman evaluations, which the timings exclude.

\paragraph{Sampled refinement.}
We compare sampled MP with two robust $Q$-learning methods at equal sample budgets on Garnet instances and on a maintenance problem with statewise policy constraints.

In both experiments, sampled MP uses the unsmoothed transition oracle ($\kappa=0$).
We first test the methods on structured Garnet instances that satisfy Assumption~\ref{stoch:ass-hard} throughout the refinement domain.
The parameters are $S=30$, $A=4$, $B=6$, $\gamma=0.8$, $\alpha=0.5$, and KL radius $0.002$.
The construction and further parameter combinations are provided in Appendix~\ref{app:numerics}.
All methods start from a shared initialization, and the plotted sample budgets count only subsequent refinement.
We compare sampled MP with DR-Q and VR-DR-Q, adapting the two empirical Bellman algorithms of~\citet[Algorithms~1 and~2]{ref:Wang-24} to the regularized objective.
DR-Q performs stochastic approximation updates using robust Bellman targets computed from transition minibatches, while VR-DR-Q adds a control variate based on an anchor iterate and a larger reference batch.
To solve the same regularized RMDP, we replace their action maximization by the KL-regularized log-sum-exp aggregation,
using the known rewards and the same state-action rectangular ambiguity sets.
On Garnet, each method's parameters are calibrated on separate development instances. 
All transition samples, including the variance-reduction reference batches, are counted.

Lastly, we test sampled refinement with statewise policy constraints. 
Our guarantee for constrained policies in Corollary~\ref{cor:policy-varpi-mp} assumes a known transition model.
We adjust the machine replacement environment by increasing the state space to $32$ deterioration states and allowing four action choices.
Operating, light maintenance, major maintenance and replacement use $0$, $1$, $3$ and $8$ crew units, respectively.
As a restriction, at each state the policy may use at most four units in expectation.
We use $\gamma=0.9$, $\alpha=0.1$, and a KL radius of $0.02$.
The policy constraint binds in 17 states and lowers the optimal replacement probability in the most worn state from $53.7\%$ to $40.3\%$.
MP enforces the crew limit in its primal projection, and the competing Bellman methods maximize over the admissible action distributions in each target.
All three start from the same pilot estimate based on $256$ transitions per state-action pair.

\begin{figure}[tbp]
    \centering
    \includegraphics[width=\linewidth]{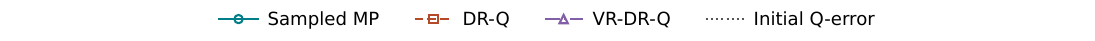}\par
    \begin{subfigure}[t]{0.49\textwidth}
        \centering
        \includegraphics[width=\linewidth]{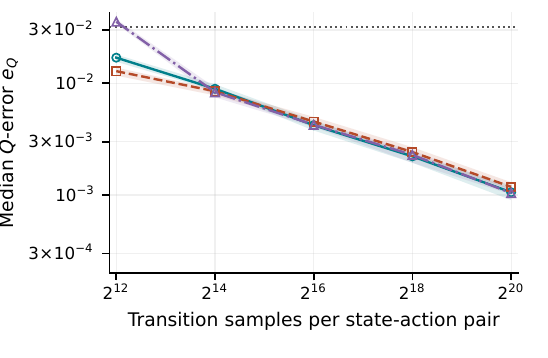}
        \caption{Structured Garnet.}
        \label{fig:numerical-comparison:sampled}
    \end{subfigure}\hfill
    \begin{subfigure}[t]{0.49\textwidth}
        \centering
        \includegraphics[width=\linewidth]{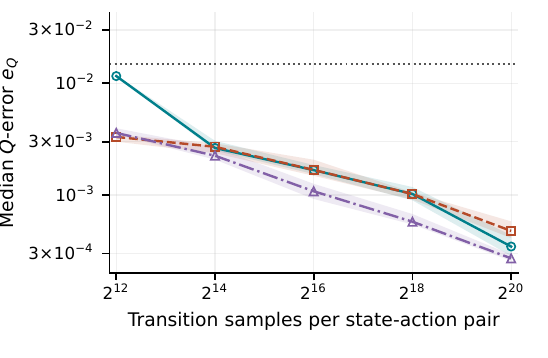}
        \caption{Maintenance with a statewise crew limit.}
        \label{fig:numerical-comparison:constrained}
    \end{subfigure}
    \caption{Sampled refinement of action values. Lines show medians and bands show interquartile ranges over five Garnet instances with five streams each in (a), and 12 paired streams on one maintenance instance in (b). 
    Dotted lines mark the median initial $Q$-error on Garnet and the shared pilot error on maintenance. 
    Both panels report the averaged lifted predictor for MP.
    The sample budgets exclude initialization and include both MP batches and the VR-DR-Q reference batches. 
    Sampled MP uses $n=512$ draws per oracle call on Garnet and $n=1{,}024$ on maintenance, for $2nT$ refinement draws per pair after $T$ updates.
}
    \label{fig:numerical-comparison:stochastic}
\end{figure}

Figure~\ref{fig:numerical-comparison:sampled} shows decreasing median $Q$-errors for all three methods, with sampled MP attaining accuracy comparable to the two Bellman-based alternatives.
At $2^{20}$ samples per state-action pair, the median errors are $1.06\times10^{-3}$ for sampled MP, $1.18\times10^{-3}$ for DR-Q, and $1.04\times10^{-3}$ for VR-DR-Q.
Figure~\ref{fig:numerical-comparison:constrained} gives the corresponding maintenance errors of $3.46\times10^{-4}$, $4.77\times10^{-4}$, and $2.71\times10^{-4}$, respectively.
Thus, averaged sampled MP falls between the two Bellman-based methods at the common endpoint in both experiments.

\section{Conclusion}
We develop an exact centered convex $Q$-formulation for entropy-regularized RMDPs with $(s,a)$-rectangular transition ambiguity.
Exponentiating deviations from a state-dependent center addresses the numerical scaling difficulty identified by~\citet{ref:grand-clement-24}.
Our two-phase primal-dual method estimates the center during a warm start and holds it fixed during refinement.
Under the conditions of Theorem~\ref{thm:fixed-center-rate}, the $O(1/T)$ restricted saddle-gap bound for the full refinement averages implies $O(1/T)$ action-value error and $O(1/T^2)$ regularized robust policy loss at fixed regularization.
For the sample-based method with KL ambiguity, we bound the bias and variance of the empirical saddle operator and derive expected policy-loss guarantees.

Adaptive recentering improves accuracy under a fixed budget that includes the warm start.
With the learned center and local offsets, Clarabel meets the accuracy target even at the largest value spreads tested.
The choice of solver, however, substantially affects runtime.
On the largest random Garnet instances, the median runtimes of OE and MP are each less than a third of Clarabel's when all three methods receive the same center and certify a $Q$-error $\leq10^{-3}$.
The timing advantage narrows at higher accuracy, and our primal-dual methods benefit more from an accurate center.

\subsection*{Use of Generative AI in Manuscript Preparation}
We used ChatGPT (OpenAI, model Astra) to refine the exposition, assist with code development, and support the mathematical analysis. In particular, we asked the model to justify intermediate proof steps under the stated assumptions and to identify potential gaps in the arguments. The mathematical formulation, algorithmic design, and main theoretical results were developed by the authors. We reviewed all AI-assisted work and take full responsibility for the final content.

\subsection*{Acknowledgments}
The authors were supported by the German Research Foundation
under grant SU~1433/2-1.
\bibliographystyle{plainnat}
% In the preprint, expand the journal and series names used in references.bib.
% plainnat wraps both fields in \emph. Keep other titles unchanged.
\begingroup
\newcommand*{\DeclareVenueName}[2]{%
  \expandafter\def\csname venue:#1\endcsname{#2}}
\DeclareVenueName{J. Oper. Res. Soc.}{Journal of the Operational Research Society}
\DeclareVenueName{Management Sci.}{Management Science}
\DeclareVenueName{Math. Program. Comput.}{Mathematical Programming Computation}
\DeclareVenueName{Math. Oper. Res.}{Mathematics of Operations Research}
\DeclareVenueName{J. Mach. Learn. Res.}{Journal of Machine Learning Research}
\DeclareVenueName{Stoch. Syst.}{Stochastic Systems}
\DeclareVenueName{SIAM J. Optim.}{SIAM Journal on Optimization}
\DeclareVenueName{Oper. Res.}{Operations Research}
\DeclareVenueName{PMLR}{Proceedings of Machine Learning Research}
\NewCommandCopy{\bibEmph}{\emph}
\renewcommand*{\emph}[1]{%
  \ifcsname venue:\detokenize{#1}\endcsname
    \bibEmph{\csname venue:\detokenize{#1}\endcsname}%
  \else
    \bibEmph{#1}%
  \fi}
\bibliography{references}
\endgroup

\clearpage
\appendix
\setlength{\emergencystretch}{2.5em}
\section{Bellman preliminaries and regularization}
This section contains the proofs of Proposition~\ref{prop:regularization-bias}, Lemma~\ref{lem:q-contraction}, and Corollaries~\ref{cor:residual-error} and~\ref{cor:policy-performance}.

\label{app:regularization-bias}

\begin{proof}[Proof of Proposition~\ref{prop:regularization-bias}]
For every $\pi\in\Pi$ and $s\in\Sset$,
\[
    0
    \le \KL\!\left(\pi(\cdot\mid s)\Vert\nu(\cdot\mid s)\right)
    \le \sum_{a\in\Aset}\pi(a\mid s)
        \log\frac{1}{\nu(a\mid s)}
    \le K_\nu,
\]
where the middle inequality uses
$\sum_{a\in\mathcal{A}}\pi(a\mid s)\log\pi(a\mid s)\le0$.
Therefore,
\[
\begin{aligned}
    J(s,\pi,P)-J_\alpha(s,\pi,P)
    &=
\alpha\sum_{t=0}^{\infty}\gamma^t
    \mathbb E_s^{\pi,P}\!
    \left[
        \KL\!\left(
            \pi(\cdot\mid S_t)\Vert\nu(\cdot\mid S_t)
        \right)
    \right]
\in\left[0,\frac{\alpha K_\nu}{1-\gamma}\right].
\end{aligned}
\]
This bound holds uniformly over $\pi\in\Pi$ and $P\in\Pset$.
Taking the minimum over $P$ and then the maximum over $\pi$ yields
\[
    V^\star(s)-\frac{\alpha K_\nu}{1-\gamma}
    \le V_\alpha^\star(s)
    \le V^\star(s),
\]
as claimed.
\end{proof}

\begin{proof}[Proof of Lemma~\ref{lem:q-contraction}]
The log-sum-exp map in \eqref{eq:soft-value} is monotone.  
Moreover, for
$\delta=\norm{Q-Q'}_\infty$, componentwise $Q'-\delta\one\leq Q\leq Q'+\delta\one$. 
Translation equivariance of log-sum-exp gives
\[
    V_{Q'}-\delta\one\leq V_Q\leq V_{Q'}+\delta\one,
\]
and hence $\norm{V_Q-V_{Q'}}_\infty\leq\delta$.  
For every probability vector $p\in\Pset_{sa}$,
\[
 \abs{p^\top(V_Q-V_{Q'})}
 \leq\norm{V_Q-V_{Q'}}_\infty.
\]
Taking minima over the same feasible set gives
\[
 \abs{\min_{p\in\Pset_{sa}}p^\top V_Q
       -\min_{p\in\Pset_{sa}}p^\top V_{Q'}}
 \leq\norm{Q-Q'}_\infty.
\]
Multiplication by $\gamma$ proves the contraction property.  
Monotonicity follows from the same argument without absolute values.  
The fixed-point claim is Banach's contraction theorem.
\end{proof}

\begin{proof}[Proof of Corollary~\ref{cor:residual-error}]
Since $V_\alpha^\star=V_{Q_\alpha^\star}$ and the map $Q\mapsto V_Q$ is one-Lipschitz in the sup norm,
\[
\norm{V_Q-V_\alpha^\star}_\infty
\leq
\norm{Q-Q_\alpha^\star}_\infty.
\]
Using the fixed-point identity
$Q_\alpha^\star=\Bop Q_\alpha^\star$ and the contraction property in
Lemma~\ref{lem:q-contraction},
\[
\begin{aligned}
\norm{Q-Q_\alpha^\star}_\infty
&\leq
\norm{Q-\Bop Q}_\infty
+
\norm{\Bop Q-\Bop Q_\alpha^\star}_\infty
\leq
\operatorname{Res}_B(Q)
+
\gamma\norm{Q-Q_\alpha^\star}_\infty.
\end{aligned}
\]
Rearranging proves the first bound. 

It remains to control the induced policy. More generally, consider
$Q,Q'\in\R^{SA}$ and fix a state $s\in\mathcal{S}$. Set
\[
H:=Q-Q',
\qquad
Q_t:=Q'+tH,
\qquad
\pi_t:=\pi_{Q_t},
\qquad t\in[0,1].
\]
Differentiating the softmax policy gives
\[
\frac{\mathrm d}{\mathrm dt}\pi_t(a\mid s)
=
\frac{\pi_t(a\mid s)}{\alpha}
\left(
H_{sa}
-
\sum_{b\in\mathcal{A}}\pi_t(b\mid s)H_{sb}
\right).
\]
Let $\delta_s:=\max_{a\in\mathcal{A}}\abs{H_{sa}}$. By Cauchy-Schwarz,
\[
\begin{aligned}
\norm{
\tfrac{\mathrm d}{\mathrm dt}\pi_t(\cdot\mid s)
}_1
&=
\frac1\alpha
\sum_{a\in\mathcal{A}}\pi_t(a\mid s)
\left|
H_{sa}
-
\sum_{b\in\mathcal{A}}\pi_t(b\mid s)H_{sb}
\right|
\\
&\leq
\frac1\alpha
\left[
\sum_{a\in\mathcal{A}}\pi_t(a\mid s)
\left(
H_{sa}
-
\sum_{b\in\mathcal{A}}\pi_t(b\mid s)H_{sb}
\right)^2
\right]^{1/2}
\\
&\leq
\frac{\delta_s}{\alpha},
\end{aligned}
\]
where the last inequality follows from
\[
\sum_{a\in\mathcal{A}} \pi_t(a\mid s)(H_{sa}-m)^2
=
\sum_{a\in\mathcal{A}} \pi_t(a\mid s)H_{sa}^2-m^2
\leq \delta_s^2,
\qquad
m:=\sum_{b\in\mathcal{A}}\pi_t(b\mid s)H_{sb}.
\]
Integrating the derivative bound over $t\in[0,1]$ and using
$\pi_0=\pi_{Q'}$ and $\pi_1=\pi_Q$ gives
\[
\norm{\pi_Q(\cdot\mid s)-\pi_{Q'}(\cdot\mid s)}_1
\leq
\frac1\alpha\max_{a\in\mathcal{A}}\abs{Q_{sa}-Q'_{sa}}.
\]
Setting $Q'=Q_\alpha^\star$ and maximizing over states yields
\[
\max_{s\in\mathcal{S}}
\norm{\pi_Q(\cdot\mid s)-\pi_\alpha^\star(\cdot\mid s)}_1
\leq
\frac{\norm{Q-Q_\alpha^\star}_\infty}{\alpha}
\leq
\frac{\operatorname{Res}_B(Q)}{\alpha(1-\gamma)},
\]
where the last inequality follows from the first residual bound.
\end{proof}

\begin{proof}[Proof of Corollary~\ref{cor:policy-performance}]
Applying~\eqref{eq:fixed-policy-bellman} with $\pi=\pi_Q$ and $V=V_Q$,
and using~\eqref{eq:soft-value} and~\eqref{eq:robust-soft-q-operator}, gives
\[
    (\mathcal T_\alpha^{\pi_Q}V_Q)(s)-V_Q(s)
    =\sum_{a\in\Aset}\pi_Q(a\mid s)
    \bigl[(\Bop Q)(s,a)-Q(s,a)\bigr].
\]
Taking sup norms gives
$\norm{\mathcal T_\alpha^{\pi_Q}V_Q-V_Q}_\infty\leq\operatorname{Res}_B(Q)$.
The contraction of $\mathcal T_\alpha^{\pi_Q}$ then yields
$\norm{V_Q-V_\alpha^{\pi_Q}}_\infty\leq\operatorname{Res}_B(Q)/(1-\gamma)$.
To bound the regularized policy loss, fix $s\in\Sset$ and write $H:=Q-Q_\alpha^\star$.
Let $Q_t:=Q-tH$ and $f_s(t):=V_{Q_t}(s)$ for $t\in[0,1]$.
Differentiating~\eqref{eq:soft-value} gives
\[
    f_s'(t)=-\sum_{a\in\Aset}\pi_{Q_t}(a\mid s)H_{sa},
    \qquad
    f_s''(t)=\frac{1}{\alpha}
       \operatorname{Var}_{a\sim\pi_{Q_t}(\cdot\mid s)}(H_{sa})
    \leq \frac{\operatorname{span}(H_s)^2}{4\alpha}.
\]
The last inequality follows from Popoviciu's inequality on
variances~\citep{popoviciu1935equations,lim2022geometrical},
which bounds the variance of any random variable supported
on an interval of length $\ell$ by $\ell^2/4$.
Indeed, for any fixed $s\in\Sset$, the random variable
$H_{sa}$ with $a\sim\pi_{Q_t}(\cdot\mid s)$ takes values
in an interval of length $\operatorname{span}(H_s)$.
Write $D_s:=V_\alpha^\star(s)-(\mathcal T_\alpha^{\pi_Q}V_\alpha^\star)(s)$
for the one-step Bellman loss at $s$.
Applying~\eqref{eq:fixed-policy-bellman} with $\pi=\pi_Q$ and
$V=V_\alpha^\star$, and using $Q_{V_\alpha^\star}=Q_\alpha^\star$, gives
\[
    D_s=\sum_{a\in\Aset}\pi_Q(a\mid s)
    \left[
        V_\alpha^\star(s)-Q_\alpha^\star(s,a)
        +\alpha\log\frac{\pi_Q(a\mid s)}{\nu(a\mid s)}
    \right].
\]
By~\eqref{eq:soft-policy},
$V_\alpha^\star(s)-Q_\alpha^\star(s,a)
=-\alpha\log(\pi_\alpha^\star(a\mid s)/\nu(a\mid s))$.
Combining the two logarithms in the bracket gives the first equality below.
Substituting $\alpha\log(\pi_Q(a\mid s)/\nu(a\mid s))=Q(s,a)-V_Q(s)$
into the same bracket gives the second expression for $D_s$.
\begin{align*}
    D_s
    &= \alpha\KL\!\left(\pi_Q(\cdot\mid s)\Vert\pi_\alpha^\star(\cdot\mid s)\right)\\
    &= V_\alpha^\star(s)-V_Q(s)
       +\sum_{a\in\Aset}\pi_Q(a\mid s)H_{sa}\\
    &= f_s(1)-f_s(0)-f_s'(0)
     = \int_0^1(1-t)f_s''(t)\,\mathrm dt
    \leq \frac{\operatorname{span}(H_s)^2}{8\alpha},
\end{align*}
where the integral representation follows from Taylor's theorem
with integral remainder, and the final inequality follows
from the uniform bound on $f_s''(t)$ and
$\int_0^1(1-t)\,\mathrm dt=1/2$.
As $\mathcal T_\alpha^{\pi_Q}$ is a $\gamma$-contraction with fixed point
$V_\alpha^{\pi_Q}$,
\[
    (1-\gamma)L_\pi(Q)
    \leq \norm{V_\alpha^\star-\mathcal T_\alpha^{\pi_Q}V_\alpha^\star}_\infty.
\]
Taking the maximum over $s$ and using $\operatorname{span}(H_s)\leq 2e_Q(Q)$
proves the two bounds.
\end{proof}

\section{Certified domains, multipliers and recovery guarantees}
\label{app:multiplier-caps}

\begin{proof}[Proof of Proposition~\ref{prop:constructive-multipliers}]
For every $(s,a)$, choose
\(
    p_{sa}^\star
    \in\operatorname*{arg\,min}_{p\in\Pset_{sa}}
    p^\top V_\alpha^\star
\)
and define
\[
    \pi_\alpha^\star(a\mid s)
    =\frac{\nu(a\mid s)q_{sa}^\star}{y_s^\star},
    \qquad
    \mathsf P_{sj}^\star
    :=\sum_{a\in\Aset}
      \pi_\alpha^\star(a\mid s)p_{sa,j}^\star,
    \qquad
    Y:=\Diag(y^\star).
\]
Since $y^\star=\mathsf A q^\star$, the matrix
$\mathsf P^\star$ is row-stochastic.
Let $G\in\R^{SA\times S}$ have entries
\[
    G_{(s,a),j}
    :=\frac{\gamma q_{sa}^\star p_{sa,j}^\star}{y_j^\star}.
\]

For each $(s,a)$, fix $p_{sa}^\star$ and define the corresponding function in~\eqref{eq:centered-envelope} by
\[
\varphi_{sa}^C(y)
:=
\exp\!\left(
\frac{r_{sa}-C_s+\gamma(p_{sa}^\star)^\top C}{\alpha}
\right)
\prod_{j\in\Sset}y_j^{\gamma p_{sa,j}^\star}.
\]
This function is concave in $y>0$, since its exponents are
nonnegative and sum to $\gamma<1$.
By \eqref{eq:centered-envelope} and the choice of
$p_{sa}^\star$,
\[
m_{sa}^C(y)\leq\varphi_{sa}^C(y)
\quad\text{for all }y>0,
\qquad
\varphi_{sa}^C(y^\star)=m_{sa}^C(y^\star)=q_{sa}^\star.
\]
Since
$\partial_j\varphi_{sa}^C(y^\star)=G_{(s,a),j}$,
the supporting-hyperplane inequality for each
$\varphi_{sa}^C$ gives, componentwise,
\[
m^C(y)\leq m^C(y^\star)+G(y-y^\star),
\qquad y>0.
\]
This argument does not require differentiability of $m^C$.
Moreover,
\(
    \mathsf A G
    =\gamma Y\mathsf P^\star Y^{-1}.
\)
Since $\mathsf P^\star$ is row-stochastic and $\gamma<1$,
the inverse below exists and is entrywise nonnegative. Set
\[
    d:=\bigl(I-\gamma(\mathsf P^\star)^\top\bigr)^{-1}Yc,
    \qquad
    \mu^\star:=Y^{-1}d,
    \qquad
    \lambda^\star:=\mathsf A^\top\mu^\star.
\]
These definitions give
\[
\begin{aligned}
    \mu^\star-G^\top\lambda^\star
    &=Y^{-1}\bigl(I-\gamma(\mathsf P^\star)^\top\bigr)d
      =c,\\
    -\mathsf A^\top\mu^\star+\lambda^\star&=0.
\end{aligned}
\]
Together with the supergradient inequality, these stationarity
identities imply
\[
    \Lagr_C(x,u^\star)
    \ge \Lagr_C(x^\star,u^\star),
    \qquad x>0,
\]
where $x^\star=(y^\star,q^\star)$.
Since
$y^\star-\mathsf A q^\star=0$ and
$q^\star-m^C(y^\star)=0$, we also have
\[
    \Lagr_C(x^\star,u)=-c^\top y^\star
\]
for every unrestricted admissible multiplier $u$.
Thus $(x^\star,u^\star)$ is an unrestricted saddle point.

The nonnegative resolvent gives $d\ge Yc$, hence
$\mu^\star\ge c>0$ and
$\lambda_{sa}^\star=\nu(a\mid s)\mu_s^\star>0$.
Furthermore, row-stochasticity implies
\(
    \sum_{j=1}^S d_j=\frac{c^\top y^\star}{1-\gamma}.
\)
Using~\eqref{eq:center-dependent-y-bound}, we obtain
\[
\begin{aligned}
    \norm{\mu^\star}_\infty
    &\le
    \frac{\sum_{j=1}^S d_j}{\min_j y_j^\star}
    \le
    \frac{\norm{c}_1}{1-\gamma}
    \frac{\max_j y_j^\star}{\min_j y_j^\star}
    \le M_C.
\end{aligned}
\]
Finally, $\nu(a\mid s)\le1$ gives
$\norm{\lambda^\star}_\infty\le
\norm{\mu^\star}_\infty\le M_C$.
\end{proof}

\begin{proof}[Proof of Proposition~\ref{prop:gap-recovery}]
We use the fixed-center notation of Section~\ref{sec:fixed-center-refinement}.
Write
\[
    e:=y-\mathsf A q,
    \qquad
    h:=q-m(y),
    \qquad
    f^\star:=-c^\top y^\star.
\]
Choose the unrestricted saddle multiplier from
Proposition~\ref{prop:constructive-multipliers}.
The cap conditions and
$\lambda_{sa}^\star\ge\nu(a\mid s)c_s$
ensure that
\[
    u'
    :=
    \bigl(
        \mu^\star+\rho\operatorname{sign}(e),\,
        \lambda^\star+b_{\mathrm{rec}}\operatorname{sign}(h)
    \bigr)
    \in\mathcal U,
\]
where the sign is taken componentwise.
Since $x^\star\in\mathcal X$ and
$\Lagr(x^\star,u)=f^\star$ for every $u\in\mathcal U$,
the definition of the restricted gap gives
\[
\begin{aligned}
    \Gap(x,u)
    &\ge \Lagr(x,u')-\Lagr(x^\star,u)\\
    &=\Lagr(x,u^\star)-f^\star
      +\rho\norm{e}_1+b_{\mathrm{rec}}\norm{h}_1\\
    &\ge \rho\norm{e}_1+b_{\mathrm{rec}}\norm{h}_1.
\end{aligned}
\]
The last inequality uses the unrestricted saddle property.
To obtain the quantitative bound, observe that monotonicity and
homogeneity imply
\[
\begin{aligned}
    \min_{s\in\mathcal{S},a
    \in\mathcal{A}}m_{sa}(y)
    &\ge \min_{s\in\mathcal{S},a
    \in\mathcal{A}}m_{sa}(\underline y\one)
    =e^{(1-\gamma)\xi}\underline q
      \ge\underline q.
\end{aligned}
\]
Also, every coordinate of $q$ and $\mathsf A q$ is at least
$\underline q$. The logarithm therefore satisfies
\[
    \norm{\log q-\log m(y)}_\infty
    \le\frac{\norm{h}_\infty}{\underline q},
\quad
\text{and}
\quad
    \norm{\log y-\log(\mathsf A q)}_\infty
    \le
    \frac{\norm{e}_\infty}{
        \min\{\underline y,\underline q\}}.
\]
From~\eqref{eq:centered-envelope}, for all positive $v,w$,
\[
    \norm{\log m(v)-\log m(w)}_\infty
    \le\gamma\norm{\log v-\log w}_\infty.
\]
Thus
\[
\begin{aligned}
    \operatorname{Res}_B(Q(q))
    &=\alpha
      \norm{\log q-\log m(\mathsf A q)}_\infty\\
    &\le\alpha\left[
        \frac{\norm{h}_\infty}{\underline q}
        +
        \frac{\gamma\norm{e}_\infty}{
            \min\{\underline y,\underline q\}}
    \right]\\
    &\le\alpha\left[
        \frac{1}{b_{\mathrm{rec}}\underline q}b_{\mathrm{rec}}\|h\|_1+\frac{\gamma}{\rho \min\{\underline y,\underline q\}}\rho\|e\|_1\right]\\
    &\le K ( b_{\mathrm{rec}}\|h\|_1+\rho\|e\|_1)\\
    &\le K \Gap(x,u).
\end{aligned}
\]
The second inequality in~\eqref{eq:gap-bellman-bound} follows from
Corollary~\ref{cor:residual-error}.
\end{proof}

\section{Saddle operator regularity under KL ambiguity}
\label{app:KL-regularity}
Fix a state-action pair $(s,a)\in\Sset\times\Aset$.
Let $p^0_{sa}\in\Delta(\Sset)$ denote the nominal transition distribution defining the KL ambiguity set, where $p^0_{sa,j}$ is the nominal probability of transitioning to state $j$.
Write
\[
I_{sa}:=\{j\in\Sset:p^0_{sa,j}>0\}
\]
for its support, and assume $\delta_{sa}>0$ and $|I_{sa}|\geq2$.
Recall that $v^C(y)=C+\alpha\log y$.
For $y\in\mathcal Y_C$, define
\[
M_{sa}(y)
:=
\operatorname*{arg\,min}_{j\in I_{sa}}v_j^C(y),
\qquad
\delta_{sa}^{\mathrm{sat}}(y)
:=
-\log\!\left(
\sum_{j\in M_{sa}(y)}p^0_{sa,j}
\right).
\]
Here, $M_{sa}(y)$ is the set of nominally reachable states with the smallest continuation value, and the sum inside the logarithm is their total nominal probability.
The quantity $\delta_{sa}^{\mathrm{sat}}(y)$ is the smallest KL divergence among distributions supported on $M_{sa}(y)$, attained by conditioning $p^0_{sa}$ on this set.
Thus, when $\delta_{sa}\geq\delta_{sa}^{\mathrm{sat}}(y)$, the robust continuation value equals $\min_{j\in I_{sa}}v_j^C(y)$.
When $0<\delta_{sa}<\delta_{sa}^{\mathrm{sat}}(y)$, the minimizing transition is unique and has the positive-temperature representation~\eqref{eq:kl-worst-case-transition}.

\begin{proof}[Proof of Proposition~\ref{prop:KL-sufficient-smoothness}]
To see why Assumption~\ref{ass:smooth-oracle} holds, recall that the definition of $\mathcal Y_C$ gives
\[
    |v_j^C(y)-C_j|
    \leq \varepsilon_C+\alpha\xi
    \qquad
    (y\in\mathcal Y_C,\ j\in\Sset).
\]
Consequently, the center-separation condition gives
\[
    \max_{j\in I_{sa}}v_j^C(y)
    -
    \min_{j\in I_{sa}}v_j^C(y)
    \geq
    \max_{j\in I_{sa}}C_j
    -
    \min_{j\in I_{sa}}C_j
    -
    2(\varepsilon_C+\alpha\xi)
    >0.
\]
Thus $M_{sa}(y)$ is a proper subset of $I_{sa}$.
Together with the radius condition, this yields
\[
    0<\delta_{sa}
    <\delta_{sa}^{\mathrm{face}}
    \leq\delta_{sa}^{\mathrm{sat}}(y)
    \qquad
    \text{for every }y\in\mathcal Y_C.
\]
The minimizing transition is therefore unique and has the positive-temperature representation given above throughout $\mathcal Y_C$.
Let $p_\tau(y)$ denote the exponentially tilted distribution in~\eqref{eq:kl-worst-case-transition}, with $\tau_{sa}(y)$ replaced by $\tau>0$.
The optimal transition distribution satisfies
\[
p^\star_{sa}(y)=p_{\tau_{sa}(y)}(y),
\]
where $\tau_{sa}(y)$ is the unique positive temperature for which the KL constraint holds with equality.
For fixed $y$, the KL divergence of $p_\tau(y)$ satisfies
\[
    \frac{\partial}{\partial\tau}
    \KL\!\left(p_\tau(y)\Vert p^0_{sa}\right)
    =
    -\frac{
        \operatorname{Var}_{p_\tau(y)}\!\left(v^C(y)\right)
    }{\tau^3}
    <0,
\]
because $p_\tau(y)$ has full support on $I_{sa}$ and $v^C(y)$ is nonconstant on that support.
Define
\[
F_{sa}(\tau,y)
:=
\KL\!\left(p_\tau(y)\Vert p^0_{sa}\right)-\delta_{sa}.
\]
Since the nominal support $I_{sa}$ is fixed and the exponential-tilt normalizer is strictly positive, $F_{sa}$ is smooth on $(0,\infty)\times\mathbb R_{++}^{S}$.
For every $y_0\in\mathcal Y_C$,
\[
F_{sa}(\tau_{sa}(y_0),y_0)=0,
\qquad
\partial_\tau F_{sa}(\tau_{sa}(y_0),y_0)<0.
\]
The implicit function theorem therefore provides a smooth temperature function on an open neighborhood of $y_0$, including when $y_0$ lies on the boundary of $\mathcal Y_C$.
Uniqueness of the positive-temperature root ensures that these local functions agree on overlaps, yielding a smooth function $\tau_{sa}$ on an open neighborhood of $\mathcal Y_C$.
By composition, $p^\star_{sa}(y)=p_{\tau_{sa}(y)}(y)$ is smooth on that neighborhood as well.
Together with~\eqref{eq:envelope-gradient}, this makes $m^C_{sa}$ smooth on that neighborhood.
Its Hessian is bounded on the compact box $\mathcal Y_C$, so its gradient is Lipschitz continuous there.

If $\delta_{sa}=0$ or $|I_{sa}|=1$, the ambiguity set is a singleton and $m^C_{sa}$ is smooth on the positive orthant, without any additional condition.
Combining these observations over all state-action pairs proves the continuous differentiability of $m^C$ and Lipschitz continuity of $Jm^C$ required by Assumption~\ref{ass:smooth-oracle}.
\end{proof}

\section{Convergence analysis with a known transition model}
\label{app:convergence-deterministic}

This section proves the deterministic guarantees for the two-phase primal--dual method.
We first establish the prox inequality in the mixed Bregman geometry, then prove the certified warm-start guarantees. 
Lastly, we derive the fixed-center ergodic gap bounds for operator extrapolation and Mirror-Prox stated in Theorem~\ref{thm:fixed-center-rate}.

\subsection{Mirror geometry and prox inequality}
Fix a center $C$ and its compact domain $\mathcal Z_C$, and suppress the dependence on $C$ below.
The following geometry and prox inequality are used both on each fixed-center interval of the warm start and in the refinement phase.

For the analysis, we need the Bregman divergence~\eqref{eq:bregman-divergence} to control the size of an update. 
On the compact primal boxes, the entropy Hessian is bounded below by $\sigma_{\mathrm p}I$, where
\[
\sigma_{\mathrm p}
:=
\frac{1}{\max\{\overline y,\overline q\}}.
\]
This motivates the definition of a scaled norm
\[
\norm{z}_{\eta,\beta}^2
:=
\frac{\sigma_{\mathrm p}}{\eta}
\left(\norm{y}_2^2+\norm{q}_2^2\right)
+
\frac{1}{\beta}
\left(\norm{\mu}_2^2+\norm{\lambda}_2^2\right).
\]
With this choice, $\Psi_{\eta,\beta}$ is $1$-strongly convex on $\mathcal Z$, so
\[
D_{\eta,\beta}(w,z)
\geq
\frac12\norm{w-z}_{\eta,\beta}^2,
\qquad w,z\in\mathcal Z.
\]
The corresponding dual norm measures operator directions
\[
\norm{g}_{\eta,\beta,*}^2
=
\frac{\eta}{\sigma_{\mathrm p}}
\left(\norm{g^y}_2^2+\norm{g^q}_2^2\right)
+
\beta
\left(\norm{g^\mu}_2^2+\norm{g^\lambda}_2^2\right).
\]

\paragraph{Lipschitz modulus in the mixed geometry.}
The admissible update scales depend on how rapidly the saddle operator changes relative to the geometry of the prox map.
Accordingly, let $L_{\eta,\beta}$ be a constant satisfying
\begin{equation}
\norm{F(z)-F(z')}_{\eta,\beta,*}
\leq
L_{\eta,\beta}\norm{z-z'}_{\eta,\beta},
\qquad z,z'\in\mathcal Z.
\label{eq:scaled-lipschitz}
\end{equation}
This is the Lipschitz constant that enters the convergence conditions for both refinement methods.

If $F$ is $L_2$-Lipschitz in the Euclidean norm, comparison with the scaled norm and its dual gives
\begin{equation}
L_{\eta,\beta}
\leq
L_2\max\left\{
  \frac{\eta}{\sigma_{\mathrm p}},\,\beta
\right\}.
\label{eq:euclidean-sufficient-bound}
\end{equation}

\begin{lemma}[Three-point prox inequality]
\label{lem:three-point}
Let $z^+=\prox_z(g)$. Then, for every
$w\in\mathcal Z$,
\begin{equation}
\ip{g}{z^+-w}
\leq
D_{\eta,\beta}(w,z)
-
D_{\eta,\beta}(w,z^+)
-
D_{\eta,\beta}(z^+,z).
\label{eq:three-point}
\end{equation}
\end{lemma}

\begin{proof}
Optimality of $z^+$ in \eqref{eq:prox-map} gives
\[
\left\langle
g+\nabla\Psi_{\eta,\beta}(z^+)
-\nabla\Psi_{\eta,\beta}(z),
w-z^+
\right\rangle
\geq0
\qquad
\bigl(w\in\mathcal Z\bigr).
\]
Consequently,
\[
\ip{g}{z^+-w}
\leq
\left\langle
\nabla\Psi_{\eta,\beta}(z^+)
-\nabla\Psi_{\eta,\beta}(z),
w-z^+
\right\rangle.
\]
The Bregman three-point identity gives
\[
\left\langle
\nabla\Psi_{\eta,\beta}(z^+)
-\nabla\Psi_{\eta,\beta}(z),
w-z^+
\right\rangle
=
D_{\eta,\beta}(w,z)
-
D_{\eta,\beta}(w,z^+)
-
D_{\eta,\beta}(z^+,z).
\]
Combining the preceding two displays proves
\eqref{eq:three-point}.
\end{proof}

\subsection{Certified recentering warm start}
\label{app:certified-warmstart}

Algorithm~\ref{alg:warmup} details the warm start of Algorithm~\ref{alg:warmup-overview}.
It uses the stored certificate $E_j$ from~\eqref{eq:certified-warmstart-update} as $\varepsilon_{C^{(j)}}$ in the domain bounds~\eqref{eq:center-dependent-primal-boxes} and~\eqref{eq:multiplier-caps}, with fixed margins $\xi,\rho>0$.

\paragraph{Dual reset.}
Let $\mathcal U^+$ be the rebuilt dual box after recentering. 
The primal stationarity equations in~\eqref{eq:saddle operator}, evaluated at $(C^+,y^+)$, reduce to $\lambda=\mathsf A^\top\mu$ and $M^+\mu=c$, where $M^+:=I-Jm^{C^+}(y^+)^\top\mathsf A^\top$. 
Choose any least-squares solution $\widetilde\mu^+$ of $M^+\mu=c$. 
The projected stationarity target is
\[
  \widetilde u^+
  :=\Pi_{\mathcal U^+}\bigl(\widetilde\mu^+,\mathsf A^\top\widetilde\mu^+\bigr).
\]
Using the same damping parameter $\theta$ as in the center update, set
\begin{equation}
  u^+:=\Pi_{\mathcal U^+}\bigl((1-\theta)u+\theta\widetilde u^+\bigr).
  \label{eq:uPlus}
\end{equation}

\paragraph{Feasibility after recentering.}
If $y\in\mathcal Y$ before recentering, the update $y^+=y^{1-\theta}$ gives
\[
  \norm{\log y^+}_\infty
  =(1-\theta)\norm{\log y}_\infty
  \leq (1-\theta)(E/\alpha+\xi)
  \leq E^+/\alpha+\xi.
\]
Thus $y^+\in\mathcal Y^+$, so the stated regularity assumptions apply to the Jacobian at $y^+$. 
The updated action coordinates $q^+$ remain positive and may lie outside $\mathcal Q^+$. 
Since $F_{C^+}$ is affine in $q$ and the mirror function is defined at positive primal points, the next prox step is well defined and returns a point in $\mathcal Z^+$.
If the warm start ends before that step, the final projection provides a feasible refinement initialization.

\begin{algorithm}[t]
\caption{Certified adaptive recentering warm start:
detailed implementation}
\label{alg:warmup}
\begin{algorithmic}[1]
\Require Initial data and parameters as in
         Algorithm~\ref{alg:warmup-overview}.
\Ensure $(\widehat C,\widehat E,
          \mathcal Z_{\widehat C},z_0^{\mathrm r})$.
\State $(C,E,\mathcal Z,z)
       \gets(C^{(0)},E_0,\mathcal Z^{(0)},z_0)$.
\State $(j,k)\gets(0,0)$;
       $G^{\mathrm{cache}}\gets\varnothing$.
\While{$E>\varepsilon_{\mathrm{ctr}}$}
    \State $(y,q,u)\gets z$.
    \State Evaluate $G\gets F_C(z)$,
           retaining $m^C(y)$.
    \State $\displaystyle
           \overline{\varepsilon}_v
           \gets\frac{\alpha}{1-\gamma}
           \norm{\log y-\log(\mathsf A m^C(y))}_\infty$.
    \If{$\overline{\varepsilon}_v\leq a_{\mathrm{rec}}E$}
        \State $C^{(j+1)}
               \gets(1-\theta)C+\theta v^C(y)$.
        \State $E_{j+1}
               \gets(1-\theta)E+\theta\overline{\varepsilon}_v$.
        \State Construct $\mathcal Z^{(j+1)}$
               from $(C^{(j+1)},E_{j+1})$
               using \eqref{eq:center-dependent-primal-boxes}
               and \eqref{eq:multiplier-caps}.
        \State $(y^+,q^+)
               \gets\bigl(y^{1-\theta},
               (q_{sa}y_s^{-\theta})_{s,a}\bigr)$.
        \State Compute $u^+$ by \eqref{eq:uPlus}
               at $(C^{(j+1)},y^+)$,
               using $\mathcal U^+=\mathcal U^{(j+1)}$.
        \State $(C,E,\mathcal Z,z)
               \gets(C^{(j+1)},E_{j+1},
               \mathcal Z^{(j+1)},(y^+,q^+,u^+))$.
        \State $j\gets j+1$;
               $G^{\mathrm{cache}}\gets\varnothing$.
    \Else
        \If{$k\geq K_{\mathrm w}$}
            \State \textbf{break}
        \EndIf
        \If{$G^{\mathrm{cache}}=\varnothing$}
            \State Choose $\eta_j,\beta_j>0$
                   satisfying \eqref{eq:certified-warmstart-step},
                   fixed until the next recentering.
            \State $H\gets G$.
        \Else
            \State $H\gets2G-G^{\mathrm{cache}}$.
        \EndIf
        \State $z\gets\prox_z(H)$,
               using $\mathcal Z$ and $(\eta_j,\beta_j)$.
        \State $G^{\mathrm{cache}}\gets G$;
               $k\gets k+1$.
    \EndIf
\EndWhile
\State $(\widehat C,\widehat E,\mathcal Z_{\widehat C})
       \gets(C,E,\mathcal Z)$.
\State $z_0^{\mathrm r}
       \gets\Pi_{\mathcal Z_{\widehat C}}(z)$.
\end{algorithmic}
\end{algorithm}

\begin{proof}[Proof of Proposition~\ref{prop:certified-warmstart}]
\emph{\ref{item:prop:warmstart:i} Certificate propagation.}
For $v=v^{C^{(j)}}(y)$, the exact-evaluation case of \eqref{eq:residual-center-error-bound} gives
$\norm{v-V_\alpha^\star}_\infty\leq\overline{\varepsilon}_v$.
At an accepted recentering,~\eqref{eq:certified-warmstart-update} and the triangle inequality give, whenever $E_j$ is valid,
\[
  \norm{C^{(j+1)}-V_\alpha^\star}_\infty
  \leq(1-\theta)E_j
    +\theta\overline{\varepsilon}_v
    =E_{j+1}
  \leq\bigl[1-\theta(1-a_{\mathrm{rec}})\bigr]E_j.
\]
Induction proves \eqref{eq:certified-warmstart-contraction}.
The ratio of the state-coordinate bounds follows from \eqref{eq:center-dependent-primal-boxes}.

\medskip
\emph{\ref{item:prop:warmstart:ii} A fixed-center continuation.}
Fix a center $C^{(j)}$, $j\in\mathbb N$ and corresponding domain $\mathcal Z^{(j)}$, with $E_j>\varepsilon_{\mathrm{ctr}}$.
Write $C=C^{(j)}$, $m=m^C$, $\mathcal Z=\mathcal Z^{(j)}$,
$F=F_C$ and abbreviate the mirror function, divergence and scaled norm on this domain by
$\Psi$,
$D$, and $\norm{\cdot}$.
By~\eqref{eq:euclidean-sufficient-bound} and~\eqref{eq:certified-warmstart-step}, $F$ has a scaled Lipschitz bound $L<1/2$.
With the center, domain and step sizes held fixed, we index the infinite sequence of OE updates by $\ell=0,1,\ldots$.
The algorithm's global OE counter remains $k$.
The initial point $z_0$ here is the initial iterate at the fixed center.

Choose a saddle point $z^\star\in\mathcal Z$ using Proposition~\ref{prop:constructive-multipliers}.
For $\ell\geq2$, set
\[
  d_\ell:=z_\ell-z_{\ell-1},
  \qquad
  \Delta_\ell:=F(z_\ell)-F(z_{\ell-1}),
\quad
\text{and}
\quad
  \Phi_\ell
  :=D(z^\star,z_\ell)
    -\ip{\Delta_\ell}{z_\ell-z^\star}
    +\tfrac L2\norm{d_\ell}^2.
\]
Starting at $\ell=2$ ensures that every point used in a Lipschitz or strong-convexity estimate lies in $\mathcal Z$.
By monotonicity and~\eqref{eq:VI}, 
$\ip{F(z_{\ell+1})}{z_{\ell+1}-z^\star}\geq0$.
Apply Lemma~\ref{lem:three-point} with direction $F(z_\ell)+\Delta_\ell$ and comparison point $z^\star$.
Using
$F(z_{\ell+1})=F(z_\ell)+\Delta_{\ell+1}$
and the definition of $\Phi_\ell$, we obtain
\begin{equation}
\begin{aligned}
\label{eq:certified-warmstart-descent}
  \Phi_{\ell+1}-
  \Phi_\ell
  &\leq{}
    -D(z_{\ell+1},z_\ell)
  -\ip{\Delta_\ell}{d_{\ell+1}}
    +\tfrac L2\left(\norm{d_{\ell+1}}^2-\norm{d_\ell}^2\right)\\
   &\le-(\tfrac 12 -L)\norm{d_{\ell+1}}^2.       
\end{aligned}
\end{equation}
The second inequality uses
\(
  D(z_{\ell+1},z_\ell)
  \geq\tfrac12\norm{d_{\ell+1}}^2
\)
and
\(
  -\ip{\Delta_\ell}{d_{\ell+1}}
  \leq\tfrac L2\norm{d_\ell}^2
       +\tfrac L2\norm{d_{\ell+1}}^2.
\)
The same strong convexity and Young bounds give 
\(
  \Phi_\ell
  \geq(1-L)\norm{z_\ell-z^\star}^2/2
  \geq0.
\)
Summing~\eqref{eq:certified-warmstart-descent} and using $L<1/2$ therefore gives
\[
  \sum_{\ell=2}^{\infty}
  \norm{z_{\ell+1}-z_\ell}^2
  \leq\frac{\Phi_2}{1/2-L}
  <\infty.
\]
Thus for successive iterates, $\norm{z_{\ell+1}-z_\ell}\to0$.

By compactness of $\mathcal Z$, choose a convergent subsequence $z_{\ell_i}\to\bar z$.
Since successive differences tend to zero, both neighboring subsequences have the same limit. Indeed,
\[
  \norm{z_{\ell_i\pm1}-\bar z}
  \leq\norm{z_{\ell_i\pm1}-z_{\ell_i}}
       +\norm{z_{\ell_i}-\bar z}
  \longrightarrow0.
\]
Optimality of the prox update gives, for every $w\in\mathcal Z$,
\[
  \left\langle
    2F(z_\ell)-F(z_{\ell-1})
    +\nabla\Psi(z_{\ell+1})-\nabla\Psi(z_\ell),
    w-z_{\ell+1}
  \right\rangle
  \geq0.
\]
Continuity of $F$ and $\nabla\Psi$ on $\mathcal Z$ allows passage to the limit along $\ell_i$, so $\bar z$ solves~\eqref{eq:VI} and has zero restricted gap.
By the recovery argument in Appendix~\ref{app:multiplier-caps}, zero restricted gap implies
$\bar y=\mathsf A\bar q$ and $\bar q=m(\bar y)$.
Hence $v^{C^{(j)}}(\bar y)$ is the fixed point of $\mathcal T_\alpha^V$, so
$v^{C^{(j)}}(y_{\ell_i})\to V_\alpha^\star$.
By continuity of $\mathcal T_\alpha^V$, the corresponding Bellman-residual certificates
tend to zero along this subsequence, i.e., $\overline{\varepsilon}_{v_{\ell_i}}\to0$.
The uncapped algorithm run follows the continuation until the test $\overline{\varepsilon}_{v_\ell}\le a_{\mathrm{rec}}E_j$ succeeds.
Since $a_{\mathrm{rec}}E_j>0$, this occurs after finitely many OE updates.

By part~\ref{item:prop:warmstart:i}, if $E_0>\varepsilon_{\mathrm{ctr}}$, at most
\begin{equation}
  \left\lceil
    \frac{\log(E_0/\varepsilon_{\mathrm{ctr}})}
    {-\log\bigl(1-\theta(1-a_{\mathrm{rec}})\bigr)}
  \right\rceil
  \label{eq:certified-warmstart-event-bound}
\end{equation}
accepted recenterings suffice to reach the target.
Each is reached in finitely many OE updates, so the total number of updates is finite. 
When $E_0\leq\varepsilon_{\mathrm{ctr}}$, the warm start ends immediately.
Part~\ref{item:prop:warmstart:i} guarantees the validity of the returned certificate, which proves Assertion~\ref{item:prop:warmstart:ii}.
\end{proof}

\FloatBarrier
\subsection{Fixed-center refinement}
We use the fixed-center notation introduced in Section~\ref{sec:fixed-center-refinement}.

\paragraph{Sufficient update scales.}
By~\eqref{eq:euclidean-sufficient-bound}, sufficient choices of the update scales for the refinement rates satisfy
\[
L_2\max\left\{\frac{\eta}{\sigma_{\mathrm p}},\,\beta\right\}
\leq
\begin{cases}
\frac12, & \text{for operator extrapolation},\\
1, & \text{for Mirror-Prox}.
\end{cases}
\]

\begin{lemma}[Trajectory certificate]
\label{lem:trajectory-to-gap}
Let $\widetilde z_k=(x_k,u_k)\in\mathcal Z$ for
$k=0,\ldots,T-1$, and suppose that
\begin{equation}
\sum_{k=0}^{T-1}
\ip{F(\widetilde z_k)}{\widetilde z_k-w}
\leq
D_{\eta,\beta}(w,z_0^{\mathrm r})
\qquad
\text{for every }w\in\mathcal Z.
\label{eq:trajectory-certificate}
\end{equation}
Then the average
\[
\overline z_T
=
(\overline x_T,\overline u_T)
:=
\frac1T\sum_{k=0}^{T-1}\widetilde z_k
\]
satisfies
\[
\Gap(\overline x_T,\overline u_T)
\leq
\frac{\Omega^2(z_0^{\mathrm r})}{T}.
\]
\end{lemma}

\begin{proof}
Fix a comparison point $w=(x',u')\in\mathcal Z$.
Convexity of $\Lagr$ in its primal argument and concavity in its dual argument imply
\[
\Lagr(x_k,u')
-
\Lagr(x',u_k)
\leq
\ip{F(\widetilde z_k)}{\widetilde z_k-w}.
\]
Averaging this inequality and applying Jensen's inequality gives
\[
\Lagr(\overline x_T,u')
-
\Lagr(x',\overline u_T)
\leq
\frac1T
\sum_{k=0}^{T-1}
\ip{F(\widetilde z_k)}{\widetilde z_k-w}.
\]
Using \eqref{eq:trajectory-certificate} and maximizing over $w=(x',u')\in\mathcal Z$ proves the claim.
\end{proof}

\begin{proof}[Proof of Theorem~\ref{thm:fixed-center-rate}]

We begin with the proof of the \emph{operator-extrapolation} convergence result, that is, case~\ref{part:oe-rate}.

The proof follows the constant-parameter argument underlying~\citet[Proposition~2.2]{kotsalis2022operator}, which we state explicitly in our notation.
Write $z_k=z_k^{\mathrm{OE}}$, $D=D_{\eta,\beta}$, $L=L_{\eta,\beta}$, and $\norm{\cdot}=\norm{\cdot}_{\eta,\beta}$.
Fix $w\in\mathcal Z$ and define
\[
\Delta_k:=F(z_k)-F(z_{k-1}),
\qquad
a_k:=\norm{z_k-z_{k-1}},
\qquad k=0,\ldots,T.
\]
The initialization $z_{-1}=z_0=z_0^{\mathrm r}$ gives $\Delta_0=0$ and $a_0=0$.

The OE update~\eqref{eq:oe-refinement} uses the direction $F(z_k)+\Delta_k$.
Applying Lemma~\ref{lem:three-point} and using $F(z_{k+1})=F(z_k)+\Delta_{k+1}$ yields
\[
\begin{aligned}
\ip{F(z_{k+1})}{z_{k+1}-w}
\leq{}&
D(w,z_k)-D(w,z_{k+1})-D(z_{k+1},z_k)
\\
&+\ip{\Delta_{k+1}}{z_{k+1}-w}
-\ip{\Delta_k}{z_k-w}
\\
&-\ip{\Delta_k}{z_{k+1}-z_k}.
\end{aligned}
\]
Summing over $k=0,\ldots,T-1$ telescopes both the Bregman differences and the two inner products involving the comparison point $w$.
Since $\Delta_0=0$, we obtain
\[
\begin{aligned}
\sum_{k=0}^{T-1}\ip{F(z_{k+1})}{z_{k+1}-w}
\leq{}&
D(w,z_0)-D(w,z_T)
+\ip{\Delta_T}{z_T-w}
\\
&-\sum_{k=0}^{T-1}
\left[
D(z_{k+1},z_k)
+\ip{\Delta_k}{z_{k+1}-z_k}
\right].
\end{aligned}
\]

We next control the sum in the second line while retaining a term that will absorb the final operator difference.
Lipschitz continuity of $F$, strong convexity of $\Psi_{\eta,\beta}$, and Young's inequality give
\[
\begin{aligned}
D(z_{k+1},z_k)
+\ip{\Delta_k}{z_{k+1}-z_k}
&\geq \frac12 a_{k+1}^2-L a_k a_{k+1}
\\
&\geq \frac14 a_{k+1}^2-L^2a_k^2.
\end{aligned}
\]
Consequently, $a_0=0$ and $L\leq1/2$ imply
\[
\begin{aligned}
\sum_{k=0}^{T-1}
\left[
D(z_{k+1},z_k)
+\ip{\Delta_k}{z_{k+1}-z_k}
\right]
&\geq
\left(\frac14-L^2\right)\sum_{k=1}^{T-1}a_k^2
+\frac14a_T^2
\\
&\geq \frac14a_T^2.
\end{aligned}
\]
The retained term controls the final operator difference through another application of Young's inequality:
\[
\ip{\Delta_T}{z_T-w}-\frac14a_T^2
\leq
L a_T\norm{z_T-w}-\frac14a_T^2
\leq
L^2\norm{z_T-w}^2.
\]
Substituting these bounds into the telescoping inequality gives
\[
\begin{aligned}
\sum_{k=0}^{T-1}\ip{F(z_{k+1})}{z_{k+1}-w}
&\leq
D(w,z_0)-D(w,z_T)+L^2\norm{z_T-w}^2
\\
&\leq D(w,z_0),
\end{aligned}
\]
where the last inequality follows from $D(w,z_T)\geq\frac12\norm{w-z_T}^2$ and $L^2\leq1/4$.
Taking $\widetilde z_k=z_{k+1}^{\mathrm{OE}}$ in~\eqref{eq:trajectory-certificate}, Lemma~\ref{lem:trajectory-to-gap}
gives~\eqref{eq:oe-gap-rate}.

Next we address the \emph{Mirror-Prox} convergence rate, that is, case~\ref{part:mp-rate}.
Fix $w\in\mathcal Z$ and abbreviate
\[
z=z_k^{\mathrm{MP}},
\qquad
\widetilde z=\widetilde z_k^{\mathrm{MP}},
\qquad
z^+=z_{k+1}^{\mathrm{MP}},
\qquad
D=D_{\eta,\beta}.
\]
Apply Lemma~\ref{lem:three-point} to the correction step with comparison point $w$ and to the predictor step with comparison point $z^+$. This gives
\[
\begin{aligned}
\ip{F(\widetilde z)}{z^+-w}
&\leq
D(w,z)-D(w,z^+)-D(z^+,z),
\\
\ip{F(z)}{\widetilde z-z^+}
&\leq
D(z^+,z)-D(z^+,\widetilde z)-D(\widetilde z,z).
\end{aligned}
\]
Adding these inequalities and inserting the remaining operator difference yields
\[
\begin{aligned}
\ip{F(\widetilde z)}{\widetilde z-w}
\leq{}&
D(w,z)-D(w,z^+)
-D(z^+,\widetilde z)-D(\widetilde z,z)
\\
&+
\ip{
F(\widetilde z)-F(z)
}{
\widetilde z-z^+
}.
\end{aligned}
\]
Strong convexity of $\Psi_{\eta,\beta}$ gives
\[
D(z^+,\widetilde z)+D(\widetilde z,z)
\geq
\frac12\norm{z^+-\widetilde z}_{\eta,\beta}^2
+
\frac12\norm{\widetilde z-z}_{\eta,\beta}^2,
\]
while Lipschitz continuity of $F$ and Young's inequality give
\[
\begin{aligned}
\ip{
F(\widetilde z)-F(z)
}{
\widetilde z-z^+
}
&\leq
L_{\eta,\beta}
\norm{\widetilde z-z}_{\eta,\beta}
\norm{\widetilde z-z^+}_{\eta,\beta}
\\
&\leq
\frac{L_{\eta,\beta}}2
\left(
\norm{\widetilde z-z}_{\eta,\beta}^2
+
\norm{\widetilde z-z^+}_{\eta,\beta}^2
\right).
\end{aligned}
\]
Under $L_{\eta,\beta}\leq 1$, the sum of the last three terms in the one-step estimate is nonpositive.
Therefore,
\[
\ip{
F(\widetilde z_k^{\mathrm{MP}})
}{
\widetilde z_k^{\mathrm{MP}}-w
}
\leq
D_{\eta,\beta}(w,z_k^{\mathrm{MP}})
-
D_{\eta,\beta}(w,z_{k+1}^{\mathrm{MP}}).
\]
Summing over $k=0,\ldots,T-1$ gives
\[
\sum_{k=0}^{T-1}
\ip{
F(\widetilde z_k^{\mathrm{MP}})
}{
\widetilde z_k^{\mathrm{MP}}-w
}
\leq
D_{\eta,\beta}(w,z_0^{\mathrm r}).
\]
Applying Lemma~\ref{lem:trajectory-to-gap} with $\widetilde z_k=\widetilde z_k^{\mathrm{MP}}$ gives~\eqref{eq:gap-rate}.
\end{proof}

\section{Details and proofs for statewise policy constraints}
\label{app:policy-varpi}

\begin{proof}[Proof of Proposition~\ref{prop:policy-varpi-exact}]
Fix an admissible policy $\pi$, so that $\pi_s\in\Pi_s$ for every $s\in\Sset$.
By~\eqref{eq:fixed-policy-bellman} and~\eqref{eq:constrained-policy-bellman},
\[
    \mathcal T_\alpha^\pi V_{\alpha,\mathrm{ad}}^\star
    \leq \mathcal T_{\alpha,\mathrm{ad}}V_{\alpha,\mathrm{ad}}^\star
    = V_{\alpha,\mathrm{ad}}^\star.
\]
Iterating this inequality and using monotonicity and contraction of $\mathcal T_\alpha^\pi$ gives $V_\alpha^\pi\leq V_{\alpha,\mathrm{ad}}^\star$.
Choosing a maximizing action distribution in each state in~\eqref{eq:constrained-policy-bellman} at $V=V_{\alpha,\mathrm{ad}}^\star$ gives a policy, $\pi^{\mathrm{ad}}$, attaining equality.

The envelope $m^C(y)$ is concave in $y$. 
For fixed $\nu_s$, $R_s$ is jointly convex in the action masses $\varpi_s$ and the lifted action values $q_s$, since relative entropy is jointly convex and its second argument $(\nu_{sa}q_{sa})_{a\in\Aset}$ is linear in $q_s$.
Thus \eqref{eq:policy-varpi-program} is a convex program.
Set $V=v(y)=C+\alpha\log y$ and recall the definition of $Q_V$ in~\eqref{eq:def-Q-alpha-star}.
The envelope satisfies $C_s+\alpha\log m^C_{sa}(y)=Q_V(s,a)$.
At a feasible point, $q\le m^C(y)$ thus gives $Q(q)\le Q_V$. 
Equation~\eqref{eq:policy-varpi-entropy-identity} then gives $V\le\mathcal T_\alpha^\pi V$. 
Iteration yields $V\le V_\alpha^\pi\le V^\star_{\alpha,\mathrm{ad}}$. 
The point in Proposition~\ref{prop:policy-varpi-exact} has $R=0$ and $q=m^C(y)$.
Every feasible point has $y\le y^{\mathrm{ad}}$, so $c_s>0$ makes any strict coordinate inequality increase the objective $-c^\top y$. 
Thus every optimum has $y=y^{\mathrm{ad}}$. 
At that value,
\[
 V^\star_{\alpha,\mathrm{ad}}(s)
 \le \pi_s^\top Q(q)_s-\alpha\KL(\pi_s\Vert\nu_s)
 \le \pi_s^\top Q^\star_{\alpha,\mathrm{ad}}(s,\cdot)-\alpha\KL(\pi_s\Vert\nu_s)
 \le V^\star_{\alpha,\mathrm{ad}}(s).
\]
Hence, all inequalities are equalities. Strict concavity of the policy objective gives $\pi_s=\pi_s^{\mathrm{ad}}$, and this maximizer has full support. 
Indeed, if $\pi_s$ had a zero entry, mixing it with a positive feasible policy $\pi_s^\circ$ would give $\pi_s^h=(1-h)\pi_s+h\pi_s^\circ$.
The gain in the objective is $-\alpha h\log h\sum_{a\in\Aset:\,\pi_{sa}=0}\pi_{sa}^\circ+O(h)>0$ for sufficiently small $h>0$, contradicting optimality. 
Finally, equality in the middle gives $\sum_{a\in\Aset}\pi_{sa}^{\mathrm{ad}}(Q^\star_{\alpha,\mathrm{ad}}(s,a)-Q(q)_{sa})=0$.
Each difference is nonnegative and each weight is positive, so every difference is zero. 
This determines $q$, and $\varpi=y^{\mathrm{ad}}\pi^{\mathrm{ad}}$, uniquely.
\end{proof}

\paragraph{Compact primal domain.}
Fix the center $C$.
A bound on $\|C-V^\star_{\alpha,\mathrm{ad}}\|_\infty$ gives positive lower and finite upper bounds for the optimal state totals $y_s^{\mathrm{ad}}$ and lifted action values $q_{sa}^{\mathrm{ad}}$.
The state totals also bound the action masses from above.
We use a full-support admissible policy $\pi_s^\circ$ to bound each optimal action mass away from zero.
Together with the statewise policy constraints, these bounds define a compact primal domain that contains the optimizer of~\eqref{eq:policy-varpi-program} and on which the saddle operator is well defined.

Take a known full-support policy $\pi^\circ_s\in\Pi_s$ in each state.
Since $\pi_s^\circ\in\Pi_s\subseteq\Delta(\Aset)$, the constrained Bellman value at $C$ satisfies
$$
    L_s:=(\pi_s^\circ)^\top (Q_C)_s-\alpha\KL(\pi_s^\circ\Vert\nu_s)\le(\mathcal T_{\alpha,\mathrm{ad}}C)_s\le\alpha\log\sum_{a\in\Aset}\nu_{sa}\exp(Q_C(s,a)/\alpha)=:U_s.
$$
Applying the contraction argument of~\eqref{eq:residual-center-error-bound} to $\mathcal T_{\alpha,\mathrm{ad}}$ gives
$$
    \|C-V^\star_{\alpha,\mathrm{ad}}\|_\infty
    \le \frac{\|\mathcal T_{\alpha,\mathrm{ad}}C-C\|_\infty}{1-\gamma}\le \frac{\max_{s\in\Sset}\max\{|L_s-C_s|,\, |U_s-C_s|\}}{1-\gamma}=:\varepsilon_C^{\mathrm{ad}}.
$$
With this radius $\varepsilon_C^{\mathrm{ad}}$ and a log-scale margin $\xi>0$, the construction in~\eqref{eq:center-dependent-primal-boxes} places $y_s^{\mathrm{ad}}$ and $q_{sa}^{\mathrm{ad}}$ strictly inside their respective intervals
\[
 \begin{aligned}
 [\underline y,\overline y]
   &:=\bigl[\exp(-\varepsilon_C^{\mathrm{ad}}/\alpha-\xi),\,
            \exp(\varepsilon_C^{\mathrm{ad}}/\alpha+\xi)\bigr],\\
 [q_{sa}^{\min},q_{sa}^{\max}]
   &:=m^C_{sa}(\one)\bigl[\exp(-\gamma\varepsilon_C^{\mathrm{ad}}/\alpha-\xi),\,
    \exp(\gamma\varepsilon_C^{\mathrm{ad}}/\alpha+\xi)\bigr].
 \end{aligned}
\]
The center bound and $\xi>0$ give $\underline y<y_s^{\mathrm{ad}}<\overline y$ for every $s$.
Since $q^{\mathrm{ad}}=m^C(y^{\mathrm{ad}})$, monotonicity and $m^C(ty)=t^\gamma m^C(y)$ give $q_{sa}^{\min}<q_{sa}^{\mathrm{ad}}<q_{sa}^{\max}$ for every $(s,a)$.

To bound the masses, fix a state $s\in \mathcal{S}$. 
Since $Q^\star_{\alpha,\mathrm{ad}}(s,a) =C_s+\alpha\log q_{sa}^{\mathrm{ad}}$, the Bellman maximizer $\pi_s^{\mathrm{ad}}$ minimizes $f_s(\pi_s):=\KL(\pi_s\Vert\nu_s)-\pi_s^\top\log q_s^{\mathrm{ad}}$ over $\Pi_s$.
Keep $q_s^{\mathrm{ad}}$ fixed and differentiate with respect to the action probabilities $\pi_{sa}$. 
At the full-support minimizer,
\[
 \left.\frac{\partial f_s}{\partial\pi_{sa}}\right|_{\pi_s=\pi_s^{\mathrm{ad}}}
 =1+\log\frac{\pi_{sa}^{\mathrm{ad}}}{\nu_{sa}q_{sa}^{\mathrm{ad}}}
 =\log\frac{\varpi_{sa}^{\mathrm{ad}}}{\nu_{sa}q_{sa}^{\mathrm{ad}}}
   +1-\log y_s^{\mathrm{ad}}.
\]
In the first-order inequality 
$\langle\nabla_{\pi_s}f_s(\pi_s^{\mathrm{ad}}),\pi_s-\pi_s^{\mathrm{ad}}\rangle\ge0$,
the common term $1-\log y_s^{\mathrm{ad}}$ cancels because $\sum_{a\in\Aset}(\pi_{sa}-\pi_{sa}^{\mathrm{ad}})=0$. 
The log ratios average to $R_s(\varpi^{\mathrm{ad}},q^{\mathrm{ad}})/y_s^{\mathrm{ad}}=0$ under the optimal policy. 
Hence
\begin{equation}
 \sum_{a\in\Aset} \pi_{sa}\log\frac{\varpi_{sa}^{\mathrm{ad}}}{\nu_{sa}q_{sa}^{\mathrm{ad}}}
 \ge0\quad(\pi_s\in\Pi_s),\qquad
 \text{with equality at }\pi_s=\pi_s^{\mathrm{ad}}.
 \label{eq:policy-varpi-local-opt}
\end{equation}
Use the known policy $\pi_s^\circ$ in \eqref{eq:policy-varpi-local-opt}.
Writing $\varpi_{sa}^{\mathrm{ad}}=y_s^{\mathrm{ad}}\pi_{sa}^{\mathrm{ad}}$ and splitting $\log(\pi_{sa}^{\mathrm{ad}}/\nu_{sa})$ as $\log(\pi_{sa}^\circ/\nu_{sa})-\log(\pi_{sa}^\circ/\pi_{sa}^{\mathrm{ad}})$ gives
\[
 \begin{aligned}
 \KL(\pi_s^\circ\Vert\pi_s^{\mathrm{ad}})
 &\le \KL(\pi_s^\circ\Vert\nu_s)+\log y_s^{\mathrm{ad}}
                         -(\pi_s^\circ)^\top\log q_s^{\mathrm{ad}}\\
 &\le \KL(\pi_s^\circ\Vert\nu_s)+\log\overline y
                         -(\pi_s^\circ)^\top\log q_s^{\min}=:D_s^\circ .
 \end{aligned}
\]
The second line uses the upper bound on $y_s^{\mathrm{ad}}$ and the lower bounds on $q_s^{\mathrm{ad}}$, so $D_s^\circ$ is computable.
To obtain a lower bound for a single action $a$, group all other actions.
For a nonempty group, normalizing its probabilities gives the log-sum inequality through the identity
\[
 \begin{aligned}
 &\sum_{b\in\Aset\setminus\{a\}}\pi_{sb}^\circ
          \log\frac{\pi_{sb}^\circ}{\pi_{sb}^{\mathrm{ad}}}
   -(1-\pi_{sa}^\circ)\log\frac{1-\pi_{sa}^\circ}{1-\pi_{sa}^{\mathrm{ad}}}\\
 &\quad=(1-\pi_{sa}^\circ)\KL\!\left(
       \left(\frac{\pi_{sb}^\circ}{1-\pi_{sa}^\circ}\right)_{b\in\Aset\setminus\{a\}}
       \,\middle\Vert\,
       \left(\frac{\pi_{sb}^{\mathrm{ad}}}{1-\pi_{sa}^{\mathrm{ad}}}\right)_{b\in\Aset\setminus\{a\}}
       \right)\ge0.
 \end{aligned}
\]
Adding the term for action $a$ and writing $h_2(t)=-t\log t-(1-t)\log(1-t)$ gives
\[
 D_s^\circ\ge \pi_{sa}^\circ\log\frac{1}{\pi_{sa}^{\mathrm{ad}}}
              -h_2(\pi_{sa}^\circ)
              +(1-\pi_{sa}^\circ)\log\frac{1}{1-\pi_{sa}^{\mathrm{ad}}}.
\]
The last term is nonnegative. Dropping it and dividing by $\pi_{sa}^\circ>0$ yields
\[
 \pi_{sa}^{\mathrm{ad}}\ge\epsilon_{sa}^\circ:=
 \exp\!\left(-\frac{D_s^\circ+h_2(\pi_{sa}^\circ)}{\pi_{sa}^\circ}\right)>0 .
\]
Therefore, $\varpi_{sa}^{\mathrm{ad}} =y_s^{\mathrm{ad}}\pi_{sa}^{\mathrm{ad}}\ge\underline y\,\epsilon_{sa}^\circ$.
Choose $\varpi_{sa}^{\min}:=\tfrac12\underline y\,\epsilon_{sa}^\circ$ so the optimal mass is strictly above this lower bound.
Define the product of statewise polytopes
\[
 \mathcal K_{\mathrm{ad},C}=
 \{\varpi\ge\varpi^{\min}:\ y_s=\textstyle\sum_{a\in\Aset}\varpi_{sa}\in[\underline y,\overline y],
                         \ B_s\varpi_s\le b_s y_s\ (s\in\Sset)\}.
\]
It contains $\varpi^{\mathrm{ad}}$. Dividing $B_s\varpi_s\le b_s y_s$ by $y_s>0$ shows that the normalized policy belongs to $\Pi_s$.
All defining constraints are linear in $\varpi$, so averaged masses also belong to this set and give an admissible policy.
Changing the center from $C$ to $C+\Delta$ and multiplying $\varpi_{sa},q_{sa},y_s$ by $\exp(-\Delta_s/\alpha)$ preserves the represented values and policy. 
Each constraint residual in~\eqref{eq:policy-varpi-program} scales by the same state factor. 
We take the next warm-start prox step over the primal domain for \(C+\Delta\), so its output satisfies the new bounds even when the rescaled variables fall outside them. 
If the warm start ends before that step, we project the rescaled variables onto the new domain before starting refinement.

\paragraph{Saddle point and multiplier bounds.}
Write $x=(\varpi,q)$ and $u=(\mu,\lambda)$.
Let $\mu_s\ge 0$ and $\lambda_{sa}\ge 0$ be the multipliers for $R_s(\varpi,q)\le 0$ and $q_{sa}\le m^C_{sa}(y)$, respectively.
We construct saddle multipliers and a dual box that allows upward perturbations of both multiplier blocks.
This margin lets the restricted saddle gap control the positive parts of both constraint residuals.
The box also allows downward perturbations of the envelope multipliers,
which yields control of $\lvert q_{sa}-m^C_{sa}(y)\rvert$ for the action-value bound in~\eqref{eq:policy-varpi-recovery}.
The Lagrangian is
\[
 \mathcal L_{\mathrm{ad},C}(x,u)
 =-c^\top y+\mu^\top R(\varpi,q)+\lambda^\top(q-m^C(y)).
\]
Choose a minimizing distribution $p_{sa}$ at $V=C+\alpha\log y$.
Holding it fixed, differentiate $\exp((r_{sa}+\gamma p_{sa}^\top(C+\alpha\log y)-C_s)/\alpha)$ with respect to $y_j$.
At the current $y$, this gives $J_{(s,a),j}=\gamma m^C_{sa}(y)p_{sa,j}/y_j$.
It is a supergradient of the concave envelope, meaning $m^C_{sa}(y')\le m^C_{sa}(y)+\sum_{j\in\Sset}J_{(s,a),j}(y'_j-y_j)$.
The saddle operator uses subgradients of $\mathcal L_{\mathrm{ad},C}$ in $(\varpi,q)$ and negative gradients in $(\mu,\lambda)$, giving
\[
 \begin{aligned}
 F^\varpi_{sa}&=-c_s-(J^\top\lambda)_s+
             \mu_s\bigl(1+\log[\varpi_{sa}/(\nu_{sa}q_{sa})]\bigr),
 & F^q_{sa}&=\lambda_{sa}-\mu_s\varpi_{sa}/q_{sa},\\
 F^\mu&=-R(\varpi,q), & F^\lambda&=m^C(y)-q .
 \end{aligned}
\]
At the optimum choose minimizing distributions $p_{sa}^{\mathrm{ad}}$ and form the matrix $P^{\mathrm{ad}}$ with entries $P^{\mathrm{ad}}_{sj}=\sum_{a\in\Aset}\pi_{sa}^{\mathrm{ad}}p_{sa,j}^{\mathrm{ad}}$, whose rows sum to one. 
Define
\[
 d^{\mathrm{ad}}=(I-\gamma(P^{\mathrm{ad}})^\top)^{-1}(c\odot y^{\mathrm{ad}}),
 \qquad \mu_s^{\mathrm{ad}}=d_s^{\mathrm{ad}}/y_s^{\mathrm{ad}},\qquad
 \lambda_{sa}^{\mathrm{ad}}=d_s^{\mathrm{ad}}\pi_{sa}^{\mathrm{ad}}/q_{sa}^{\mathrm{ad}},
\]
where $\odot$ is componentwise multiplication. 
The defining linear system is 
\begin{equation}
\label{eq:flow-eq}
     d_s^{\mathrm{ad}}=c_s y_s^{\mathrm{ad}}
       +\gamma\sum_{j\in\Sset}P^{\mathrm{ad}}_{js}d_j^{\mathrm{ad}}.
\end{equation}
It expresses the mass at state $s$ as its source mass plus discounted mass arriving under $P^{\mathrm{ad}}$. 
Using the same distributions in $J$ gives $(J^\top\lambda^{\mathrm{ad}})_s =\gamma\sum_{j\in\Sset}P^{\mathrm{ad}}_{js}d_j^{\mathrm{ad}}/y_s^{\mathrm{ad}}$.
Dividing~\eqref{eq:flow-eq} by $y_s^{\mathrm{ad}}$ therefore yields $\mu^{\mathrm{ad}}=c+J^\top\lambda^{\mathrm{ad}}$.
At this point $F^q,F^\mu,F^\lambda$ vanish, and $F^\varpi_{sa}=\mu_s^{\mathrm{ad}}\log[\varpi_{sa}^{\mathrm{ad}}/(\nu_{sa}q_{sa}^{\mathrm{ad}})]$.

For any candidate $\varpi$, set $y_s=\sum_{a\in\Aset}\varpi_{sa}$ and $\pi_s=\varpi_s/y_s$. 
Equation~\eqref{eq:policy-varpi-local-opt} and $R_s(\varpi^{\mathrm{ad}},q^{\mathrm{ad}})=0$ give
\[
 \langle F^\varpi,\varpi-\varpi^{\mathrm{ad}}\rangle
 =\sum_{s\in\Sset} y_s\mu_s^{\mathrm{ad}}
       \sum_{a\in\Aset}\pi_{sa}\log\frac{\varpi_{sa}^{\mathrm{ad}}}
                                  {\nu_{sa}q_{sa}^{\mathrm{ad}}}\ge0.
\]
Write $x^{\mathrm{ad}}=(\varpi^{\mathrm{ad}},q^{\mathrm{ad}})$ and $u^{\mathrm{ad}}=(\mu^{\mathrm{ad}},\lambda^{\mathrm{ad}})$.
By convexity in the primal variables, this first-order inequality implies
\[
 \mathcal L_{\mathrm{ad},C}(x,u^{\mathrm{ad}})
 \ge\mathcal L_{\mathrm{ad},C}(x^{\mathrm{ad}},u^{\mathrm{ad}})
 =-c^\top y^{\mathrm{ad}}.
\]
Since both residuals vanish at $x^{\mathrm{ad}}$, the primal minimization inequality gives
\[
  \mathcal L_{\mathrm{ad},C}(x^{\mathrm{ad}},u)
  = \mathcal L_{\mathrm{ad},C}(x^{\mathrm{ad}},u^{\mathrm{ad}})
  \le \mathcal L_{\mathrm{ad},C}(x,u^{\mathrm{ad}})
\]
for every $x$ in the primal domain and every $u\ge 0$.
Any minimizing transition distribution provides a valid envelope supergradient.
When a state-action pair has several minimizers, we can use the same distribution for that pair in $J$ and $P^{\mathrm{ad}}$.

The series 
$d^{\mathrm{ad}}=\sum_{k=0}^\infty\gamma^k((P^{\mathrm{ad}})^\top)^k(c\odot y^{\mathrm{ad}})$
has nonnegative terms, so its $k=0$ term gives $d_s^{\mathrm{ad}}\ge c_s y_s^{\mathrm{ad}}$.
Summing~\eqref{eq:flow-eq} over $s\in\Sset$ and using $\sum_{s\in\Sset}P^{\mathrm{ad}}_{js}=1$ gives 
$\one^\top d^{\mathrm{ad}}=c^\top y^{\mathrm{ad}}/(1-\gamma)\le d_{\max}:=\|c\|_1\overline y/(1-\gamma)$. 
For any margin $\rho>0$, take
\[
 \mu^{\max}=d_{\max}/\underline y+\rho,\qquad
 \lambda_{sa}^{\max}=d_{\max}/q_{sa}^{\min}+\rho,\qquad
 \rho_\lambda=\min\!\left\{\rho,\min_{(s,a)\in\Sset\times\Aset}
            \frac{c_s \underline y\epsilon_{sa}^\circ}{q_{sa}^{\max}}\right\}.
\]
The dual box 
$$\mathcal U_{\mathrm{ad},C}=[0,\mu^{\max}]^S\times[0,\lambda^{\max}]$$
has margin at least $\rho$ above the saddle multipliers. 
The lower bounds on $d_s^{\mathrm{ad}}$ and $\pi_{sa}^{\mathrm{ad}}$ also give $\lambda_{sa}^{\mathrm{ad}}\ge c_s\underline y\epsilon_{sa}^\circ/q_{sa}^{\max}\ge\rho_\lambda>0$.
Thus each $\lambda_{sa}^{\mathrm{ad}}$ can be increased or decreased by $\rho_\lambda$ while remaining in the box.

\paragraph{From the gap to policy loss and action values.}
Let $\mathcal X_{\mathrm{ad},C}=\mathcal K_{\mathrm{ad},C}\times[q^{\min},q^{\max}]$ and $z=(x,u)\in  \mathcal Z_{\mathrm{ad},C}:=\mathcal X_{\mathrm{ad},C}\times\mathcal U_{\mathrm{ad},C}$.
Its restricted saddle gap is
\[
 \epsilon_{\mathrm{gap}}:=\Gap_{\mathrm{ad},C}(z)
 =\max_{u'\in\mathcal U_{\mathrm{ad},C}}\mathcal L_{\mathrm{ad},C}(x,u')
  -\min_{x'\in\mathcal X_{\mathrm{ad},C}}\mathcal L_{\mathrm{ad},C}(x',u).
\]
Since $x^{\mathrm{ad}}$ belongs to the primal domain, the minimum over that domain is at most the Lagrangian evaluated at this point,
\[
 \min_{x'\in\mathcal X_{\mathrm{ad},C}}
     \mathcal L_{\mathrm{ad},C}(x',u)
 \le \mathcal L_{\mathrm{ad},C}(x^{\mathrm{ad}},u)
 =-c^\top y^{\mathrm{ad}}.
\]
The equality holds because both residuals vanish at $x^{\mathrm{ad}}$.
Since this minimum is subtracted in the gap, its upper bound gives a lower bound on the gap. 
The maximum is at least the value at any admissible
$u'=(\mu',\lambda')$, so
\[
 \epsilon_{\mathrm{gap}}\ge
 \mathcal L_{\mathrm{ad},C}(x,u')+c^\top y^{\mathrm{ad}}
 \qquad(u'\in\mathcal U_{\mathrm{ad},C}).
\]
First choose $u'=0$, which belongs to the dual box $U_{\mathrm{ad},C}$. 
All residual terms then disappear, giving $c^\top(y^{\mathrm{ad}}-y)\le\epsilon_{\mathrm{gap}}$.
To bound the residuals, use the saddle property $\mathcal L_{\mathrm{ad},C}(x,u^{\mathrm{ad}})
\ge-c^\top y^{\mathrm{ad}}$, proved above. 
Subtracting the Lagrangian at these saddle multipliers and using its linear dependence on the multipliers gives
\[
 \begin{aligned}
 \epsilon_{\mathrm{gap}}
 \ge\mathcal L_{\mathrm{ad},C}(x,u')
      -\mathcal L_{\mathrm{ad},C}(x,u^{\mathrm{ad}})
 =(\mu'-\mu^{\mathrm{ad}})^\top R
     +(\lambda'-\lambda^{\mathrm{ad}})^\top(q-m^C(y)).
 \end{aligned}
\]
Now choose each multiplier to equal its saddle value plus $\rho$ if its residual is positive, and its saddle value otherwise. 
The upper margin of the dual box makes this choice admissible. 
The multiplier differences are therefore $\rho$ on positive residuals and zero elsewhere, giving
\[
 \rho\bigl(\|[R]_+\|_1+\|[q-m^C(y)]_+\|_1\bigr)\le\epsilon_{\mathrm{gap}}.
\]
Here $[\,\cdot\,]_+$ denotes the componentwise positive part.
To control both signs of $q-m^C(y)$, choose $\mu'=\mu^{\mathrm{ad}}$ and $\lambda'_{sa}=\lambda_{sa}^{\mathrm{ad}}+\rho_\lambda\operatorname{sign}(q_{sa}-m^C_{sa}(y))$.
The two-sided margin permits an increase for a positive residual and a decrease for a negative one. 
Each multiplier difference thus has the same sign as its residual, so each term in the last inner product equals $\rho_\lambda|q_{sa}-m^C_{sa}(y)|$. 
Hence $\rho_\lambda\|q-m^C(y)\|_1\le\epsilon_{\mathrm{gap}}$.

Put $\underline q=\min_{(s,a)\in\Sset\times\Aset}q_{sa}^{\min}$ and $K_{\mathrm{res}}=\alpha/(\rho\min\{\underline y,\underline q\})$.
Both $q$ and $m^C(y)$ are at least $\underline q$ componentwise since $m^C_{sa}(y)\ge \underline y^\gamma m^C_{sa}(\one)\ge q_{sa}^{\min}$.
Use $\log t\le t-1$ for $t>0$ with $t=q_{sa}/m^C_{sa}(y)$ and with its reciprocal. 
With $V=v(y)=C+\alpha\log y$, we have $Q_V(s,a)=C_s+\alpha\log m^C_{sa}(y)$.
Since both denominators are at least $\underline q$,
\[
 [Q(q)_{sa}-Q_V(s,a)]_+
 \le\frac{\alpha}{\underline q}[q_{sa}-m^C_{sa}(y)]_+,
 \qquad
 |Q(q)_{sa}-Q_V(s,a)|
 \le\frac{\alpha}{\underline q}|q_{sa}-m^C_{sa}(y)|.
\]
Together with \eqref{eq:policy-varpi-entropy-identity} and the positive-residual bound, the first inequality gives
\[
 \begin{aligned}
 V_s-(\mathcal T_\alpha^\pi V)_s
 &=\alpha R_s/y_s+\pi_s^\top(Q(q)_s-(Q_V)_s)\\
 &\le\frac{\alpha}{\underline y}[R_s]_+
     +\frac{\alpha}{\underline q}\sum_{a\in\Aset}\pi_{sa}[q_{sa}-m^C_{sa}(y)]_+
 \le K_{\mathrm{res}}\epsilon_{\mathrm{gap}}.
 \end{aligned}
\]
The last step uses $0\le\pi_{sa}\le1$.
The identity $\mathcal T_\alpha^\pi(V+b\one)=\mathcal T_\alpha^\pi V+\gamma b\one$ shows that repeated substitution accumulates an error of at most $K_{\mathrm{res}}\epsilon_{\mathrm{gap}}\sum_{k=0}^{n-1}\gamma^k$ after $n$ steps. 
Letting $n\to\infty$ gives
\[
 V\le V_\alpha^\pi+e_V\one\le V^\star_{\alpha,\mathrm{ad}}+e_V\one,
 \qquad e_V=\frac{K_{\mathrm{res}}\epsilon_{\mathrm{gap}}}{1-\gamma}.
\]
To bound the excess of $y_s$, the derivative of $\exp((V_s-C_s)/\alpha)$ is at most $\overline y/\alpha$ between $V_s$ and $V^\star_{\alpha,\mathrm{ad}}(s)$. 
Thus $[y_s-y_s^{\mathrm{ad}}]_+\le e_y:=\overline y e_V/\alpha$.

To bound how far $y_s$ can lie below $y_s^{\mathrm{ad}}$, isolate its contribution to $c^\top(y^{\mathrm{ad}}-y)\le\epsilon_{\mathrm{gap}}$.
For every other state $j$, the preceding bound gives $y_j-y_j^{\mathrm{ad}}\le e_y$. 
Hence
\[
 \begin{aligned}
 c_s(y_s^{\mathrm{ad}}-y_s)
 =c^\top(y^{\mathrm{ad}}-y)
     +\sum_{j\in\Sset\setminus\{s\}}c_j(y_j-y_j^{\mathrm{ad}})\le\epsilon_{\mathrm{gap}}+\|c\|_1e_y.
 \end{aligned}
\]
These two bounds imply $|y_s-y_s^{\mathrm{ad}}|\le(\epsilon_{\mathrm{gap}}+\|c\|_1e_y)/c_s$.
Applying $\log t\le t-1$ to the two ratios of $y_s$ and $y_s^{\mathrm{ad}}$ gives
$|V_s-V^\star_{\alpha,\mathrm{ad}}(s)|
=\alpha|\log y_s-\log y_s^{\mathrm{ad}}|
\le\alpha|y_s-y_s^{\mathrm{ad}}|/\underline y$. 
Consequently,
\[
 \|V-V^\star_{\alpha,\mathrm{ad}}\|_\infty\le K_V\epsilon_{\mathrm{gap}},\qquad
 K_V=\frac{\alpha+\|c\|_1 \overline yK_{\mathrm{res}}/(1-\gamma)}
            {\underline y\min_{s\in\Sset} c_s}.
\]
For policy loss, use
$0\le V^\star_{\alpha,\mathrm{ad}}-V_\alpha^\pi \le|V^\star_{\alpha,\mathrm{ad}}-V|+e_V\one$, componentwise.
For action values, the absolute-residual bound above gives $\|Q(q)-Q_V\|_\infty\le\alpha\epsilon_{\mathrm{gap}}/(\underline q\rho_\lambda)$.
Since every transition distribution sums to one,
$\|Q_V-Q^\star_{\alpha,\mathrm{ad}}\|_\infty\le\gamma\|V-V^\star_{\alpha,\mathrm{ad}}\|_\infty$.
The triangle inequality then proves \eqref{eq:policy-varpi-recovery} with
\[
 K_\pi=K_V+\frac{K_{\mathrm{res}}}{1-\gamma},\qquad
 K_Q=\gamma K_V+\frac{\alpha}{\underline q\rho_\lambda}.
\]

\begin{proof}[Proof of Corollary~\ref{cor:policy-varpi-mp}]
Use a quadratic prox for $\varpi,\mu,\lambda$ and the entropy prox for $q$. 
For a direction $g^\varpi$, the next $\varpi$-iterate is the Euclidean projection of $\varpi-t_{\mathrm{MP}}\eta_\varpi g^\varpi$ onto $\mathcal K_{\mathrm{ad},C}$, computed one state at a time.
Here $\eta_\varpi>0$ is the mass step scale and $t_{\mathrm{MP}}>0$ the common step size.
The bounds and policy constraints in $\mathcal K_{\mathrm{ad},C}$ are linear in the masses, with the latter written as $(B_s-b_s\one^\top)\varpi_s\le0$.
Each statewise projection is therefore a strictly convex quadratic program with one variable per action, which can be solved independently by a standard QP solver. 
Its computational cost depends on the number of actions and policy constraints at that state.
The $q$ update is multiplicative and the dual updates are additive, each clipped to its box. Freeze the center and domains. 
Write $D_{\mathrm{ad}}$ for the product Bregman divergence, with a norm scaled so $D_{\mathrm{ad}}(w,z)\ge\|w-z\|^2/2$.
Let $\Omega_{\mathrm{ad}}^2=\max_{w\in\mathcal Z_{\mathrm{ad},C}}D_{\mathrm{ad}}(w,z_{\mathrm{ad},0})$.
By the assumption,
$\|F_{\mathrm{ad},C}(z)-F_{\mathrm{ad},C}(w)\|_*\le L_{\mathrm{ad}}\|z-w\|$.
Since $t_{\mathrm{MP}}L_{\mathrm{ad}}\le1$, the Mirror-Prox argument of Theorem~\ref{thm:fixed-center-rate} applies to the scaled operator $t_{\mathrm{MP}}F_{\mathrm{ad},C}$ with these exact prox steps.
When its one-step inequalities are summed, the intermediate Bregman terms cancel. 
The initial term is at most $\Omega_{\mathrm{ad}}^2$, and the final term is nonnegative.
Convexity in the primal variables and linearity in the dual variables then bound the gap at the average of the $T$ predictors,
\[
 \Gap_{\mathrm{ad},C}(\bar z_{\mathrm{ad},T})
 \le\frac{\Omega_{\mathrm{ad}}^2}{Tt_{\mathrm{MP}}}.
\]
The average belongs to the compact domain because the domain is convex.
Applying \eqref{eq:policy-varpi-recovery} to this average gives the stated policy and action-value rates.
\end{proof}

\section{Proofs and explicit constants for the sampled oracle}
\label{stoch:app-oracle}

This appendix proves the conditional oracle bounds in Theorem~\ref{stoch:theorem-oracle}.
We first establish the probabilistic tools and sensitivity identities shared by the three regimes, 
then derive the global smoothed bounds and the sharper local bounds under the population margins. 
A two-state example shows that the empirical oracle attains the $n^{-1/2}$ bias rate at a switch and the $n^{-1}$ bias and variance rates under the temperature margins.

We use the notation of Section~\ref{sec:stochastic-extension}. 
In particular, $N=SA$, $B_v>0$ bounds the span of $v(y)$ on $\mathcal Y$, $\|\cdot\|_*=\|\cdot\|_{\eta,\beta,*}$, and $a_p=\eta/\sigma_{\mathrm p}$. 
When studying sensitivity to $\vartheta$ or the transition matrix $P$, we hold the optimization variables $z$ fixed.
We describe changes in a transition distribution by perturbations of the form $\vartheta+\varepsilon h$. 
Since the probabilities must continue to sum to one, the direction $h$ must satisfy $\sum_{j\in\mathcal S}h_j=0.$
Likewise, a perturbation $P+\varepsilon U$ of a transition matrix must preserve the sum of each row.
When some transition probabilities are zero, nonnegativity may permit a perturbation only in one direction. 
To define derivatives at these boundary points, we use local smooth extensions of the quantities being differentiated, the existence of which is established under the respective regularity margins. 
All derivatives below are evaluated in the zero-sum directions specified above.

\subsection{Conditional moments and aggregation across transition rows}
\label{stoch:app-moments}

Fix $\kappa\geq0$, the information $\mathcal H$ preceding one oracle call,
and an $\mathcal H$-measurable evaluation point $z\in\mathcal Z$.
Throughout this subsection, expectations and probabilities are conditional on $\mathcal H$; we suppress this conditioning in the notation.
Abbreviate $F(P;z):=F^\kappa(P;z)$ and write
\[
\Delta:=\widehat P_n-P_0,
\qquad
e:=F(\widehat P_n;z)-F(P_0;z)
\]
for the empirical transition-matrix error and the resulting oracle error.
For the fixed $\kappa$, we also write $b_n=b_{n,\kappa}$ and $\sigma_n^2=\sigma_{n,\kappa}^2$ for the conditional bias and variance bounds in~\eqref{eq:conditional-oracle-bounds}.
The empirical transition frequencies satisfy
\begin{equation}
\mathbb E[\Delta]=0,
\qquad
\mathbb E[\norm{\Delta}_F^2]
=\frac1n\sum_{i=1}^N(1-\norm{p_i^0}_2^2)
\leq\frac Nn,
\qquad
\mathbb E[\norm{\widehat p_i-p_i^0}_1^2]\leq\frac Sn.
\label{stoch:eq-empirical-moments}
\end{equation}
The last inequality follows from $\norm{x}_1^2\leq S\norm{x}_2^2$.

The following lemma provides the probabilistic step for parts~\ref{item:i:thm:3regimes} and~\ref{item:iii:thm:3regimes}
of Theorem~\ref{stoch:theorem-oracle}.
It converts local first- and second-derivative bounds into conditional variance and bias bounds, respectively, while controlling samples outside the neighborhood by a uniform bound on the oracle error.

We differentiate $F$ with respect to its transition-matrix argument $P$, holding $z$ fixed.
For a matrix direction $U$ whose rows sum to zero, the notation
\[
D_PF(P;z)[U]
:=\left.\frac{d}{dt}F(P+tU;z)\right|_{t=0}
\]
denotes the first-order change in the operator in direction $U$.
This derivative is a linear map from perturbation matrices to operator vectors. 
Its second derivative, written $D_P^2F(P;z)[U,W]$, is a bilinear map applied to two such directions $U$ and $W$.
At boundary points, these derivatives are understood through the local smooth extension.

\begin{lemma}[Conditional sampled oracle moments]
\label{stoch:lem-local-moments}
Suppose
\(
\norm{F(P;z)-F(P_0;z)}_*\leq E_{\max}
\)
for every transition matrix $P\in(\Delta(\Sset))^N$ and $z\in\mathcal Z$.
For some $r_*>0$, define the neighborhood
\[
\mathcal N_{r_*}
:=\{P\in(\Delta(\Sset))^N:\norm{P-P_0}_F\leq r_*\}.
\]
Suppose $F$ admits a twice continuously differentiable extension in its
matrix argument on a neighborhood of $\mathcal N_{r_*}$, with bounds
\[
\norm{D_PF(P;z)[U]}_*\leq K_1\norm{U}_F,
\qquad
\norm{D_P^2F(P;z)[U,W]}_*
\leq K_2\norm{U}_F\norm{W}_F
\]
uniformly over $P\in\mathcal N_{r_*}$, $z\in\mathcal Z$, and directions
$U,W$ whose rows sum to zero.
Then, with
\[
r_n:=\min\{1,2NS\exp(-2nr_*^2/(NS))\},
\]
the conditional oracle bounds in~\eqref{eq:conditional-oracle-bounds}
admit the estimates
\begin{equation}
b_n\leq\frac{K_2N}{2n}+E_{\max}r_n
                +K_1\sqrt{\frac{Nr_n}{n}},\qquad
\sigma_n^2\leq\frac{K_1^2N}{n}+E_{\max}^2r_n.
\label{stoch:eq-local-moments}
\end{equation}
In particular, the simpler bounds
$b_n\leq B_{\mathrm{loc}}/n$ and
$\sigma_n^2\leq\Sigma_{\mathrm{loc}}^2/n$ are admissible with
\begin{equation}
B_{\mathrm{loc}}
:=N\left(\frac{K_2}{2}+\frac{E_{\max}}{r_*^2}+\frac{K_1}{r_*}\right),
\qquad
\Sigma_{\mathrm{loc}}^2
:=N\left(K_1^2+\frac{E_{\max}^2}{r_*^2}\right).
\label{stoch:eq-algebraic-moments}
\end{equation}
\end{lemma}

\begin{proof}
Let
\[
\mathcal A_n
:=\{\widehat P_n\in\mathcal N_{r_*}\}
=\{\norm{\Delta}_F\leq r_*\}
\]
be the event consisting of sample realizations for which the empirical transition matrix lies in the neighborhood where the derivative bounds hold.
On the complementary event $\mathcal A_n^c$, at least one of the $NS$ estimated transition probabilities differs from its population value by more than $r_*/\sqrt{NS}$.
Hoeffding's inequality and a union bound therefore give $\mathbb P(\mathcal A_n^c)\leq r_n$.
By Cauchy--Schwarz and~\eqref{stoch:eq-empirical-moments},
\[
\mathbb E[\norm{\Delta}_F\mathbf1_{\mathcal A_n^c}]
\leq\sqrt{\mathbb E[\norm{\Delta}_F^2]\,
                 \mathbb P(\mathcal A_n^c)}
\leq\sqrt{Nr_n/n}.
\]
On $\mathcal A_n$, the segment from $P_0$ to $\widehat P_n$ remains in $\mathcal N_{r_*}$.
Taylor's formula with the remainder $R:=e-D_PF(P_0;z)[\Delta]$ gives
\[
\norm{R}_*\leq\frac{K_2}{2}\norm{\Delta}_F^2
\qquad\text{on }\mathcal A_n.
\]
The derivative at $(P_0,z)$ is fixed under the conditioning, so \eqref{stoch:eq-empirical-moments} and linearity imply $\mathbb E[D_PF(P_0;z)[\Delta]]=0$.
This cancellation holds before restricting to $\mathcal A_n$.
Consequently,
\[
\mathbb E[e]
=\mathbb E[R\mathbf1_{\mathcal A_n}]
+\mathbb E\!\left[
  \bigl(e-D_PF(P_0;z)[\Delta]\bigr)\mathbf1_{\mathcal A_n^c}
\right].
\]
The Taylor remainder on $\mathcal A_n$, the bound $E_{\max}$ on its complement, and the first-derivative bound give
\[
\norm{\mathbb E[e]}_*
\leq\frac{K_2}{2}\mathbb E[\norm{\Delta}_F^2]
+E_{\max}\mathbb P(\mathcal A_n^c)
+K_1\mathbb E[\norm{\Delta}_F\mathbf1_{\mathcal A_n^c}].
\]
Substitution of the preceding estimates proves the bias bound.

For the conditional variance, integration of the first derivative along the same segment gives $\norm{e}_*\leq K_1\norm{\Delta}_F$ on $\mathcal A_n$.
Thus
\[
\mathbb E[\norm{e}_*^2]
\leq K_1^2\mathbb E[\norm{\Delta}_F^2]
     +E_{\max}^2\mathbb P(\mathcal A_n^c).
\]
Since the dual norm is weighted Euclidean, subtracting the conditional mean gives
$\mathbb E[\norm{e-\mathbb E[e]}_*^2]
=\mathbb E[\norm{e}_*^2]-\norm{\mathbb E[e]}_*^2
\leq\mathbb E[\norm{e}_*^2]$.
Together with~\eqref{stoch:eq-empirical-moments}, this proves the variance bound.

For~\eqref{stoch:eq-algebraic-moments}, we use Markov's inequality and~\eqref{stoch:eq-empirical-moments} to obtain
\[
\mathbb P(\mathcal A_n^c)\leq\frac{N}{nr_*^2},
\qquad
\mathbb E[\norm{\Delta}_F\mathbf1_{\mathcal A_n^c}]
\leq\frac{\mathbb E[\norm{\Delta}_F^2]}{r_*}
\leq\frac{N}{nr_*}.
\]
Substituting these estimates in the same bias and variance bounds gives the stated constants.
\end{proof}

\paragraph{A domain-derived bound on the oracle error.}
For the sampled KL operator, the bounds on the certified domain provide an admissible $E_{\max}$ even when the empirical unsmoothed optimizer is not unique.
Recall the envelope $m_i^\kappa$ from~\eqref{stoch:eq-oracle} and its selected gradient vector $g_i^\kappa$ from~\eqref{stoch:eq-selected-gradient}.
For each state-action pair $i$, define their sampling errors by
\[
d_i^g:=g_i^\kappa(\widehat p_i;y)-g_i^\kappa(p_i^0;y),
\qquad
d_i^m:=m_i^\kappa(\widehat p_i;y)-m_i^\kappa(p_i^0;y).
\]
Write $e_y,e_q,e_\mu,e_\lambda$ for the four variable blocks of the
oracle error $e$ defined above.
The transition-matrix argument affects the operator only through the envelopes and their selected gradients, so
\[
e_y=-\sum_{i=1}^N\lambda_i d_i^g,
\qquad
e_\lambda=(d_i^m)_{i=1}^N,
\qquad
e_q=0,
\qquad
e_\mu=0.
\]
For every $\vartheta\in\Delta(\Sset)$, the envelope bound~\eqref{stoch:eq-M} and the selected-gradient formula~\eqref{stoch:eq-selected-gradient} give $0<m_i^\kappa\leq M$ and $\norm{g_i^\kappa}_2\leq\gamma M/\underline y$.
Together with $0\leq\lambda_i\leq B_\lambda$, these bounds imply
\[
\norm{e_y}_2\leq\frac{2NB_\lambda\gamma M}{\underline y},
\qquad
\norm{e_\lambda}_2\leq\sqrt N\,M.
\]
Consequently, an admissible choice is
\begin{equation}
\norm{e}_*^2
=a_p\norm{e_y}_2^2+\beta\norm{e_\lambda}_2^2
\leq E_{\max}^2,
\qquad
E_{\max}
:=M\sqrt{\frac{4a_p\gamma^2N^2B_\lambda^2}{\underline y^2}+\beta N}.
\label{stoch:eq-global-error}
\end{equation}
The same calculation applies with any transition matrix $P$ in place of $\widehat P_n$, establishing the uniform error bound required by Lemma~\ref{stoch:lem-local-moments}.

\paragraph{Aggregation across state-action pairs.}
Under Assumption~\ref{stoch:ass-sampling}, the sampling batches for each state-action pair $i$ are independent conditional on $\mathcal H$.
Since the evaluation point is fixed under this conditioning, the pairs $(d_i^g,d_i^m)$ are also conditionally independent across $i$.
Suppose bounds for their conditional biases and variances are available:
\begin{equation}
\norm{\mathbb E[d_i^g]}_2\leq b_i^g,\;\;|\mathbb E[d_i^m]|\leq b_i^m,\;\;
\mathbb E[\norm{d_i^g-\mathbb E[d_i^g]}_2^2]\leq v_i^g,\;\; \mathbb E[|d_i^m-\mathbb E[d_i^m]|^2]\leq v_i^m.
\end{equation}
The block representation above then yields
\begin{equation}
\begin{aligned}
\norm{\mathbb E[e]}_*^2
&\leq a_p\left(\sum_{i=1}^N|\lambda_i|b_i^g\right)^2
      +\beta\sum_{i=1}^N(b_i^m)^2,\\
\mathbb E[\norm{e-\mathbb E[e]}_*^2]
&\leq a_p\sum_{i=1}^N\lambda_i^2v_i^g
      +\beta\sum_{i=1}^Nv_i^m.
\end{aligned}
\label{stoch:eq-row-aggregation}
\end{equation}
The bias bound follows from the triangle inequality.
For the variance bound, expand the squared norm of $\sum_{i=1}^N\lambda_i(d_i^g-\mathbb E[d_i^g])$.
The cross terms between different state-action pairs vanish by conditional independence and subtraction of the conditional means.
Within a given pair, $d_i^g$ and $d_i^m$ may be dependent: they contribute to different blocks of the weighted Euclidean norm, so their covariance does not enter the bound.

In Section~\ref{stoch:app-smoothed-sensitivity}, \eqref{stoch:eq-empirical-moments} and~\eqref{stoch:eq-row-aggregation} will convert sensitivity bounds for individual state-action pairs into the conditional oracle  bounds in part~\ref{item:ii:thm:3regimes} of Theorem~\ref{stoch:theorem-oracle}.

\subsection{First-order sensitivity to the distribution argument}
\label{stoch:app-tilt}

Fix a state-action pair $i$, a penalty strength $\kappa\geq0$, and $y\in\mathcal Y$.
We hold $v=v(y)$ fixed and study how the minimizing transition and the optimal value in~\eqref{stoch:eq-oracle} vary with $\vartheta$. 
Section~\ref{stoch:app-smoothed-sensitivity} uses the first-derivative bounds below to prove the global Lipschitz estimate in part~\ref{item:ii:thm:3regimes} of Theorem~\ref{stoch:theorem-oracle}.
Section~\ref{stoch:app-hard-constants} uses the same identities to bound the second derivatives needed for the local bias estimate in Lemma~\ref{stoch:lem-local-moments}.

\paragraph{Partial derivatives of the exponential tilt.}
For $\tau>0$, recall the tilt $p_{\tau,j}=\vartheta_j w_j$ from~\eqref{eq:temp:Z:var:def}, where
$w_j=\exp(-v_j/\tau)/Z$ and $Z=\sum_{j\in\mathcal S}\vartheta_j\exp(-v_j/\tau)$.
Writing $\bar v_\tau=p_\tau^\top v$, its KL divergence is
\[
H(\tau;\vartheta,v)
=\KL(p_\tau\Vert\vartheta)
=-\bar v_\tau/\tau-\log Z.
\]
In $\partial_\vartheta$ we hold $\tau$ fixed, and in $\partial_\tau$ we hold $\vartheta$ fixed. We write $D_\vartheta$ for the total derivative through the selected temperature $\tau^\star(\vartheta)$.
For a direction $h$ with $\sum_{j\in\mathcal S} h_j=0$, put
\[
a_h:=\sum_{j\in\mathcal S} w_jh_j,
\qquad
c_h:=\sum_{j\in\mathcal S} w_jh_j(\tau+v_j-\bar v_\tau).
\]
Since $\partial_\vartheta\log Z[h]=a_h$ and
$\partial_\tau\log Z=\bar v_\tau/\tau^2$, differentiation gives
\begin{equation}
\begin{alignedat}{2}
\partial_\vartheta p_\tau[h]
  &=w\odot h-p_\tau a_h,
&\qquad
\partial_\tau p_\tau
  &=\frac{p_\tau\odot(v-\bar v_\tau\one)}{\tau^2},\\
\partial_\vartheta H[h]
  &=-c_h/\tau,
&
\partial_\tau H
  &=-\frac{\operatorname{Var}_{p_\tau}(v)}{\tau^3}.
\end{alignedat}
\label{stoch:eq-tilt-derivatives}
\end{equation}
Here $\odot$ denotes componentwise multiplication. 
The expressions for $p_\tau$ and $H$ are smooth wherever $Z>0$, so these identities also apply when some transition probabilities in $\vartheta$ are zero.

Let $B_v:=\operatorname{span}(C)+\alpha\log(\overline y/\underline y)$ be the uniform bound on $\operatorname{span}(v)$ from Section~\ref{section:three:statistical:regimes}, and write
$R_t:=\exp(B_v/t)$ for $t>0$.
Since $\max_j w_j/\min_j w_j\leq R_\tau$ and
$\sum_{j\in\mathcal S}\vartheta_jw_j=1$, we have $\max_jw_j\leq R_\tau$ and
$\operatorname{span}(w)\leq R_\tau-1$.
Using $|v_j-\bar v_\tau|\leq B_v$ in~\eqref{stoch:eq-tilt-derivatives} gives
\begin{equation}
|\partial_\vartheta H[h]|\leq\mathfrak h_t\norm{h}_1,
\qquad
\mathfrak h_t:=R_t(1+B_v/t),
\qquad \tau\geq t>0.
\label{stoch:eq-H-center-bound}
\end{equation}
Section~\ref{stoch:app-local-regimes} uses this bound at the test temperatures $t_0$ and $\kappa$ to show that the respective margins persist in a neighborhood of $P_0$.

\paragraph{Derivatives at the selected temperature.}
Recall that $\tau^\star=\kappa+\lambda_{\mathrm{KL}}$, where
$\lambda_{\mathrm{KL}}\geq0$ is the multiplier of the KL constraint.
For $\kappa>0$, the \emph{slack branch} occurs when
$H(\kappa;\vartheta,v)<\delta_i$. Here $\tau^\star=\kappa$ and
$p_\kappa$ satisfies the constraint strictly.
At the \emph{switching boundary}, $H(\kappa;\vartheta,v)=\delta_i$ and the constraint binds at $p_\kappa$ with zero multiplier.

If $H(\kappa;\vartheta,v)>\delta_i$, then $v$ is nonconstant on
$\operatorname{supp}(\vartheta)$. 
By~\eqref{stoch:eq-tilt-derivatives},
$H$ decreases strictly with $\tau$ and tends to zero. 
The unique root 
$H(\tau^\star;\vartheta,v)=\delta_i$ therefore satisfies
$\tau^\star>\kappa$. We call this the \emph{positive-multiplier branch}.
The same root determines the unsmoothed optimizer, so on this branch
$p_i^{\kappa,\star}=p_i^\star$ and
$\phi_i^\kappa=\phi_i^0+\kappa\delta_i$.
For $\kappa=0$, a positive optimal temperature likewise corresponds to a positive multiplier, since $\lambda_{\mathrm{KL}}=\tau^\star$.

To bound the sensitivity of $\tau^\star$ to changes in $\vartheta$, we differentiate the identity $H(\tau^\star;\vartheta,v)=\delta_i$.
The resulting derivative contains $\partial_\tau H$ in the denominator, so we first show that $|\partial_\tau H|$ is bounded away from zero uniformly over active roots with $\tau^\star\geq t$, for any fixed $t>0$. At any positive root,
$\delta_i=H\leq(\max_jv_j-\bar v_\tau)/\tau$, so $\tau\leq B_v/\delta_i$.
For $J\sim p_\tau$ put $X=(v_J-\bar v_\tau)/\tau$.
Then $\mathbb E[X]=0$, $|X|\leq B_v/\tau$, and
$\mathbb E[\exp(X)]=\exp(\delta_i)$.
Taylor's bound $\exp(X)\leq1+X+R_\tau X^2/2$ yields
$\delta_i\leq\exp(\delta_i)-1
\leq R_\tau\operatorname{Var}_{p_\tau}(v)/(2\tau^2)$.
Consequently,
\begin{equation}
\operatorname{Var}_{p_\tau}(v)\geq\frac{2\delta_i\tau^2}{R_\tau},
\qquad
\frac{1}{|\partial_\tau H|}
\leq\frac{\tau R_\tau}{2\delta_i}
\leq\frac{B_vR_t}{2\underline\delta^2}
\quad(\tau\geq t>0).
\label{stoch:eq-variance-lower}
\end{equation}

On a positive-multiplier branch, evaluate the following expressions at $\tau=\tau^\star$. 
Implicit differentiation of
$H(\tau^\star;\vartheta,v)=\delta_i$ and the chain rule for
$p_i^{\kappa,\star}=p_{\tau^\star}$ give
\begin{equation}
\begin{aligned}
D_\vartheta\tau^\star[h]
 &= -\frac{\partial_\vartheta H[h]}{\partial_\tau H}
  = -\frac{\tau^2c_h}{\operatorname{Var}_{p_\tau}(v)},\\
D_\vartheta p_i^{\kappa,\star}[h]
 &= \partial_\vartheta p_\tau[h]
    +(\partial_\tau p_\tau)D_\vartheta\tau^\star[h]\\
 &= w\odot h-p_\tau a_h
    -\frac{c_h}{\operatorname{Var}_{p_\tau}(v)}
       p_\tau\odot(v-\bar v_\tau\one).
\end{aligned}
\label{stoch:eq-tilt-selected-derivatives}
\end{equation}
On the slack branch, $\tau^\star=\kappa$ locally, so 
$D_\vartheta p_i^{\kappa,\star}[h]=\partial_\vartheta p_\kappa[h]$.
For the optimal value, complementary slackness gives $\phi_i^\kappa=-\tau\log Z-(\tau-\kappa)\delta_i$ at $\tau=\tau^\star$.
Differentiating through the selected temperature contributes the term $(H-\delta_i)D_\vartheta\tau^\star[h]$.
On the positive-multiplier branch, $H=\delta_i$.
On the slack branch, $D_\vartheta\tau^\star[h]=0$.
Thus on either branch,
\begin{equation}
D_\vartheta\phi_i^\kappa[h]=-\tau a_h,\qquad \tau=\tau^\star.
\label{stoch:eq-tilt-value-first}
\end{equation}

\paragraph{First-derivative bounds.}
The following bounds use $\sum_{j\in\mathcal S} h_j=0$.
\begin{equation}
|a_h|\leq\tfrac12(R_\tau-1)\norm{h}_1,\qquad
\norm{\partial_\vartheta p_\tau[h]}_1\leq R_\tau\norm{h}_1,\qquad
|c_h|\leq\frac{R_\tau B_v^2}{4\tau}\norm{h}_1.
\label{stoch:eq-tilt-direction-bounds}
\end{equation}
Indeed, write $h=h^+-h^-$, where $h_j^+=\max\{h_j,0\}$ and $h_j^-=\max\{-h_j,0\}$.
Both parts have total mass $\norm{h}_1/2$.
Hence $|u^\top h|\leq\operatorname{span}(u)\norm{h}_1/2$ for every vector $u$. 
Taking $u=w$ proves the first bound. 
For the second,
\[
\norm{w\odot h-p_\tau a_h}_1
\leq \sum_{j\in\mathcal S} w_j|h_j|+|a_h|
=2\max\{w^\top h^+,w^\top h^-\}
\leq R_\tau\norm{h}_1 .
\]
For the third, write $c_h=\sum_{j\in\mathcal S} f(v_j)h_j$ with $f(x)=\exp(-x/\tau)(\tau+x-\bar v_\tau)/Z$.
Its derivative is $f'(x)=\exp(-x/\tau)(\bar v_\tau-x)/(\tau Z)$.
On the interval between $\bar v_\tau$ and $v_j$ we have $\exp(-x/\tau)/Z\leq R_\tau$, so integration gives
\[
0\leq f(\bar v_\tau)-f(v_j)
\leq\frac{R_\tau}{2\tau}(v_j-\bar v_\tau)^2
\leq\frac{R_\tau B_v^2}{2\tau}.
\]
Applying the same span inequality to $u_j=f(v_j)$ proves the bound on $c_h$.

In~\eqref{stoch:eq-tilt-selected-derivatives}, the term due to the change in temperature has $\ell_1$-norm at most $|c_h|/\sqrt{\operatorname{Var}_{p_\tau}(v)}$ by Cauchy-Schwarz.
Combining~\eqref{stoch:eq-variance-lower}--\eqref{stoch:eq-tilt-direction-bounds} and using that $\tau(R_\tau-1)=\int_0^{B_v}\exp(x/\tau)\,dx$ decreases with $\tau$, the following bounds hold on both the slack and  positive-multiplier branches whenever $\tau^\star\geq t>0$.
\begin{equation}
\begin{aligned}
|D_\vartheta\phi_i^\kappa[h]|
 &\leq \frac{t}{2}(R_t-1)\norm{h}_1,\\
\norm{D_\vartheta p_i^{\kappa,\star}[h]}_1
 &\leq \left(R_t+\frac{B_v^2 R_t^{3/2}}
                          {4t^2\sqrt{2\underline\delta}}\right)\norm{h}_1 .
\end{aligned}
\label{stoch:eq-tilt-floor-bounds}
\end{equation}
At $t=\kappa>0$, the two coefficients are $K_{\phi,\kappa}$ and $K_{p,\kappa}$ in~\eqref{stoch:eq-sensitivity-constants}.
Taking $t=t_0$ gives the bounds used in Section~\ref{stoch:app-hard-constants} for unsmoothed solutions with $\tau^\star\geq t_0$.

\paragraph{Envelope and selected gradient.}
For two distribution arguments $\vartheta,\vartheta'$ at the same $i,y,\kappa$, denote the inner value, selected minimizing transition, envelope and selected gradient by $(\phi,p,m,g)$ and $(\phi',p',m',g')$, respectively.
We apply the mean value theorem to the exponential in~\eqref{stoch:eq-oracle} and use $mp-m'p'=(m-m')p+m'(p-p')$ in~\eqref{stoch:eq-selected-gradient}.
Since $m,m'\leq M$, $y_j\geq\underline y$ and $\norm{p}_2\leq1$, this gives
\begin{equation}
|m-m'|\leq\frac{\gamma M}{\alpha}|\phi-\phi'|,
\qquad
\norm{g-g'}_2\leq\frac{\gamma}{\underline y}
                  \bigl(|m-m'|+M\norm{p-p'}_1\bigr).
\label{stoch:eq-tilt-envelope-differences}
\end{equation}
Once Section~\ref{stoch:app-smoothed-sensitivity} establishes the Lipschitz bounds for $\phi_i^\kappa$ and $p_i^{\kappa,\star}$ across switches, these inequalities give the constants $\ell_{m,\kappa}$ for $m_i^\kappa$ and $\ell_{J,\kappa}$ for $g_i^\kappa$ in~\eqref{stoch:eq-sensitivity-constants}. 
On a smooth branch, differentiating the same exponential and product gives the corresponding bounds on their first derivatives with respect to $\vartheta$.

\subsection{Global sensitivity and sampling bounds for smoothed KL}
\label{stoch:app-smoothed-sensitivity}

Fix $\kappa>0$ and an evaluation point $z\in\mathcal Z$.
Part~\ref{item:ii:thm:3regimes} of Theorem~\ref{stoch:theorem-oracle} allows the population and empirical distributions to lie on different sides of the switching boundary.
We first show that the derivative bounds in~\eqref{stoch:eq-tilt-floor-bounds}, with $t=\kappa$, give Lipschitz bounds between any two distribution arguments.

\paragraph{Crossing the switching boundary.}
Fix a state-action pair $i$, put $v=v(y)$, and join $\vartheta,\vartheta'\in\Delta(\Sset)$ by $\vartheta_s=(1-s)\vartheta+s\vartheta'$, $0\leq s\leq1$.
At temperature $\kappa$, the two sums
\[
Z(s)=\sum_{j\in\mathcal S}(\vartheta_s)_j\exp(-v_j/\kappa),\qquad
W(s)=\sum_{j\in\mathcal S}(\vartheta_s)_jv_j\exp(-v_j/\kappa)
\]
are affine in $s$, with $Z(s)>0$. 
The sign of $H(\kappa;\vartheta_s,v)-\delta_i$ determines which optimizer formula applies. 
Multiplication by $Z(s)$ preserves this sign and gives
\[
Z(s)\bigl[H(\kappa;\vartheta_s,v)-\delta_i\bigr]
=-W(s)/\kappa-Z(s)\log Z(s)-\delta_i Z(s).
\]
The right-hand side is concave in $s$, since $u\mapsto-u\log u$ is concave.
Thus the set on which the multiplier is positive is an interval, possibly empty or the whole segment. 
On the rest of the segment the optimizer is $p_\kappa$ and the value is $-\kappa\log Z(s)$,
including at equality. 
If equality persists along an interval, these fixed-temperature formulas give the same derivative bounds there by~\eqref{stoch:eq-tilt-direction-bounds}.

At an endpoint of the positive-multiplier interval where $H(\kappa;\vartheta_s,v)=\delta_i$, the two formulas agree continuously. 
Indeed, approaching from the positive-multiplier side,
the temperatures lie in $[\kappa,B_v/\delta_i]$ by Section~\ref{stoch:app-tilt}. 
Every limit point solves the root equation at the endpoint.
Since $\delta_i>0$, $v$ varies on the support there, so $\partial_\tau H<0$ by~\eqref{stoch:eq-tilt-derivatives} and the unique root is $\kappa$.
The tilt converges to $p_\kappa$ and the value to $-\kappa\log Z(s)$ at the endpoint. 
Integrating~\eqref{stoch:eq-tilt-floor-bounds} along the interval with positive multiplier and the fixed-temperature pieces gives
\[
\begin{aligned}
\norm{p_i^{\kappa,\star}(\vartheta,v)
      -p_i^{\kappa,\star}(\vartheta',v)}_1
 &\leq K_{p,\kappa}\norm{\vartheta-\vartheta'}_1,\\
|\phi_i^\kappa(\vartheta,v)-\phi_i^\kappa(\vartheta',v)|
 &\leq K_{\phi,\kappa}\norm{\vartheta-\vartheta'}_1 .
\end{aligned}
\]
Equation~\eqref{stoch:eq-tilt-envelope-differences} therefore gives $\ell_{m,\kappa}$ as a Lipschitz constant for the envelope $m_i^\kappa$ and $\ell_{J,\kappa}$ for its gradient $g_i^\kappa$, both with respect to $\vartheta$.
All four constants are given in~\eqref{stoch:eq-sensitivity-constants}.

\paragraph{From distribution errors to oracle errors.}
Fix an evaluation point $z$ and two transition matrices $P,P'$.
With their rows $p_i^\top$ and $(p_i')^\top$ corresponding to transition distributions starting at state-action pair $i$, put $d_i=\norm{p_i-p_i'}_1$ and write
\[
\Delta g_i=g_i^\kappa(p_i;y)-g_i^\kappa(p_i';y),\qquad
\Delta m_i=m_i^\kappa(p_i;y)-m_i^\kappa(p_i';y).
\]
Only the $y$ and $\lambda$ blocks of the saddle operator depend on the transition matrix. 
Their changes are
\[
\bigl[F^\kappa(P;z)-F^\kappa(P';z)\bigr]_y
   =-\sum_{i=1}^N\lambda_i\Delta g_i,\qquad
\bigl[F^\kappa(P;z)-F^\kappa(P';z)\bigr]_\lambda
   =(\Delta m_i)_{i=1}^N .
\]
For the $y$ block, the triangle inequality and the Lipschitz bound on $g_i^\kappa$ give
$\norm{\sum_{i=1}^N\lambda_i\Delta g_i}_2
 \leq B_\lambda\ell_{J,\kappa}\sum_{i=1}^N d_i$.
For the $\lambda$ block, the squared Euclidean norm is $\sum_{i=1}^N|\Delta m_i|^2\leq\ell_{m,\kappa}^2\sum_{i=1}^N d_i^2$.
The dual norm bound therefore gives
\[
\begin{aligned}
\norm{F^\kappa(P;z)-F^\kappa(P';z)}_*^2
&\leq a_pB_\lambda^2\ell_{J,\kappa}^2
       \Bigl(\sum_{i=1}^N d_i\Bigr)^2
       +\beta\ell_{m,\kappa}^2\sum_{i=1}^N d_i^2\\
&\leq L_{P,\kappa}^2\norm{P-P'}_F^2 ,
\end{aligned}
\]
where $(\sum_{i=1}^N d_i)^2\leq N\sum_{i=1}^N d_i^2$ and $\sum_{i=1}^N d_i^2\leq S\norm{P-P'}_F^2$. 
This gives the constant $L_{P,\kappa}$ in~\eqref{stoch:eq-sensitivity-constants}.

Now take $P=\widehat P_n$ and $P'=P_0$, and condition on the information $\mathcal H$ preceding the oracle call. 
For the oracle error $e$ from Section~\ref{stoch:app-moments}, Jensen's inequality and~\eqref{stoch:eq-empirical-moments} yield the conditional bias bound
\[
\norm{\mathbb E[e\mid\mathcal H]}_*
\leq \mathbb E[\norm{e}_*\mid\mathcal H]
\leq L_{P,\kappa}
     \sqrt{\mathbb E[\norm{\widehat P_n-P_0}_F^2\mid\mathcal H]}
\leq L_{P,\kappa}\sqrt{N/n}.
\]

For the conditional variance, consider again the $y$ block $-\sum_{i=1}^N\lambda_i\Delta g_i$. 
Once the gradient errors are centered,
conditional independence of the sampling batches for different state-action pairs makes the expected cross terms vanish. 
Thus the variance contributions add with weights $\lambda_i^2$, as in~\eqref{stoch:eq-row-aggregation}. 
For each pair $i$, the conditional variance is at most the conditional second moment. 
The Lipschitz bounds for $g_i^\kappa$ and $m_i^\kappa$, together with $\mathbb E[\norm{\widehat p_i-p_i^0}_1^2\mid\mathcal H]\leq S/n$,
therefore give the admissible bounds $v_i^g=\ell_{J,\kappa}^2S/n$ and $v_i^m=\ell_{m,\kappa}^2S/n$.
Substitution in~\eqref{stoch:eq-row-aggregation} yields
\[
\sigma_{n,\kappa}^2
\leq a_p\sum_{i=1}^N\lambda_i^2v_i^g+\beta\sum_{i=1}^N v_i^m
\leq \frac{SN}{n}
       \bigl(a_pB_\lambda^2\ell_{J,\kappa}^2
             +\beta\ell_{m,\kappa}^2\bigr)
=\frac{\Sigma_\kappa^2}{n}.
\]
This proves the sampling and transition-matrix bounds in part~\ref{item:ii:thm:3regimes} of Theorem~\ref{stoch:theorem-oracle}.
Section~\ref{stoch:app-L} establishes regularity of the population operator with respect to the evaluation point $z$.

\subsection{Local derivative bounds for the saddle operator}
\label{stoch:app-hard-constants}

The $O(n^{-1})$ bias estimates in parts~\ref{item:i:thm:3regimes} and~\ref{item:iii:thm:3regimes} of Theorem~\ref{stoch:theorem-oracle} use the second-order expansion in Lemma~\ref{stoch:lem-local-moments}.
We derive its constants $K_1,K_2$ for perturbations of the transition-matrix argument $P$, holding the evaluation point $z$ fixed.
Suppose that, for each state-action pair $i$, the optimizer follows one formula throughout the neighborhood under consideration.
Its temperature either solves $H(\tau^\star;\vartheta,v)=\delta_i$ with positive multiplier or stays fixed at $\kappa>0$ on the slack branch.  
Assume $\tau^\star\geq t_0>0$ in both cases. 
Section~\ref{stoch:app-local-regimes} establishes such neighborhoods under the two margins.

\paragraph{The temperature selected by the root equation.}
Fix $i$ and write $v=v(y)$. To bound second derivatives, use the normalized values $x_j=(v_j-\min_{m\in\mathcal S} v_m)/B_v\in[0,1]$ and the scaled inverse temperature $\omega=B_v/\tau$. 
Set
\begin{equation}
\ell=B_v/t_0,\qquad R=\exp(\ell),\qquad A_0=(R-1)/2,\qquad
\chi=2\underline\delta/(R\ell).
\label{stoch:eq-hard-base-constants}
\end{equation}
Write $p(\vartheta,\omega)$ for the tilted distribution with components
\[
p_j(\vartheta,\omega)
=\frac{\vartheta_j\exp(-\omega x_j)}{Z_x(\vartheta,\omega)},
\qquad
Z_x(\vartheta,\omega)=\sum_{m\in\mathcal S}\vartheta_m\exp(-\omega x_m).
\]
Since $Z_x=\exp((\min_{m\in\mathcal S} v_m)/\tau)\,Z$, the common factor cancels in the normalized weights $w_j$. Thus $p(\vartheta,\omega)=p_\tau$ and $a_h$ is as in Section~\ref{stoch:app-tilt}.
Put $\bar x=p^\top x$ and $x^\circ=x-\bar x\one$.
Then $\widetilde H(\vartheta,\omega)=-\omega\bar x-\log Z_x$ is the same KL divergence as $H(\tau;\vartheta,v)$.
At a root, $\omega^\star=B_v/\tau^\star\leq\ell$. 
By \eqref{stoch:eq-variance-lower}, its slope satisfies
\[
\partial_\omega\widetilde H=\omega\operatorname{Var}_p(x)
\geq\frac{2\delta_i}{\omega\exp(\omega)}\geq\chi>0 .
\]

Take two zero-sum directions $h_1,h_2$ with $\norm{h_1}_1\leq1$, $\norm{h_2}_1\leq1$.
For a function $f(\vartheta,\omega)$, $\partial_\vartheta f$ holds $\omega$ fixed, whereas $D_\vartheta$ differentiates $f(\vartheta,\omega^\star(\vartheta))$. 
Write $\omega_1=D_\vartheta\omega^\star[h_1]$ and correspondingly $\omega_2$, and $\omega_{12}=D_\vartheta^2\omega^\star[h_1,h_2]$.
The mixed second derivative measures how the response in direction $h_1$ changes when the distribution moves in direction $h_2$.
Differentiating first in $h_1$ and then in $h_2$ gives
\begin{equation}
\begin{aligned}
D_\vartheta^2\bigl[f(\cdot,\omega^\star(\cdot))\bigr][h_1,h_2]
={}&\partial_\vartheta^2 f[h_1,h_2]\\
 &+\partial_\vartheta\partial_\omega f[h_1]\,\omega_2
  +\partial_\vartheta\partial_\omega f[h_2]\,\omega_1\\
 &+\partial_\omega^2 f\,\omega_1\omega_2
  +\partial_\omega f\,\omega_{12}.
\end{aligned}
\label{stoch:eq-hard-root-derivatives}
\end{equation}
We use this rule twice. 
On the positive-multiplier branch,
$\widetilde H(\vartheta,\omega^\star(\vartheta))=\delta_i$ throughout the neighborhood. 
Taking $f=\widetilde H$ in~\eqref{stoch:eq-hard-root-derivatives} therefore gives zero on the left-hand side, and we can solve for $\omega_{12}$.
For $f=p$, apply the rule to each component $p_j(\vartheta,\omega)$. 
Collecting these derivatives gives $D_\vartheta^2 p^\star[h_1,h_2]$ for the selected optimizer $p^\star(\vartheta):=p(\vartheta,\omega^\star(\vartheta))
=p_i^{\kappa,\star}(\vartheta,v)$.

For the root calculation let $b_h=\partial_\vartheta\bar x[h]=x^\top\partial_\vartheta p[h]$. Since $\partial_\vartheta p[h]$ sums to zero, $\operatorname{span}(x)\leq1$ and~\eqref{stoch:eq-tilt-direction-bounds} give $|b_h|\leq R/2$ for $\norm{h}_1\leq1$. 
Differentiating $\widetilde H$ gives
\[
\begin{aligned}
\partial_\vartheta^2\widetilde H[h_1,h_2]
 &= a_{h_1}a_{h_2}
    +\omega(a_{h_1}b_{h_2}+a_{h_2}b_{h_1}),\\
\partial_\vartheta\partial_\omega\widetilde H[h]
 &=\omega\sum_{j\in\mathcal S} (x_j^\circ)^2(\partial_\vartheta p[h])_j,\qquad
\partial_\omega^2\widetilde H
 =\operatorname{Var}_p(x)-\omega\sum_{j\in\mathcal S} p_j(x_j^\circ)^3 .
\end{aligned}
\]
Here $(x_j^\circ)^2\in[0,1]$, $\operatorname{Var}_p(x)\leq1/4$ and $|\sum_{j\in\mathcal S} p_j(x_j^\circ)^3|\leq\operatorname{Var}_p(x)$. 
Together with $\partial_\vartheta\widetilde H[h]=-c_h/\tau$ from~\eqref{stoch:eq-tilt-derivatives}, these identities give
\begin{equation}
\begin{alignedat}{2}
|\partial_\vartheta\widetilde H[h]|&\leq R\ell^2/4,
&\qquad
|\partial_\vartheta^2\widetilde H[h_1,h_2]|
 &\leq A_0^2+\ell A_0R,\\
|\partial_\vartheta\partial_\omega\widetilde H[h]|&\leq\ell R/2,
&
|\partial_\omega^2\widetilde H|&\leq(1+\ell)/4 .
\end{alignedat}
\label{stoch:eq-hard-H-partials}
\end{equation}
Differentiating $\widetilde H(\vartheta,\omega^\star(\vartheta))=\delta_i$ once in direction $h_1$ and solving for $\omega_1$ gives
\(
\omega_1
=-\partial_\vartheta\widetilde H[h_1]/
\partial_\omega\widetilde H
\), and correspondingly for $\omega_2$.
At second order, solve~\eqref{stoch:eq-hard-root-derivatives} for $\omega_{12}$. 
Using $\partial_\omega\widetilde H\geq\chi$ in both steps yields $|\omega_1|\leq U_1$, $|\omega_2|\leq U_1$, and $|\omega_{12}|\leq U_2$, where
\begin{equation}
U_1=\frac{R\ell^2}{4\chi},\qquad
U_2=\frac{A_0^2+\ell A_0R+\ell R U_1+(1+\ell)U_1^2/4}{\chi}.
\label{stoch:eq-hard-root-constants}
\end{equation}
On the slack branch $\omega^\star=B_v/\kappa$ is constant, so $\omega_1=\omega_2=\omega_{12}=0$.
These formulas also apply when $\vartheta$ lies on the boundary of the probability simplex, when the optimizer stays on the same branch. 
The tilt extends smoothly wherever $Z_x>0$, and on the positive-multiplier branch the nonzero root slope gives a smooth local extension by the implicit function theorem.

\paragraph{Minimizing distribution and optimal value.}
Write $p^\star=p_i^{\kappa,\star}(\vartheta,v)$ and $\phi=\phi_i^\kappa(\vartheta,v)$. For the optimizer, the four partial derivatives in~\eqref{stoch:eq-hard-root-derivatives} are
\[
\begin{aligned}
\partial_\vartheta^2p[h_1,h_2]
 &=-a_{h_2}\partial_\vartheta p[h_1]-a_{h_1}\partial_\vartheta p[h_2],
 &\partial_\omega p&=-p\odot x^\circ,\\
\partial_\vartheta\partial_\omega p[h]
 &=-x^\circ\odot\partial_\vartheta p[h]+p\,b_h,
 &\partial_\omega^2 p_j&= p_j\bigl((x_j^\circ)^2-\operatorname{Var}_p(x)\bigr),\quad j\in\mathcal S.
\end{aligned}
\]
The two partial derivatives involving $\partial_\vartheta$ have $\ell_1$-norms bounded by $2A_0R$ and $3R/2$, respectively, by~\eqref{stoch:eq-tilt-direction-bounds}.
For the other two, $\sum_{j\in\mathcal S} p_j|x_j^\circ|\leq\sqrt{\operatorname{Var}_p(x)}\leq1/2$ and
$\sum_{j\in\mathcal S} p_j|(x_j^\circ)^2-\operatorname{Var}_p(x)|\leq2\operatorname{Var}_p(x)\leq1/2$. 
Substitution in~\eqref{stoch:eq-hard-root-derivatives} gives the bound $\mathsf P_2$ below.
On the slack branch only the fixed-temperature term $\partial_\vartheta^2p[h_1,h_2]$ contributes.

For the value, differentiate $D_\vartheta\phi[h_1]=-\tau a_{h_1}$ from~\eqref{stoch:eq-tilt-value-first}, at $\tau=\tau^\star$.
At fixed $\tau$, $\partial_\vartheta a_{h_1}[h_2]=-a_{h_1}a_{h_2}$, and at fixed $\vartheta$, $\partial_\tau(\tau a_{h_1})=c_{h_1}/\tau$.
Using $D_\vartheta\tau^\star[h_2]$ from~\eqref{stoch:eq-tilt-selected-derivatives} on the positive-multiplier branch therefore gives
\begin{equation}
D_\vartheta^2\phi[h_1,h_2]
=\begin{cases}
 \displaystyle \tau a_{h_1}a_{h_2}
 +\frac{\tau c_{h_1}c_{h_2}}{\operatorname{Var}_{p}(v)},
   &\text{positive multiplier},\\[5pt]
 \kappa a_{h_1}a_{h_2},&\text{slack constraint}.
\end{cases}
\label{stoch:eq-hard-value-Hessian}
\end{equation}
The first term is bounded by $t_0 A_0^2$, since both $\tau(R_\tau-1)$ and $R_\tau-1$ decrease with $\tau$.
For the term due to the changing temperature, use~\eqref{stoch:eq-variance-lower} and~\eqref{stoch:eq-tilt-direction-bounds} to obtain $B_v^4 R_\tau^3/(32\delta_i\tau^3)$.
Combining these bounds with the first-order estimates in~\eqref{stoch:eq-tilt-floor-bounds} gives, on either branch,
\begin{equation}
\begin{alignedat}{2}
\mathsf P_1&=R+\frac{\ell^2R^{3/2}}{4\sqrt{2\underline\delta}},
&\qquad \mathsf P_2&=2A_0R+3RU_1+(U_1^2+U_2)/2,\\
\Phi_1&=t_0A_0,
& \Phi_2&=t_0 A_0^2+\frac{B_v\ell^3 R^3}{32\underline\delta}.
\end{alignedat}
\label{stoch:eq-hard-row-oracle-constants}
\end{equation}
In particular, for arbitrary zero-sum directions, homogeneity gives
\begin{equation}
\begin{alignedat}{2}
\norm{D_\vartheta p^\star[h_1]}_1&\leq\mathsf P_1\norm{h_1}_1,
&\qquad \norm{D_\vartheta^2p^\star[h_1,h_2]}_1
 &\leq\mathsf P_2\norm{h_1}_1\norm{h_2}_1,\\
|D_\vartheta\phi[h_1]|&\leq\Phi_1\norm{h_1}_1,
& |D_\vartheta^2\phi[h_1,h_2]|
 &\leq\Phi_2\norm{h_1}_1\norm{h_2}_1.
\end{alignedat}
\label{stoch:eq-hard-row-bounds}
\end{equation}

\paragraph{From a state-action pair to the saddle operator.}
Let $\xi_\gamma=\gamma/\alpha$. In~\eqref{stoch:eq-oracle} the envelope $m_i^\kappa$ depends on $\vartheta$ through $\exp(\xi_\gamma\phi)$.
At fixed $y$, the factor $\gamma\Diag(y)^{-1}$ in \eqref{stoch:eq-selected-gradient} is constant, so we obtain $D_\vartheta g_i^\kappa$ and $D_\vartheta^2 g_i^\kappa$ by differentiating the product $m_i^\kappa p^\star$ with respect to $\vartheta$.
For directions of $\ell_1$-norm at most one, let $K_{m,1}$ and $K_{m,2}$ bound the absolute values of the first- and second-order derivatives of $m_i^\kappa$, respectively, and let $K_{g,1}$ and $K_{g,2}$ bound the Euclidean norms of the corresponding derivatives of $g_i^\kappa$.
The chain and product rules, with $m_i^\kappa\leq M$, give
\begin{equation}
\begin{aligned}
K_{m,1}&=M\xi_\gamma\Phi_1, &
K_{m,2}&=M(\xi_\gamma\Phi_2+\xi_\gamma^2\Phi_1^2),\\
K_{g,1}&=\frac{\gamma}{\underline y}(K_{m,1}+M\mathsf P_1), &
K_{g,2}&=\frac{\gamma}{\underline y}
  (K_{m,2}+2K_{m,1}\mathsf P_1+M\mathsf P_2).
\end{aligned}
\label{stoch:eq-hard-lift-constants}
\end{equation}
The factor $2K_{m,1}\mathsf P_1$ accounts for the two ways to differentiate each factor of $m_i^\kappa p^\star$ once.

Finally, only the $y$ and $\lambda$ blocks of $F^\kappa$ depend on $P$.
For a matrix direction $U$ whose rows sum to zero, these blocks contain the weighted sum of the gradient derivatives and the vector of envelope derivatives, respectively. 
At first order, use $(\sum_{i=1}^N\norm{U_i}_1)^2\leq N\sum_{i=1}^N\norm{U_i}_1^2$ and $\sum_{i=1}^N\norm{U_i}_1^2\leq S\norm{U}_F^2$.
At second order the bound for pair $i$ contains the product $\norm{U_i}_1\norm{W_i}_1$ for two such directions $U,W$.
The sum of these products bounds their Euclidean norm and, 
by Cauchy-Schwarz, is at most $S\norm{U}_F\norm{W}_F$. 
This gives
\begin{equation}
\begin{aligned}
\norm{D_P F^\kappa(P;z)[U]}_* &\leq K_1\norm{U}_F,
& K_1&=\sqrt{S\bigl(a_pNB_\lambda^2 K_{g,1}^2+\beta K_{m,1}^2\bigr)},\\
\norm{D_P^2 F^\kappa(P;z)[U,W]}_* &\leq K_2\norm{U}_F\norm{W}_F,
& K_2&=S\sqrt{a_pB_\lambda^2 K_{g,2}^2+\beta K_{m,2}^2}.
\end{aligned}
\label{stoch:eq-hard-constants}
\end{equation}
With $t_0=\kappa$, the same constants apply when some state-action pairs have a slack constraint and others have a positive multiplier.
Section~\ref{stoch:app-local-regimes} determines the radius around $P_0$ on which these bounds hold uniformly in $z$, as required by Lemma~\ref{stoch:lem-local-moments}.

\subsection{Local bounds under the temperature and switching margins}
\label{stoch:app-local-regimes}

To apply Lemma~\ref{stoch:lem-local-moments}, we need a radius around the population transition matrix $P_0$ on which the derivative bounds of Section~\ref{stoch:app-hard-constants} hold for every evaluation point. 
Both radii follow from the same estimate.
Fix a state-action pair $i$, $y\in\mathcal Y$, and a test temperature $t>0$. 
Integrating \eqref{stoch:eq-H-center-bound} along the segment from $p_i^0$ to $p_i$ gives
\begin{equation}
\bigl|H(t;p_i,v(y))-H(t;p_i^0,v(y))\bigr|
\leq \mathfrak h_t\norm{p_i-p_i^0}_1
\leq \sqrt S\,\mathfrak h_t\norm{P-P_0}_F .
\label{stoch:eq-margin-perturbation}
\end{equation}
Here $\mathfrak h_t=\exp(B_v/t)(1+B_v/t)$ is uniform in $i$ and $y$.

\paragraph{Unsmoothed population temperature margin.}
Under Assumption~\ref{stoch:ass-hard}, set
\begin{equation}
r_0=\frac{\zeta}{\sqrt S\,\mathfrak h_{t_0}}.
\label{stoch:eq-hard-radius}
\end{equation}
If $\norm{P-P_0}_F\leq r_0$, then~\eqref{stoch:eq-margin-perturbation} at $t=t_0$ gives
\[
H(t_0;p_i,v(y))
\geq H(t_0;p_i^0,v(y))-\zeta
\geq\delta_i+\zeta .
\]
Thus the KL divergence of the tilt at $t_0$ exceeds $\delta_i$.
In particular, $v(y)$ varies on the support of $p_i$, so $H$ decreases strictly to zero as the temperature increases, and the unique root of $H(\tau^\star;p_i,v(y))=\delta_i$ satisfies $\tau^\star>t_0$.
Every state-action pair therefore satisfies the temperature bound used in~\eqref{stoch:eq-hard-constants} throughout $\mathcal N_{r_0}$.

\paragraph{Smoothed switching margin.}
Under Assumption~\ref{stoch:ass-switch}, set
\begin{equation}
r_\kappa=\frac{\zeta_\kappa}{\sqrt S\,\mathfrak h_\kappa},
\qquad
(K_{1,\kappa},K_{2,\kappa})
=(K_1,K_2)\big|_{t_0=\kappa},
\label{stoch:eq-switch-constants}
\end{equation}
where $t_0=\kappa$ is used throughout the definitions in Section~\ref{stoch:app-hard-constants}.
For $\norm{P-P_0}_F\leq r_\kappa$, the change in $H(\kappa;p_i,v(y))$ from its population value is at most $\zeta_\kappa$ by~\eqref{stoch:eq-margin-perturbation}.
The population value lies at least $2\zeta_\kappa$ from $\delta_i$,
so the perturbed value stays on the same side of $\delta_i$ and at least $\zeta_\kappa$ away.
If it lies below $\delta_i$, the constraint is slack and $\tau^\star=\kappa$. 
If it lies above $\delta_i$, the multiplier is positive and $\tau^\star>\kappa$.
Thus each pair retains its optimizer formula throughout $\mathcal N_{r_\kappa}$, and \eqref{stoch:eq-hard-constants} applies with $t_0=\kappa$.

\paragraph{Conditional bias and variance.}
At fixed temperature the tilt is smooth wherever its normalizer is positive. 
When the temperature solves the root equation,
\eqref{stoch:eq-variance-lower} gives $|\partial_\tau H|>0$.
The smooth extensions from Section~\ref{stoch:app-hard-constants} therefore apply also when some transition probabilities are zero.
We can now use Lemma~\ref{stoch:lem-local-moments} with radius $r_0$ and constants $K_1,K_2$ in the unsmoothed problem, and with radius $r_\kappa$ and constants $K_{1,\kappa},K_{2,\kappa}$ in the smoothed problem. 
Substitution in~\eqref{stoch:eq-algebraic-moments} gives the constants in parts~\ref{item:i:thm:3regimes} and~\ref{item:iii:thm:3regimes} of Theorem~\ref{stoch:theorem-oracle},
namely
\begin{equation}
\begin{aligned}
B_0&=N\left(\frac{K_2}{2}+\frac{E_{\max}}{r_0^2}
                           +\frac{K_1}{r_0}\right),&
\Sigma_0^2&=N\left(K_1^2+\frac{E_{\max}^2}{r_0^2}\right),\\
B_\kappa^{\rm sep}
 &=N\left(\frac{K_{2,\kappa}}{2}+\frac{E_{\max}}{r_\kappa^2}
                                 +\frac{K_{1,\kappa}}{r_\kappa}\right).
\end{aligned}
\label{stoch:eq-theorem-constants}
\end{equation}
Here $E_{\max}$ is the domain-derived bound in~\eqref{stoch:eq-global-error}.
The resulting unsmoothed bias and variance bounds are $B_0/n$ and $\Sigma_0^2/n$. 
Under the switching margin the smoothed bias bound improves to $B_\kappa^{\rm sep}/n$. 
For its variance, one may take the smaller of $\Sigma_\kappa^2/n$ from Section~\ref{stoch:app-smoothed-sensitivity} and $N(K_{1,\kappa}^2+E_{\max}^2/r_\kappa^2)/n$ from the lemma.
The same substitutions in~\eqref{stoch:eq-local-moments} give the bounds with exponentially small contributions from batches outside the respective neighborhoods. 
Section~\ref{stoch:app-L} establishes regularity of the population operator in $z$.

\paragraph{Unsmoothed optimizer on arbitrary sample batches.}
Evaluating the selected gradient in~\eqref{stoch:eq-selected-gradient} requires a minimizer even when $\widehat P_n$ lies outside $\mathcal N_{r_0}$.
For a distribution argument $\vartheta$, denote $I=\operatorname{supp}(\vartheta)$ and $I_{\min}=\operatorname*{arg\,min}_{j\in I}v_j$.
Let $q_{\min}=\sum_{j\in I_{\min}}\vartheta_j$.
Conditioning $\vartheta$ on $I_{\min}$ attains the least KL divergence among distributions supported there, namely $-\log q_{\min}$.
Thus, if $\delta_i\geq-\log q_{\min}$, we may select
\[
p_{i,j}^\star(\vartheta,v)
=\frac{\vartheta_j\mathbf 1_{\{j\in I_{\min}\}}}{q_{\min}},
\qquad j=1,\ldots,S .
\]
This distribution is feasible and attains the smallest supported continuation value. 
If $\delta_i<-\log q_{\min}$, then $H(\tau;\vartheta,v)$ decreases from $-\log q_{\min}$ to zero as $\tau$ increases from zero to infinity. 
Select the tilt at its
unique root $H(\tau^\star;\vartheta,v)=\delta_i$.
The selection is measurable in $(\vartheta,v)$ since the support and its minimizers are determined by finitely many comparisons, 
and the positive root depends continuously on the arguments wherever it is used. 
This includes batches with missing successor states or tied continuation values.

\paragraph{A necessary condition on the evaluation domain.}
The unsmoothed margin must hold for every $y\in\mathcal Y$.
For a state-action pair $i$, let $I_i=\operatorname{supp}(p_i^0)$.
If
\begin{equation}
\max_{j\in I_i}C_j-\min_{j\in I_i}C_j
\leq\alpha\log(\overline y/\underline y),
\label{stoch:eq-box-obstruction}
\end{equation}
then the intervals $[C_j+\alpha\log\underline y,\,C_j+\alpha\log\overline y]$, $j\in I_i$, have a common point $c$. 
Choose $y_j=\exp((c-C_j)/\alpha)$ on $I_i$ and take any admissible values elsewhere. 
Then $v_j(y)=c$ throughout $I_i$, so the tilted distribution equals $p_i^0$ and $H(t;p_i^0,v(y))=0$ for every $t>0$.
This contradicts Assumption~\ref{stoch:ass-hard}.
Its temperature margin therefore requires the strict reverse of~\eqref{stoch:eq-box-obstruction} for every state-action pair.
The assumption further requires the divergence at $t_0$ to exceed each $\delta_i$ by a uniform positive margin.
\subsection{Sharpness of the empirical oracle bounds}
\label{stoch:app-switch-example}

The two-state example below attains the bias rates in all three parts of Theorem~\ref{stoch:theorem-oracle}. 
At a switching boundary, the minimizing distribution has different one-sided derivatives, producing a bias of order $n^{-1/2}$ in the selected gradient.
With the same population distribution and KL radius, we also show an unsmoothed problem and a smoothed problem away from switching for which the envelope has bias and variance of order $n^{-1}$.

\paragraph{Bias at a switching boundary.}
Take $v=(0,1)$, $\kappa=1$, $\vartheta(t)=(t,1-t)$, and
\[
p_\circ:=\frac{\exp(1)}{1+\exp(1)},
\qquad
\delta:=\KL\!\left((p_\circ,1-p_\circ)\Vert(1/2,1/2)\right).
\]
For a fixed state-action pair $i$, let $p_{\mathrm{opt}}(t):=[p_i^{1,\star}(\vartheta(t),v)]_1$ denote the probability of the first state under the smoothed optimizer.
At $t=1/2$, the fixed-temperature optimizer is $(p_\circ,1-p_\circ)$ and its constraint binds.
On the positive-multiplier side, $K(p_{\operatorname{opt}}(t),t)=\delta$, where
\[
K(p,t)
:=
p\log\frac{p}{t}
+(1-p)\log\frac{1-p}{1-t}.
\]
At the switching point $(p,t)=(p_\circ,1/2)$, the partial derivatives are
\[
\partial_p K(p_\circ,1/2)
=\log\frac{p_\circ}{1-p_\circ}=1,
\qquad
\partial_t K(p_\circ,1/2)=4(1/2-p_\circ).
\]
Differentiating $K(p_{\mathrm{opt}}(t),t)=\delta$ along the positive-multiplier branch gives its slope at the switch,
\[
a_-=-\frac{\partial_t K(p_\circ,1/2)}{\partial_p K(p_\circ,1/2)}
   =4(p_\circ-1/2).
\]
To determine which side is slack, consider the tilt at $\tau=\kappa=1$.
Its probability of the first state and its slope at $t=1/2$ are
\[
p_{\rm fix}(t)=\frac{t\exp(1)}{t\exp(1)+1-t},
\qquad p_{\rm fix}'(1/2)=a_+=4p_\circ(1-p_\circ).
\]
This tilt is feasible exactly when $K(p_{\rm fix}(t),t)\leq\delta$.
At $t=1/2$ its divergence equals $\delta$, and the chain rule gives
\[
\left.\frac{d}{dt}K(p_{\mathrm{fix}}(t),t)\right|_{t=1/2}
=\partial_p K(p_\circ,1/2)\,p_{\mathrm{fix}}'(1/2)
 +\partial_t K(p_\circ,1/2)
=a_+-a_-\simeq-0.1378.
\]
Thus for $t$ just below $1/2$, $K(p_{\rm fix}(t),t)>\delta$.
The tilt violates the constraint, so $\tau^\star>1$ and the KL multiplier is positive. 
For $t$ just above $1/2$, $K(p_{\rm fix}(t),t)<\delta$, 
so the constraint is slack and the tilt at $\tau^\star=1$ is the optimizer.
Thus $p_{\mathrm{opt}}(t)$ is continuous at $t=1/2$ but has distinct one-sided derivatives
\begin{equation}
p'_{\operatorname{opt},-}(1/2)=a_-\simeq0.9242,
\qquad
p'_{\operatorname{opt},+}(1/2)=a_+\simeq0.7864.
\label{stoch:eq-kink-slopes}
\end{equation}

For $n\widehat t_n\sim\operatorname{Bin}(n,1/2)$, put $X_n:=\sqrt n(\widehat t_n-1/2)$.
On a fixed neighborhood of the switch, one-sided Taylor expansions give
\[
p_{\operatorname{opt}}(\widehat t_n)-p_\circ
=
a_+(\widehat t_n-1/2)_+
-
a_-(1/2-\widehat t_n)_+
+
O\!\left((\widehat t_n-1/2)^2\right).
\]
The expected remainder is $O(n^{-1})$. The complement of the neighborhood contributes exponentially little by Hoeffding's inequality and the boundedness of $p_{\mathrm{opt}}(t)$.
The central limit theorem gives $X_n\Rightarrow X$, where $X\sim\mathcal N(0,1/4)$.
Since $\sup_n\mathbb E[X_n^2]=1/4$, the positive and negative parts are uniformly integrable, and
\[
\mathbb E[(X_n)_+],
\quad
\mathbb E[(-X_n)_+]
\longrightarrow
\frac{1}{2\sqrt{2\pi}}.
\]
Consequently,
\begin{equation}
\sqrt n\left\{\mathbb E[p_{\operatorname{opt}}(\widehat t_n)]-p_\circ\right\}
\longrightarrow
\frac{a_+-a_-}{2\sqrt{2\pi}}
\simeq-0.02748445
\ne0.
\label{stoch:eq-kink-bias}
\end{equation}

The value $\phi_i^1(\vartheta(t),v)$ has matching first derivatives at the switch, as does its exponential lift $m(t):=m_i^1(\vartheta(t);y)$.
A component of the lifted gradient is $\gamma m(t)p_{\operatorname{opt}}(t)/y_1$. Its derivative jump is $\gamma m(1/2)(a_+-a_-)/y_1\ne0$.
Repeating the same calculation therefore gives a nonzero $n^{-1/2}$ bias for the lifted gradient itself.
Take $C=(0,1)$ and evaluate at $y=\one$. 
Choosing $\lambda_i>0$ and all other $\lambda$ components zero transfers this nonzero bias coefficient to the $y$ block of the saddle operator.

\paragraph{Bias and variance under the margins.}
Keep $C=v=(0,1)$ at $y=\one$, the population distribution $\vartheta(1/2)$ and the radius $\delta$ above. 
Consider $\kappa\in\{0,1/2\}$.
In both cases the selected temperature at this point is $\tau^\star=1$, since $H(1;\vartheta(1/2),C)=\delta$ and $1>\kappa$. 
Strict decrease in temperature gives $H(1/2;\vartheta(1/2),C)>\delta$. 
By continuity, this inequality holds with a uniform positive margin on a sufficiently small closed box of $y$ around $\one$. 
Thus, with the same population distribution and radius for each state-action pair, Assumption~\ref{stoch:ass-hard} holds with $t_0=1/2$, and Assumption~\ref{stoch:ass-switch} holds
for $\kappa=1/2$.
To realize this box in~\eqref{eq:center-dependent-primal-boxes}, take one action per state. 
The rewards $r_s=C_s-\gamma(1-p_\circ)$ make $C$ an exact center, so the log-scale safety margin can be chosen arbitrarily small.

Put $\phi_\kappa(t)=\phi_i^\kappa(\vartheta(t),C)$ and $m_\kappa(t)=m_i^\kappa(\vartheta(t);\one)$. 
Primes below denote derivatives in $t$ at $1/2$. For $h=(1,-1)$, the normalized tilt weights satisfy $a_h=w_1-w_2>0$ because $v_1<v_2$.
At $\tau^\star=1$, equations~\eqref{stoch:eq-tilt-value-first} and~\eqref{stoch:eq-hard-value-Hessian} give $\phi_\kappa'=-a_h$ and $\phi_\kappa''\geq a_h^2$.
The exponential in~\eqref{stoch:eq-oracle} therefore gives $m_\kappa'\ne0$ and $m_\kappa''>0$.

Since $\mathbb E[\widehat t_n-1/2]=0$ and $\mathbb E[(\widehat t_n-1/2)^2]=1/(4n)$, 
Taylor expansion yields
\[
\lim_{n\to\infty} n\bigl(\mathbb E[m_\kappa(\widehat t_n)]
-m_\kappa(1/2)\bigr)
=\frac{m_\kappa''}{8}>0,\qquad
\lim_{n\to\infty} n\operatorname{Var}(m_\kappa(\widehat t_n))
=\frac{(m_\kappa')^2}{4}>0.
\]
The envelope is smooth near $1/2$ and bounded on $[0,1]$, so the binomial tails outside that neighborhood contribute exponentially little. 
Since $m_i^\kappa-q_i$ is a component of the saddle operator,
these limits establish sharpness of the $n^{-1}$ bias and variance rates in parts~\ref{item:i:thm:3regimes} and~\ref{item:iii:thm:3regimes} for the empirical oracle.

\paragraph{Extension to state-action pairs with zero KL radius.}
If $\delta_i=0$, the KL constraint forces $p=\vartheta$. 
Thus for every $\kappa\geq0$,
\[
p_i^{\kappa,\star}(\vartheta,v)=\vartheta,\qquad
\phi_i^\kappa(\vartheta,v)=\vartheta^\top v .
\]
The KL penalty vanishes, so smoothing introduces no error for this pair.
Both maps are linear in $\vartheta$. 
For any zero-sum direction $h$,
$|h^\top v|\leq\operatorname{span}(v)\norm{h}_1/2 \leq B_v\norm{h}_1/2$.
Thus we may take $\Phi_1=B_v/2$, $\Phi_2=0$, $\mathsf P_1=1$, and $\mathsf P_2=0$ in~\eqref{stoch:eq-hard-lift-constants}. 
The resulting derivative bounds for the envelope $m_i^\kappa$ and its selected gradient $g_i^\kappa$ hold on the entire probability simplex.

By~\eqref{stoch:eq-empirical-moments}, $\widehat p_i-p_i^0$ has conditional mean zero and satisfies $\mathbb E[\norm{\widehat p_i-p_i^0}_1^2\mid\mathcal H]\leq S/n$.
The second-order Taylor bound for bias and the first-order Lipschitz bound for variance therefore give the admissible choices
\[
b_i^m=\frac{S K_{m,2}}{2n},\qquad
v_i^m=\frac{S K_{m,1}^2}{n},\qquad
b_i^g=\frac{S K_{g,2}}{2n},\qquad
v_i^g=\frac{S K_{g,1}^2}{n}.
\]
These bounds can be used in~\eqref{stoch:eq-row-aggregation} together with those for state-action pairs with $\delta_i>0$. 
The lower bound $\underline\delta$ is needed only for the positive radii.

\section{Proofs and parameter choices for sampled Mirror-Prox}
\label{stoch:app-algorithm}

This section provides a structured proof of Theorem~\ref{thm:stochastic-mirror-prox-rate}.
Section~\ref{stoch:app-gap-bound} proves \eqref{eq:stochastic-gap-bound}, while Sections~\ref{stoch:app-stepsize} and~\ref{stoch:app-smoothing-transfer} together establish \eqref{eq:stochastic-gap-rate}.
Section~\ref{stoch:app-L} supplies an explicit Lipschitz constant $L_\kappa$.
Finally, Section~\ref{stoch:app-sample-budget} translates the rate into sampling budgets for a prescribed accuracy.

\subsection{Expected gap bound}
\label{stoch:app-gap-bound}

\begin{proof}[Proof of~\eqref{eq:stochastic-gap-bound} in Theorem~\ref{thm:stochastic-mirror-prox-rate}]
We follow the stochastic Mirror-Prox argument of~\citet{juditsky2011stochastic}. 
Throughout, we condition on the completed warm start. 
Write $F=F^\kappa(P_0;\cdot)$ and $D=D_{\eta,\beta}$, and use the norm $\norm{\cdot}_{\eta,\beta}$ and its dual, abbreviated as $\norm{\cdot}$ and $\norm{\cdot}_*$.
Let $\mathcal F_k$ denote the information available before the predictor call and $\mathcal G_k$ the information available after forming $\widetilde z_k$ and before drawing the correction batch.
The two oracle errors are
\[
e_k=g_k-F(z_k),\qquad
\widetilde e_k=\widetilde g_k-F(\widetilde z_k).
\]

Apply Lemma~\ref{lem:three-point} to the correction step with comparison point $w\in\mathcal Z$ and to the predictor step with comparison point $z_{k+1}$. 
Adding the two inequalities and using strong convexity and Young's inequality gives
\[
h\ip{\widetilde g_k}{\widetilde z_k-w}
\leq D(w,z_k)-D(w,z_{k+1})
   +\frac{h^2}{2}\norm{\widetilde g_k-g_k}_*^2
   -\frac12\norm{\widetilde z_k-z_k}^2.
\]
Since $\widetilde g_k-g_k=F(\widetilde z_k)-F(z_k)+\widetilde e_k-e_k$,
the $L_\kappa$-Lipschitz bound on $F$ and $(a+b+c)^2\leq3(a^2+b^2+c^2)$ give
\[
\norm{\widetilde g_k-g_k}_*^2
\leq 3L_\kappa^2\norm{\widetilde z_k-z_k}^2
   +3\norm{e_k}_*^2+3\norm{\widetilde e_k}_*^2.
\]
After substitution, the coefficient of $\norm{\widetilde z_k-z_k}^2$ is nonpositive because $3h^2L_\kappa^2\leq1$. 
Using $F(\widetilde z_k)=\widetilde g_k-\widetilde e_k$ therefore yields
\begin{equation}
\begin{aligned}
h\ip{F(\widetilde z_k)}{\widetilde z_k-w}
\leq{}& D(w,z_k)-D(w,z_{k+1})
 +\frac{3h^2}{2}
    \bigl(\norm{e_k}_*^2+\norm{\widetilde e_k}_*^2\bigr)\\
 &-h\ip{\widetilde e_k}{\widetilde z_k-w}.
\end{aligned}
\label{eq:stochastic-one-step}
\end{equation}

The output $\overline z_T$ averages the predictor points $\widetilde z_k$. 
By the convexity-concavity argument in the proof of Lemma~\ref{lem:trajectory-to-gap}, for every sampled trajectory,
\[
T\Gap^\kappa(\overline z_T)
\leq \sup_{w\in\mathcal Z}
      \sum_{k=0}^{T-1}\ip{F(\widetilde z_k)}{\widetilde z_k-w}.
\]
The comparison point $w$ attaining this supremum can depend on the trajectory. 
We therefore bound the sum of the linear error terms in~\eqref{eq:stochastic-one-step} uniformly over $w$.

Write $\widetilde b_k=\mathbb E[\widetilde e_k\mid\mathcal G_k]$ and $\widetilde\xi_k=\widetilde e_k-\widetilde b_k$.
By~\eqref{eq:conditional-oracle-bounds}, $\norm{\widetilde b_k}_*\leq b$. 
Since $\mathcal Z$ has diameter $d_Z$, each bias term satisfies
\[
\bigl|\ip{\widetilde b_k}{\widetilde z_k-w}\bigr|
\leq b\,d_Z
\qquad\text{for every }w\in\mathcal Z.
\]
For the centered errors, put $M_T=\sum_{k=0}^{T-1}\widetilde\xi_k$. 
Subtracting and adding the initial point $z_0$ gives
\[
\sup_{w\in\mathcal Z}
  \left[-\sum_{k=0}^{T-1}
       \ip{\widetilde\xi_k}{\widetilde z_k-w}\right]
=
-\sum_{k=0}^{T-1}\ip{\widetilde\xi_k}{\widetilde z_k-z_0}
+\sup_{w\in\mathcal Z}\ip{M_T}{w-z_0}.
\]
The first sum has expectation zero because $\widetilde z_k-z_0$ is $\mathcal G_k$-measurable and $\mathbb E[\widetilde\xi_k\mid\mathcal G_k]=0$.
The second term is at most $d_Z\norm{M_T}_*$. 
Since the dual norm is weighted Euclidean, orthogonality of the martingale differences and~\eqref{eq:conditional-oracle-bounds} give
\[
\mathbb E[\norm{M_T}_*^2]
=\sum_{k=0}^{T-1}\mathbb E[\norm{\widetilde\xi_k}_*^2]
\leq T\sigma^2.
\]
Thus the expected supremum of the centered-error sum is at most $d_Z\sigma\sqrt T$.

Finally, summing~\eqref{eq:stochastic-one-step} over $k$ telescopes the Bregman terms, with $D(w,z_0)-D(w,z_T)\leq\Omega^2$ for every $w\in\mathcal Z$.
By~\eqref{eq:conditional-oracle-bounds}, each oracle error has conditional second moment at most $b^2+\sigma^2$, given $\mathcal F_k$ for the predictor call and $\mathcal G_k$ for the correction call.
The two quadratic error terms therefore contribute at most $3h^2T(b^2+\sigma^2)$ in expectation. 
Combining these estimates in the gap bound gives
\[
hT\,\mathbb E[\Gap^\kappa(\overline z_T)]
\leq \Omega^2+3h^2T(b^2+\sigma^2)
     +hT d_Z b+h d_Z\sigma\sqrt T .
\]
Dividing by $hT$ proves~\eqref{eq:stochastic-gap-bound}.
\end{proof}

\subsection{Choice of step size}
\label{stoch:app-stepsize}

\begin{proof}[Proof of~\eqref{eq:stochastic-gap-rate} in
Theorem~\ref{thm:stochastic-mirror-prox-rate}] 
We first choose the step size in~\eqref{eq:stochastic-gap-bound} to bound the smoothed population gap. 
By strong convexity of the distance-generating function and the definition of $\Omega$,
\[
\frac12\norm{w-z_0}_{\eta,\beta}^2
\leq D_{\eta,\beta}(w,z_0)\leq\Omega^2
\qquad (w\in\mathcal Z).
\]
The triangle inequality therefore gives
\begin{equation}
d_Z\leq 2\max_{w\in\mathcal Z}\norm{w-z_0}_{\eta,\beta}
\leq 2\sqrt{2}\,\Omega .
\label{eq:diameter-bound}
\end{equation}

Denote $s=\sqrt{b^2+\sigma^2}$ and choose $h$ by 
\[
\frac1h
=\max\left\{\sqrt{3}\,L_\kappa,\,
            \frac{\sqrt{3T}\,s}{\Omega}\right\}.
\]
This choice balances the terms $\Omega^2/(hT)$ and $3hs^2$ subject to the step-size restriction $hL_\kappa\leq1/\sqrt{3}$.
When $s=0$, it gives $h=1/(\sqrt{3}\,L_\kappa)$. 
In either case,
\[
\frac{\Omega^2}{hT}
\leq \frac{\sqrt{3}\,L_\kappa\Omega^2}{T}
   +\frac{\sqrt{3}\,\Omega s}{\sqrt T},
\qquad
3hs^2\leq\frac{\sqrt{3}\,\Omega s}{\sqrt T}.
\]
Substituting these estimates and~\eqref{eq:diameter-bound} into~\eqref{eq:stochastic-gap-bound} yields
\[
\mathbb E[\Gap^\kappa(\overline z_T)]
\leq \frac{\sqrt{3}\,L_\kappa\Omega^2}{T}
   +\frac{2\sqrt{3}\,\Omega s}{\sqrt T}
   +2\sqrt{2}\,\Omega
      \left(b+\frac{\sigma}{\sqrt T}\right).
\]
Since $s\leq b+\sigma$ and $T\geq1$, we have $s/\sqrt T\leq b+\sigma/\sqrt T$. 
Thus, with
$C_{\rm MP}=2\sqrt{3}+2\sqrt{2}$,
\[
\mathbb E[\Gap^\kappa(\overline z_T)]
\leq \frac{\sqrt{3}\,L_\kappa\Omega^2}{T}
   +C_{\rm MP}\Omega\left(b+\frac{\sigma}{\sqrt T}\right).
\]
Applying the pointwise comparison
$\Gap^0(z)\leq\Gap^\kappa(z)+\Delta_\kappa$
from Section~\ref{stoch:app-smoothing-transfer} at $z=\overline z_T$
and taking expectations proves~\eqref{eq:stochastic-gap-rate}.
\end{proof}

\subsection{Population regularity and a Lipschitz constant}
\label{stoch:app-L}

Section~\ref{stoch:app-smoothed-sensitivity} bounds the change in the saddle operator when the transition-matrix argument varies at a fixed evaluation point. 
Here we fix the population matrix $P_0$ and vary the evaluation point $z$.
We establish the population regularity asserted in Theorem~\ref{stoch:theorem-oracle} and give an admissible Lipschitz constant $L_\kappa$ for the step size in Theorem~\ref{thm:stochastic-mirror-prox-rate}.

Fix a state-action pair $i$ and two points $y,y'\in\mathcal Y$.
Write $v=v(y)$ and $w=v(y')$, and let $p_v,p_w$ be the corresponding minimizers in~\eqref{stoch:eq-oracle} with nominal law $p_i^0$.
Both minimizations use the same population distribution $p_i^0$ and radius $\delta_i$, so each minimizer is feasible in the other problem.
For $\kappa>0$, the penalized objective is $\kappa$-strongly convex in the $\ell_1$-norm on this ball. 
Adding the optimality inequalities at $p_v$ and $p_w$ gives
\[
\kappa\norm{p_v-p_w}_1^2
\leq (v-w)^\top(p_w-p_v)
\leq \norm{v-w}_\infty\norm{p_v-p_w}_1 .
\]
Thus $\norm{p_v-p_w}_1\leq\norm{v-w}_\infty/\kappa$.

For $\kappa=0$, Assumption~\ref{stoch:ass-hard} gives a positive optimal temperature $\tau_v\geq t_0$.
The optimizer $p_v$ minimizes $p^\top v+\tau_v\KL(p\Vert p_i^0)$ and satisfies $\KL(p_v\Vert p_i^0)=\delta_i$. 
Strong convexity of this objective and feasibility of $p_w$ therefore give
\[
v^\top(p_w-p_v)
\geq \frac{\tau_v}{2}\norm{p_w-p_v}_1^2
   +\tau_v\bigl(\delta_i-\KL(p_w\Vert p_i^0)\bigr)
\geq \frac{t_0}{2}\norm{p_w-p_v}_1^2 .
\]
Adding the corresponding inequality with $v$ and $w$ interchanged gives $\norm{p_v-p_w}_1\leq\norm{v-w}_\infty/t_0$.

Let $t=\kappa$ in the smoothed problem and $t=t_0$ in the unsmoothed problem under Assumption~\ref{stoch:ass-hard}. Since $v(y)=C+\alpha\log y$ and $y_j\geq\underline y$, the preceding estimates give
\[
\norm{p_v-p_w}_1
\leq \frac{\norm{v(y)-v(y')}_\infty}{t}
\leq \frac{\alpha}{t\,\underline y}\norm{y-y'}_2 .
\]
In both cases the minimizer is unique. 
By Danskin's theorem, $g_i^\kappa(p_i^0;y)$ in~\eqref{stoch:eq-selected-gradient} is the gradient of $m_i^\kappa(p_i^0;y)$ with respect to $y$. 
Its Euclidean norm is at most $G:=\gamma M/\underline y$, so
\[
|m_i^\kappa(p_i^0;y)-m_i^\kappa(p_i^0;y')|
\leq G\norm{y-y'}_2 .
\]
In the product $g_i^\kappa(p_i^0;y)=\gamma m_i^\kappa(p_i^0;y)\Diag(y)^{-1}p_v$,
bound the changes in the envelope and the minimizer by the two preceding estimates. 
For the diagonal factor use $|1/y_j-1/y_j'|\leq |y_j-y_j'|/\underline y^2$. 
This yields
\begin{equation}
\norm{g_i^\kappa(p_i^0;y)-g_i^\kappa(p_i^0;y')}_2
\leq H_\kappa^{\rm grad}\norm{y-y'}_2,
\qquad
H_\kappa^{\rm grad}
:=\frac{\gamma M}{\underline y^2}
  \left(1+\gamma+\frac{\alpha}{t}\right).
\label{stoch:eq-y-smoothness}
\end{equation}
In the unsmoothed case, the strict temperature margin persists on an open neighborhood of $\mathcal Y$ by continuity. The positive root and hence the gradient extend continuously to this neighborhood.
Together with~\eqref{stoch:eq-y-smoothness}, this verifies Assumption~\ref{ass:smooth-oracle} for the population problem.

In the $y$-block of the saddle operator, the envelope gradients are summed with weights $-\lambda_i$.
Since $0\leq\lambda_i\leq B_\lambda$, their variation with $y$ has Lipschitz constant at most $NB_\lambda H_\kappa^{\rm grad}$.
At fixed $x$, changes in $u$ affect the primal blocks of the saddle operator. 
At fixed $u$, changes in $x$ affect its dual blocks. 
Both dependences have Euclidean Lipschitz constant at most $1+\max\{1,\sqrt N\,G\}$,
since $\norm{\mathsf A}_2\leq1$ and $\norm{J^\kappa(P_0;y)}_2\leq\sqrt N\,G$.
Applying the primal and dual weights of the mixed norm gives
\begin{equation}
L_\kappa
=a_pNB_\lambda H_\kappa^{\rm grad}
 +\sqrt{a_p\beta}\bigl(1+\max\{1,\sqrt N\,G\}\bigr).
\label{stoch:eq-L}
\end{equation}
This bounds the Lipschitz constant of $z\mapsto F^\kappa(P_0;z)$ on $\mathcal Z$. 

\subsection{One-sided smoothing transfer}
\label{stoch:app-smoothing-transfer}
To pass from the smoothed gap in Section~\ref{stoch:app-stepsize} to the unsmoothed gap in~\eqref{eq:stochastic-gap-rate}, recall that
\[
\Delta_\kappa
:=B_\lambda M\sum_{i=1}^N
  \bigl(1-\exp(-\gamma\kappa\delta_i/\alpha)\bigr).
\]
For every $\vartheta\in\Delta(\Sset)$ and $v\in\mathbb R^S$, the added penalty $\kappa\KL(p\Vert\vartheta)$ in the smoothed inner problem lies in $[0,\kappa\delta_i]$ on the common feasible set, so $0\leq\phi_i^\kappa(\vartheta,v)-\phi_i^0(\vartheta,v)\leq\kappa\delta_i$.
Taking $v=v(y)$ in the exponential definition~\eqref{stoch:eq-oracle} and using $m_i^\kappa(\vartheta;y)\leq M$ gives
\[
0\leq m_i^\kappa(\vartheta;y)-m_i^0(\vartheta;y)
\leq M\bigl(1-\exp(-\gamma\kappa\delta_i/\alpha)\bigr)
\qquad (\vartheta\in\Delta(\Sset),\ y\in\mathcal Y).
\]
For the population Lagrangians, take $\vartheta=p_i^0$ for each state-action pair. 
Since $0\leq\lambda_i\leq B_\lambda$,
\[
0\leq \Lagr^0(x,u)-\Lagr^\kappa(x,u)
=\sum_{i=1}^N\lambda_i
  \bigl(m_i^\kappa(p_i^0;y)-m_i^0(p_i^0;y)\bigr)
\leq\Delta_\kappa .
\]
For any comparison pair $(x',u')\in\mathcal Z$, the upper bound gives $\Lagr^0(x,u')\leq\Lagr^\kappa(x,u')+\Delta_\kappa$, and the lower bound gives $\Lagr^0(x',u)\geq\Lagr^\kappa(x',u)$. Hence
\[
\Lagr^0(x,u')-\Lagr^0(x',u)
\leq \Lagr^\kappa(x,u')-\Lagr^\kappa(x',u)+\Delta_\kappa .
\]
Taking the supremum over $(x',u')\in\mathcal Z$ on both sides gives $\Gap^0(x,u)\leq\Gap^\kappa(x,u)+\Delta_\kappa$ for every $(x,u)$ in the domain $\mathcal Z$ certified for the unsmoothed problem.

\subsection{Explicit batch choices and total samples}
\label{stoch:app-sample-budget}

Fix a target $\mathbb E[\Gap^0(\overline z_T)]\leq\varepsilon_g$.
Choose the smoothing parameter $\kappa$ and the batch size $n$ first, since these determine the bias and variance bounds used to select $T$.
With $C_{\rm MP}$ from Theorem~\ref{thm:stochastic-mirror-prox-rate}, the following choices satisfy the smoothing and bias requirements in~\eqref{stoch:eq-budget}.

In the unsmoothed setting and under Assumption~\ref{stoch:ass-hard}, $\kappa=0$, so $\Delta_0=0$. 
By part~\ref{item:i:thm:3regimes} of Theorem~\ref{stoch:theorem-oracle}, we may use
\[
n=\left\lceil\max\left\{1,\frac{4C_{\rm MP}\Omega B_0}{\varepsilon_g}\right\}\right\rceil,\qquad
b=\frac{B_0}{n},\qquad \sigma^2=\frac{\Sigma_0^2}{n}.
\]

In the smoothed KL setting, choose $\kappa>0$ so that $\Delta_\kappa\leq\varepsilon_g/4$.
Since $1-\exp(-x)\leq x$ for $x\geq0$, a sufficient choice is
\[
0<\kappa\leq\frac{\alpha\varepsilon_g}{4\gamma B_\lambda M\sum_{i=1}^N\delta_i}.
\]
At this $\kappa$, part~\ref{item:ii:thm:3regimes} of Theorem~\ref{stoch:theorem-oracle} gives the choices
\[
n=\left\lceil\max\left\{1,
       \frac{16C_{\rm MP}^2\Omega^2 N L_{P,\kappa}^2}{\varepsilon_g^2}\right\}\right\rceil,\qquad
b=L_{P,\kappa}\sqrt{\frac{N}{n}},\qquad
\sigma^2=\frac{\Sigma_\kappa^2}{n}.
\]
If Assumption~\ref{stoch:ass-switch} holds at the chosen $\kappa$,
the sharper bias bound in part~\ref{item:iii:thm:3regimes} permits
\[
n=\left\lceil\max\left\{1,\frac{4C_{\rm MP}\Omega B_\kappa^{\rm sep}}{\varepsilon_g}\right\}\right\rceil,\qquad
b=\frac{B_\kappa^{\rm sep}}{n},\qquad
\sigma^2=\frac{\Sigma_\kappa^2}{n}.
\]

In each regime, take $T$ equal to the ceiling of the lower bound in~\eqref{stoch:eq-budget}, 
using the variance bound for the selected batch size and the population Lipschitz constant $L_\kappa$ from Section~\ref{stoch:app-L}.
With the step size in Theorem~\ref{thm:stochastic-mirror-prox-rate}, each of the four terms in~\eqref{eq:stochastic-gap-rate} is then at most $\varepsilon_g/4$.
Each iteration uses two oracle calls, each with $n$ samples for each of the $N$ state-action pairs. 
Refinement therefore requires $2nNT$ transition samples and $2NT$ inner solves.

For the unsmoothed problem under the temperature margin, choosing $n$ and $T$ of order $\varepsilon_g^{-1}$ suffices, giving $O(\varepsilon_g^{-2})$ transition samples for fixed problem parameters.
For a fixed $\kappa>0$ and a target \emph{smoothed} gap $\mathbb E[\Gap^\kappa(\overline z_T)]\leq\varepsilon_{\rm sm}$, the global bounds permit $n$ of order $\varepsilon_{\rm sm}^{-2}$ and $T$ of order $\varepsilon_{\rm sm}^{-1}$, giving $O(\varepsilon_{\rm sm}^{-3})$ transition samples. 
When $\kappa$ is chosen as a function of an \emph{unsmoothed} target $\varepsilon_g$,
the sample count also depends on the resulting $\kappa$-dependent constants.
These counts cover refinement after the warm start and domain certification.

\paragraph{Finite numerical tolerances.}
Suppose an implemented oracle call differs from the exact empirical operator by an error $r$ satisfying $\norm{r}_*\leq\epsilon_{\rm in}$ almost surely. 
Conditional on the information $\mathcal H$ preceding the call,
\[
\norm{\mathbb E[r\mid\mathcal H]}_*\leq\epsilon_{\rm in},
\qquad
\mathbb E\!\left[
  \norm{r-\mathbb E[r\mid\mathcal H]}_*^2
  \,\middle|\,\mathcal H\right]\leq\epsilon_{\rm in}^2 .
\]
The triangle inequality for the bias and the conditional $L_2$ triangle inequality for the centered error therefore give admissible bounds $b'=b+\epsilon_{\rm in}$ and $\sigma'=\sigma+\epsilon_{\rm in}$.
Use these bounds in the step size and in~\eqref{stoch:eq-budget}.
To obtain $\epsilon_{\rm in}$ from a tolerance on the temperature solve, its effect on both the envelope value and the selected gradient must be bounded.

\section{Numerical Evaluation Details}
\label{app:numerics}

\subsection{Environment specifications}
\label{app:environment-details}

All environments use state-action rectangular KL ambiguity sets around the nominal transition probabilities and a uniform reference policy.
Consequently, transitions outside the nominal support remain impossible.

\paragraph{Random Garnet.} We use the randomly generated Garnet MDP introduced by~\citet{ref:Archibald-95}, where for each state-action pair, we independently select $B$ distinct successor states uniformly without replacement from the full state space, allowing self-transitions.
The nominal probability vector on this support is drawn uniformly from the probability simplex.
Rewards are drawn independently and uniformly in $[0,1]$ for each state-action pair.
For a given seed, rewards are shared across connectivity settings, and the nominal model is shared across discount and regularization settings.
For the recentering experiment, we tune step sizes on two development instances and evaluate them on five held-out instances per Garnet setting.

\paragraph{Machine replacement.}
We use the nominal two-action benchmark of \citet{wiesemann2013robust,grandclement2021first}, with eight operative deterioration levels and two repair states, $R_1$ and $R_2$.
The two actions are to wait or repair.
In an operative state, waiting leaves the condition unchanged with probability $0.2$ and advances deterioration by one level with probability $0.8$, with deterioration capped at the worst level.
Repair advances deterioration with probability $0.3$ and enters $R_1$ or $R_2$ with probabilities $0.1$ and $0.6$, respectively.
At $R_1$, waiting leaves the state unchanged, whereas repair moves to $R_2$ with probability $0.6$.
At $R_2$, waiting returns the machine to its healthiest state with probability $0.8$, whereas repair leaves it in $R_2$.
In both cases, the remaining probability corresponds to staying in the current state.
Rewards are negative state costs, identical for both actions: 
$-1$ at the worst operative level, $-0.1$ in $R_1$, $-0.5$ in $R_2$, and zero elsewhere.

\paragraph{Synthetic portfolio.}
The state $(j,b)$ records the observed market scenario $j$ and the risky-asset weight $b$ held during that period. 
An action selects the next risky-asset weight
$a\in\{0,0.25,0.5,0.75,1\}$,
with the remaining allocation held in cash.
The risky returns are $R=(-0.12,0.02,0.12)$, the cash return is $0.005$, and the nominal market transition matrix is
\[
M=
\begin{pmatrix}
0.65 & 0.30 & 0.05\\
0.15 & 0.70 & 0.15\\
0.05 & 0.25 & 0.70
\end{pmatrix}.
\]
Thus, action $a$ in state $(j,b)$ leads to $(k,a)$ with nominal probability $M_{jk}$.
Nature can distort the next market scenario, while the chosen allocation remains fixed.
The reward combines realized return, a quadratic risk penalty, and a turnover cost:
\[
r((j,b),a)
=
5\left[
\frac{(1-b)0.005+bR_j-\sigma_R^2b^2}{\gamma}
-
0.002|a-b|
\right],
\]
where $\sigma_R^2$ is the variance of the risky return under equally weighted scenarios.
The factor $1/\gamma$ compensates for recording an allocation's return one period after the allocation decision.
This is a synthetic tabular model inspired by robust portfolio optimization.

\paragraph{Robust Frozen Lake.}
We use the standard slippery $4\times4$ Frozen Lake map with four movement actions~\citep{towers2024gymnasium}.
The slippery setting lets each action produce the intended movement or either perpendicular movement with probability $1/3$.
Attempts to cross a boundary leave the agent in place.
Holes are absorbing and give zero reward.
To represent the goal-entry payoff using state-action rewards, the goal pays $1/\gamma$ once and then transitions to an additional absorbing zero-reward state.
This preserves the discounted unit reward for reaching the goal from a non-goal state.
All other rewards are zero.
Transition ambiguity applies to movement from nonterminal cells while hole, goal, and sink transitions remain fixed.

\paragraph{Garnet with reward shift. }
For each Garnet instance in Table~\ref{tab:value-spread-details}, we split the states into two equally sized regimes.
At each state, we choose two of the four actions uniformly at random.
For these actions, the nominal probabilities of reaching the high- and low-value regimes are $0.8$ and $0.2$, respectively.
We reverse these probabilities for the other two actions.
For each state-action pair, we sample five distinct successors uniformly without replacement from each regime.
Within each regime, we draw the five conditional successor probabilities from $\operatorname{Dirichlet}(2,2,2,2,2)$ and multiply them by that regime's total probability of $0.8$ or $0.2$.
For each base instance, we use the same nominal transition distributions at all six spread levels.
The base rewards are independent $\mathrm{Unif}[0,1)$ draws and the reference policy is uniform.
Let $V_0^\star,Q_0^\star$ denote the regularized solution at $d=0$, computed by robust value iteration. 
Set $h_d(s)=d/2$ in the high-value regime and $h_d(s)=-d/2$ in the low-value regime. 
The shifted rewards are
\[
 r_d(s,a)=Q_0^\star(s,a)+h_d(s)
          -\gamma\min_{p\in\mathcal P_{sa}}p^\top(V_0^\star+h_d).
\]
The Bellman update at $V_0^\star+h_d$ adds $h_d(s)$ to every action value at $s$.
Thus the optimal policy is preserved and $Q_d^\star(s,a)=Q_0^\star(s,a)+h_d(s)$ gives the reference for $e_Q(\widehat Q)=\|\widehat Q-Q_d^\star\|_\infty$.

\paragraph{Structured Garnet for the sampled comparison.}
The sampled experiment uses $S=30$, $A=4$, $B=6$, $\gamma=0.8$, $\alpha=0.5$, and KL radius $\delta=0.002$.
We divide the states into two equally sized groups and draw prescribed values $V^\dagger_s$ uniformly from $[2.10,2.15]$ and $[2.75,2.80]$, respectively.
Each state-action pair is assigned three successors from each group, with nominal probability $1/6$ per successor.
For the other values of $B$ in Figure~\ref{fig:app-sampled-connectivity}, we split the $B$ successors as evenly as possible between the two groups, choose the group receiving the extra successor at random when $B$ is odd, and distribute nominal mass $1/2$ uniformly among the successors in each group.
Independent action offsets $u_{sa}$ are drawn uniformly from $[-0.025,0.025]$, and we define

\begin{equation*}
Q^\dagger_{sa}
=
V^\dagger_s+u_{sa}
-\alpha\log\left(\frac{1}{A}\sum_{b\in\mathcal{A}} e^{u_{sb}/\alpha}\right),\quad
r(s,a)
=
Q^\dagger_{sa}
-\gamma\min_{p\in\mathcal P_{sa}}p^\top V^\dagger.
\end{equation*}
This construction makes $Q^\dagger$ and $V^\dagger$ the optimal regularized value functions.
We supply a center within $0.02$ of $V^\dagger$ in sup-norm and construct the refinement domain with $\xi=0.02$.
The separation between the two value groups ensures Assumption~\ref{stoch:ass-hard} throughout this domain with $t_0=1$ and $\zeta=0.005$.
This is a population condition and no temperature floor is imposed on the empirical transition models.
All sampled methods receive the same initial $Q$-function derived from the supplied center.
The comparison therefore assesses stochastic refinement conditional on this initialization.
We use three development models for calibration and five held-out evaluation models, each evaluated with five sampling seeds.

\subsection{Recentering target comparison}
\label{app:calibration}

For Figure~\ref{fig:numerical-comparison}, we calibrate the primal and dual step sizes separately for each problem setting, initialization strategy and refinement method. 
We screen a finite grid around preliminary values at a reduced refinement budget and compare the best candidates at a larger budget. 
For each candidate, we take the larger of the Bellman-residual error bounds for the averaged and last outputs and minimize its mean logarithm across calibration cases. 
Both outputs influence calibration, although Figure~\ref{fig:numerical-comparison} reports the full average.
We tune the Garnet steps on development instances and the application steps on the fixed models used for evaluation. 
The empirically selected steps are held fixed during refinement. 
Calibration and monitoring are excluded from the per-solve workload.

We tune the initial warm-start steps separately, giving priority to meeting the center tolerance.
We restart if the best candidate bound improves by less than $1\%$ in each of two consecutive windows of $1{,}000$ envelope evaluations.
At a restart we retain the accepted center and its bound, switch to the next prescribed step-size pair, reinitialize the primal and dual variables in the corresponding domain, and clear the OE history. 
All restart work counts toward the solve budget.

\subsection{Conic solver comparisons}
\paragraph{Value-spread impact.}\label{app:value-spread}
For the warm-start comparison, OE and RVI each started from the scalar reward midpoint.
We used $\|\mathcal T_\alpha^V C-C\|_\infty/(1-\gamma)$ to bound the center error.
We targeted $0.1\alpha$ and accepted a center for refinement if its certified error bound was at most $0.125\alpha$.
At the scalar midpoint and $y=\mathbf{1}$, every admissible transition law minimizes the inner problem, so the initial envelope is nonsmooth.
Proposition~\ref{prop:certified-warmstart}\ref{item:prop:warmstart:i} certifies each accepted recentering.
We calibrated the Phase~I OE step sizes on separate development instances and used the same adaptive schedule at every spread.
OE reached the target in 179 of 180 cases and RVI in all 180.
In the remaining OE case at $d/\alpha=32$, we retained the best center, with a certified bound of $0.120\alpha$.
We chose the acceptance threshold of $0.125\alpha$ and the budget of $5{,}200$ evaluations across at most two attempts using the largest-spread cases.

Clarabel uses a 45-second limit per solve and a tolerance of $10^{-8}$ for feasibility and for both absolute and relative duality gaps.
The adaptive primal-dual methods have a total budget of $8{,}000$ oracle evaluations and 180 seconds, including Phase~I.
In Phase~II, we set $\eta_{\mathrm{OE}}=10^{-3}\sqrt{15}$, $\eta_{\mathrm{MP}}=2\eta_{\mathrm{OE}}$ and $\beta=10$ for both methods.

We apply~\eqref{eq:numerical-Q-certificate} with $\varepsilon=10^{-3}$ to the action values recovered from Clarabel at termination.
We stop OE and MP as soon as the action values recovered from their suffix averages, defined below in~\eqref{eq:suffix-average}, pass the same test.
Theorem~\ref{thm:fixed-center-rate} applies to full averages.

For refinement, OE, MP and RVI start from the same Phase~I action values returned by OE.
Table~\ref{tab:value-spread-details} counts one evaluation per OE or RVI update, two per MP update and one for each setup or explicit residual evaluation.
For RVI, each Bellman update directly provides the residual of the current iterate, so checking the stopping criterion requires no additional oracle evaluation.

\begin{table}[ht]
\centering
\setlength{\tabcolsep}{4pt}
\begin{tabularx}{\linewidth}{@{}rccc@{\hspace{1em}}%
  *{5}{>{\centering\arraybackslash}X}@{}}
\toprule
& \multicolumn{3}{c}{Clarabel $e_Q(\widehat Q)$}
& \multicolumn{5}{c}{Oracle evaluations} \\
\cmidrule(lr){2-4}\cmidrule(l){5-9}
& & \multicolumn{2}{c}{OE center}
& \multicolumn{2}{c}{Warm start}
& \multicolumn{3}{c}{Refinement} \\
\cmidrule(lr){3-4}\cmidrule(lr){5-6}\cmidrule(l){7-9}
$d/\alpha$ & Fixed midpoint & Global offset & Local offset
& OE & RVI & OE & MP & RVI \\
\midrule
 0 & $1.1\times10^{-7}$ & $7.1\times10^{-8}$ & $7.4\times10^{-8}$ & 709.5 & 18 & 241 & 396 & 32 \\
 4 & $2.6\times10^{-7}$ & $3.8\times10^{-7}$ & $1.8\times10^{-7}$ & 466 & 37 & 240 & 396 & 33 \\
 8 & $0.0494$           & $7.7\times10^{-7}$ & $1.7\times10^{-7}$ & 519 & 45 & 241 & 396 & 33 \\
16 & $4.97$             & $5.6\times10^{-6}$ & $7.6\times10^{-8}$ & 629 & 53 & 241 & 396 & 33 \\
24 & $12.9$             & $0.0564$           & $1.0\times10^{-7}$ & 687.5 & 57 & 241 & 396 & 32.5 \\
32 & ---                & $0.868$            & $4.4\times10^{-7}$ & 826 & 60 & 241 & 396 & 33 \\
\bottomrule
\end{tabularx}
\caption[Errors and oracle evaluations by value spread]{%
Medians over 30 paired Garnet instances per spread.
Clarabel errors are measured against the shifted reference solution and use finite estimates returned within budget.
With the fixed midpoint, 28 estimates were finite at $d/\alpha=16$ and none at $32$.
The two warm-start columns count evaluations from the scalar midpoint for each method separately.
The final three columns count additional evaluations through certification of $e_Q(\widehat Q)\leq10^{-3}$ from the common OE warm start, including explicit checks.
Each evaluation covers all 200 state-action pairs.}
\label{tab:value-spread-details}
\end{table}
 
The median refinement count varies from 240 to 241 for OE and stays at 396 for MP across spreads.
Pooling the 180 cases, replacing full averages by suffix averages at the same step sizes reduces the median counts from 419 to 241 for OE and from 604 to 396 for MP.
When RVI continues from its own certified iterate, the median refinement count is 37 at each spread, compared with a pooled median of 33 from the OE warm start.

\paragraph{Refinement runtime comparison.}
\label{app:garnet-refinement}

For each size in Figure~\ref{fig:garnet-refinement}, we draw 30 random Garnet instances as in Appendix~\ref{app:environment-details} and reuse them across methods, targets and center tolerances.
We set $A=4$, $B=6$, $\gamma=0.9$, $\delta=0.05$ and $\alpha=0.5$.
Starting from the scalar reward midpoint, RVI supplies the first center $C$ with $\|\mathcal T_\alpha^V C-C\|_\infty/(1-\gamma)\leq\tau\alpha$.
All methods receive $C$, the certified upper bound on the center error, and the action values $Q_C$ computed in this test.
We use this construction to vary the center tolerance independently of the refinement method.

\paragraph{Step sizes and suffix averaging.}
On separate development instances we select the step sizes and averaging windows that meet the most targets, breaking ties in favor of fewer operator evaluations.
We keep them fixed across all three panels.
OE uses $(\eta,\beta)=(0.012,29/12)$ and MP uses $(\eta,\beta)=(0.034,93/34)$.
After $T$ updates we use
\begin{equation}\label{eq:suffix-average}
    \overline q_{T,1/4}^{\mathrm{OE}}
    =\frac{1}{\lceil T/4\rceil}
      \sum_{k=\lfloor 3T/4\rfloor}^{T-1} q_{k+1}^{\mathrm{OE}},
    \qquad
    \overline q_{T,1/2}^{\mathrm{MP}}
    =\frac{1}{\lceil T/2\rceil}
      \sum_{k=\lfloor T/2\rfloor}^{T-1} \tilde q_k^{\mathrm{MP}}.
\end{equation}
For either average $\overline q$, we recover $\widehat Q_T(s,a)=C_s+\alpha\log\overline q_{sa}$.

\paragraph{Implementation.}
We implement the primal-dual updates and KL oracle in C++17 with optimization flag \texttt{-O3}.
A safeguarded Newton method solves the scalar KL equation, starting from the previous root cached for each state-action pair.
We recompute the minimizing distribution at the current continuation values.
With automatic linear solver selection, Clarabel~0.11.1 used \texttt{qdldl} for $SA\leq 1{,}600$ and \texttt{faer} for $SA=3{,}200$ and $6{,}400$ on these instances.
 
\paragraph{Budget selection and timing.}
We first test $Q_C$ against the target.
For OE and MP we check~\eqref{eq:numerical-Q-certificate} after every update up to $32{,}000$ operator evaluations.
For Clarabel we test integer iteration limits starting at 10 and continuing up to 100 or solver termination, with feasibility and absolute and relative duality-gap tolerances of $10^{-8}$.

For each instance, method and target we time a fresh run at the first qualifying budget without intermediate residual checks.
Elapsed time includes the initial test, setup (including conic model assembly for Clarabel), updates, recovery and final verification.
It excludes calibration, center construction and budget selection.
We time Clarabel and the primal-dual methods in separate sessions on the same Apple M2 Pro, using six single-threaded workers on distinct instances.

\subsection{Sampled refinement comparison}

On structured Garnet, we calibrate the sampled methods on development models using separate sampling streams for screening and confirmation.
We rank candidates by successful completion and then by mean logarithmic final population $Q$ error. 
The selected step sizes are fixed across evaluation models and sampling streams. 
Sampled MP draws independent predictor and corrector batches of $512$ transitions per state-action pair on Garnet and $1{,}024$ on constrained maintenance. 
Each full update charges both batches to the sample budget.

\subsection{Additional accuracy and sensitivity results}
\label{app:additional-numerics}
We give additional accuracy and sensitivity results for the recentering and sampled refinement experiments.

\begin{figure}[ht]
\centering
\includegraphics[width=\textwidth]{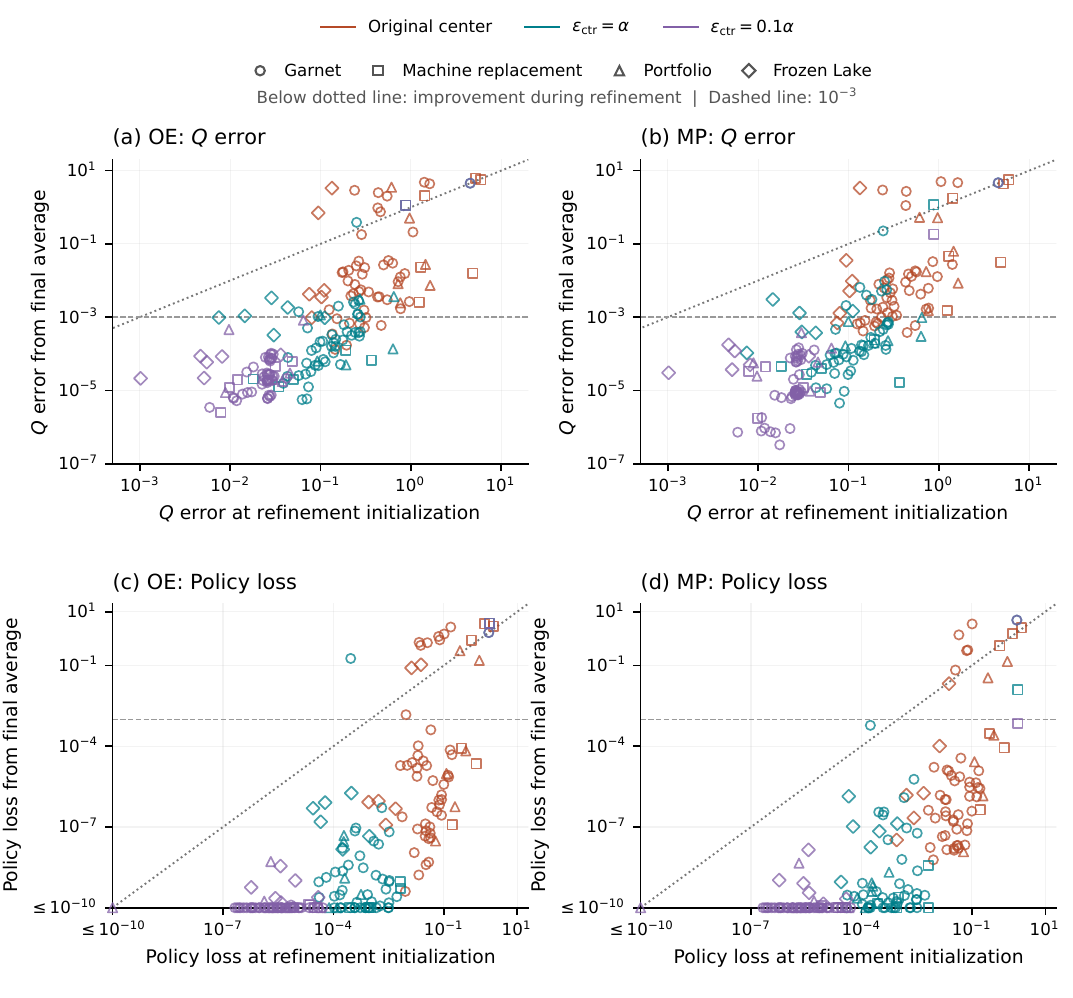}
\caption{
Let $Q^{\mathrm{init}}$ denote the estimate at refinement
initialization and $\widehat Q_T^{\mathsf M}$ the estimate
recovered from the final averaged lifted iterate, with
$\mathsf M=\mathrm{OE}$ in figures (a,c) and
$\mathsf M=\mathrm{MP}$ in figures (b,d).
In figures (a,b), the horizontal and vertical axes show
$\|Q^{\mathrm{init}}-Q_\alpha^\star\|_\infty$ and
$\|\widehat Q_T^{\mathsf M}-Q_\alpha^\star\|_\infty$,
respectively.
In figures (c,d), they show
$\|V_\alpha^\star-V_\alpha^{\pi_{Q^{\mathrm{init}}}}\|_\infty$
and
$\|V_\alpha^\star-V_\alpha^{\pi_{\widehat Q_T^{\mathsf M}}}\|_\infty$,
respectively, where $\pi_Q$ is the regularized greedy policy
induced by $Q$ and $V_\alpha^{\pi_Q}$ is its regularized robust
value.
Each point represents one problem case and initialization
strategy among 45 held-out Garnet cases and 18 fixed application
settings.
All strategies receive 52,000 total algorithmic envelope
evaluations, including the warm start.
Both axes use logarithmic scales; points below the dotted
diagonal indicate improvement, and the dashed horizontal line
marks the final-error threshold $10^{-3}$.
Policy losses below $10^{-10}$ are displayed at that floor.
}
\label{fig:app-refinement-gains}
\end{figure}

\paragraph{Accuracy gained during refinement.}
Figure~\ref{fig:app-refinement-gains} compares the final averaged output with the estimate at refinement initialization.
With the tighter target $\varepsilon_{\mathrm{ctr}}=0.1\alpha$, none of the initial estimates meets the $Q$-error tolerance of $10^{-3}$,
whereas the subsequent averaged refinements meet it in $61$ of $63$ cases for both OE and MP.
Both methods reduce the initial $Q$ error in $62$ of these $63$ cases.
Thus, refinement substantially improves accuracy after the warm start.
The policy results also distinguish value-function accuracy from decision quality:
even with the original center, policy loss is at most $10^{-3}$ in $48/63$ OE cases and $52/63$ MP cases,
compared with only $10/63$ and $11/63$ successes for $Q$ error.
Using the tighter target raises the corresponding policy counts to $61/63$ and $62/63$.

\begin{figure}[b]
\centering
\includegraphics[width=\textwidth]{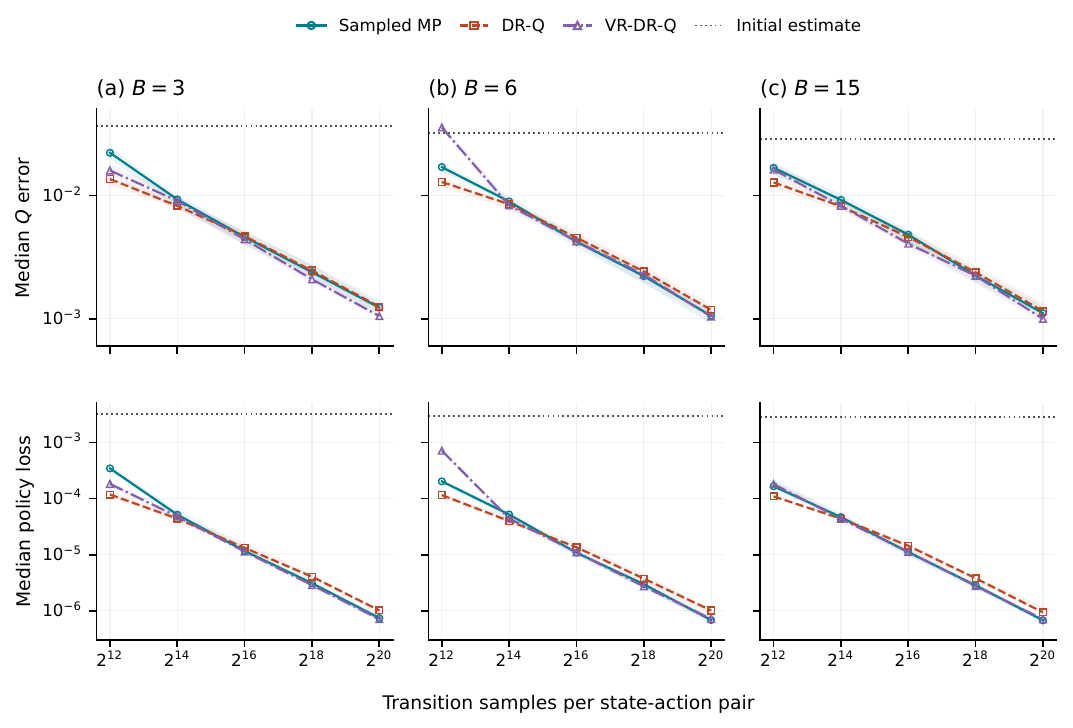}
\caption{
Sampled $Q$ accuracy and regularized policy loss at three connectivity levels for structured $S=30$ Garnet problems.
Lines show medians and shading shows interquartile ranges over five evaluation models with five sampling streams per model.
These ranges are descriptive, not confidence intervals. 
The dotted lines give the median errors of the shared initial estimate.
MP uses its averaged lifted predictor output, DR-Q its last output, and VR-DR-Q its latest completed epoch output.
All settings use $\gamma=0.8$, $\alpha=0.5$, and KL radius $0.002$.
}
\label{fig:app-sampled-connectivity}
\end{figure}

\paragraph{Sampled accuracy across connectivity levels.}
Figure~\ref{fig:app-sampled-connectivity} supplements the main sampled comparison
with policy loss and the low- and high-connectivity settings.
At $2^{20}$ samples per state--action pair, sampled MP has median $Q$ errors of approximately $1.23\times10^{-3}$, $1.06\times10^{-3}$, and $1.11\times10^{-3}$ for $B=3,6,15$, respectively,
with median policy losses between $6.8\times10^{-7}$ and $7.4\times10^{-7}$.
The accuracy remains similar across these settings, although VR-DR-Q achieves modestly lower final median $Q$ errors at low and high connectivity.
Step sizes are calibrated separately at each connectivity.
The structured construction preserves the population temperature condition, but changes both transition supports and reconstructed rewards; these results therefore describe sensitivity within that construction.

\FloatBarrier

\end{document}